\documentclass[11pt]{article}
\usepackage[T1]{fontenc}
\usepackage{times}
\usepackage{graphicx}
\usepackage[alphabetic, abbrev, msc-links, nobysame]{amsrefs}

\usepackage{comment}
\usepackage{physics}
\usepackage{amsmath,amsthm}
\usepackage[all,cmtip]{xy}
\usepackage{amssymb}
\usepackage{geometry}
\usepackage{fancyhdr}
\usepackage{lipsum}
\usepackage{mathtools}
\mathtoolsset{showonlyrefs}

\usepackage{relsize}
\usepackage{physics}
\allowdisplaybreaks
\usepackage{braket}
\usepackage{bm}
\usepackage{esint}
\usepackage{enumitem}
\usepackage{mathrsfs}
\usepackage{xcolor}
\usepackage{bbold}
\usepackage{comment}
\usepackage{hyperref}
\usepackage{zref-savepos,zref-abspage}
\usepackage{amsthm}
\usepackage[alphabetic, abbrev, msc-links, nobysame]{amsrefs}
\usepackage{stmaryrd}
\usepackage{float}
\usepackage[normalem]{ulem}
\let\manuscriptNormalSize\normalsize
\renewcommand{\normalsize}{\manuscriptNormalSize\fontsize{11pt}{13pt}\selectfont}
\normalsize

\AtBeginDocument{\hypersetup{hidelinks}}
\numberwithin{equation}{section}
\newtheorem{thm}{Theorem}[section]
\newtheorem{theorem}[thm]{Theorem}

\newtheorem{definition}[thm]{Definition}
\newtheorem{assumption}[thm]{Assumption}
\newtheorem{lemma}[thm]{Lemma}

\newtheorem{remark}[thm]{Remark}
\newtheorem{prop}[thm]{Proposition}
\newtheorem{corollary}[thm]{Corollary}

\newtheorem{assumptioninner}{Assumption}
\newenvironment{namedassumption}[1]
  {\renewcommand\theassumptioninner{#1}\assumptioninner}
  {\endassumptioninner}
\newcommand{\informaltag}{informal}
\NewDocumentEnvironment{informaltheorem}{o}
  {\IfNoValueTF{#1}{\begin{theorem}[\informaltag]}{\begin{theorem}[#1, \informaltag]}}
  {\end{theorem}}

\def\bi{
\begin{itemize}}
    \def\ei{
  \end{itemize}}
\def\bem{
\begin{enumerate}}
  \def\eem{
\end{enumerate}}
\def\beq{
\begin{eqnarray*}}
\def\eeq{
\end{eqnarray*}}

\def\N{\mathbb{N}}
\def\Z{\mathbb{Z}}

\def\R{\mathbb{R}}

\def\E{\mathbb{E}}

\def\T{\mathbb{T}}

\def\1{\mathbb{1}}
\DeclarePairedDelimiter{\Parentheses}{(}{)} \newcommand{\pr}{\Parentheses*}
\makeatletter
\newcommand\pc@fitdelim[4]{%
  \sbox\z@{$\m@th\displaystyle\left#2\vphantom{#4}\right.$}%
  \sbox\tw@{$\m@th\displaystyle#1#2\vphantom{#4}$}%
  \ifdim\dimexpr\ht\z@+\dp\z@\relax>\dimexpr\ht\tw@+\dp\tw@\relax
    \left#2#4\right#3%
  \else
    #2#4#3%
  \fi}
\DeclareRobustCommand\norm[1]{\pc@fitdelim{}\lVert\rVert{#1}}
\DeclareRobustCommand\abs[1]{\pc@fitdelim\Bigl\lvert\rvert{#1}}
\makeatother
\newcommand{\inorm}[1]{\|#1\|}
\newcommand{\iabs}[1]{\lvert#1\rvert}

\newcommand{\Besov}[3]{\mathcal B^{#1}_{#2,#3}}

\newcommand{\Binf}[1]{\mathcal B^{#1}_\infty}

\newcommand{\Rnum}[1]{\uppercase\expandafter{\romannumeral #1}}
\makeatletter
\newcommand{\tagitem}[2]{\item[\textup{(#1)}]\phantomsection
  \protected@edef\@currentlabel{\textup{(#1)}}\label{#2}}
\newcommand{\eqtagitem}[2]{\item[\textup{(#1)}]\phantomsection
  \protected@edef\@currentlabel{#1}\label{#2}}
\makeatother

\title{A first-order paracontrolled calculus on metric measure spaces with an application to (g)PAM}
\author{Johnny Yifan Yang \footnote{School of Mathematics and Statistical Sciences, Arizona State University, Tempe, U.S.A.}}
\date{}

\allowdisplaybreaks

\begin{document}

\maketitle
\begin{abstract}
  We develop the first-order paracontrolled calculus of Gubinelli, Imkeller and Perkowski~\cite{GIP15} on compact metric measure spaces using the heat semigroup idea of Bailleul and Bernicot~\cite{bailleul2016heat}. We assume a short-time sub-Gaussian heat kernel bound with walk dimension $d_w \ge 2$ and a spatial H\"{o}lder exponent $\Theta \in (0,1]$ for the heat kernel. For para-products built from the heat semigroup, we prove the commutator and paracontrolled Schauder estimates, as well as a paralinearization result. The rules of the calculus keep their Euclidean forms with $2$ replaced by $d_w$, and $\Theta$ limits the allowed regularities of inputs and outputs. As an application, we establish the well-posedness of the singular (generalized) parabolic Anderson model driven by spatial white noise. After renormalization, the linear equation admits a global solution if $2 \le d_s < 8/3$ and $d_h - d_w < \Theta$, where $d_s$ and $d_h$ are the spectral and Hausdorff dimensions, and the nonlinear equation admits a local solution if, in addition, $\Theta > d_h/4$. Examples include fractals and their products.
\end{abstract}

\tableofcontents

\section{Introduction}\label{sec:introduction}
We extend the first-order paracontrolled calculus of Gubinelli, Imkeller and Perkowski~\cite{GIP15} to compact metric measure spaces $(M,d,\mu)$, including fractals. The calculus was designed for singular stochastic partial differential equations (SPDEs) of the form
\begin{align}
  \partial_t u = - L u + F(u,\xi),
\end{align}
where $-L$ generates a diffusion on $M$ and the noise $\xi$ is too rough for $F(u,\xi)$ to be defined classically. It has been developed on the torus with Fourier analysis~\cite{GIP15} and on manifolds with gradient bounds for the heat kernel~\cite{bailleul2016heat}. On a fractal neither is available. We show that the calculus can nevertheless be carried out, and, as an application, we solve the parabolic Anderson model and its nonlinear generalization driven by spatial white noise.

The first-order calculus of~\cite{GIP15} can be summarised by four rules on the H\"older--Besov scale.
\begin{enumerate}[label=\textup{(\Alph*)},ref=\Alph*]
  \item\label{rule:product} \emph{Product.} A product decomposes as $fg=\Pi_g(f)+\Pi_f(g)+\Pi(f,g)$. The para-product $\Pi_g(f)$ is always defined and has the regularity of $f$ if $g$ is bounded. The resonant term $\Pi(f,g)$ is defined when the regularities of $f$ and $g$ have positive sum.
  \item\label{rule:commutator} \emph{Commutator.} Suppose $g$ has regularity in $(0,1)$ and the regularities of $f$ and $h$ have negative sum. $\mathrm{com}(f,g,h):=\Pi(\Pi_g(f),h)-g\,\Pi(f,h)$ depends continuously on $f,g,h$ provided the sum of their regularities is positive.
  \item\label{rule:paralinearization} \emph{Paralinearization.} For smooth $F$ and $u$ of regularity in $(0,1)$, $F(u)=\Pi_{F'(u)}(u)$ plus a more regular remainder.
  \item\label{rule:heat-flow} \emph{Heat flow.} For $\mathcal L=\partial_t-\Delta$, the heat integral $\mathcal L^{-1}$ gains two orders of regularity. If $f$ has H\"older regularity $\beta\in(0,1)$ in space and $\beta/2$ in time, then $[\mathcal L^{-1},\Pi_f]\zeta$ is $\beta$ orders more regular than $\mathcal L^{-1}\zeta$.
\end{enumerate}
Once the stochastic terms have been constructed, these rules reduce the equation to a deterministic fixed point problem. Note that  this procedure is not tied to the Laplacian or the (locally) Euclidean structure. It is therefore available for every operator $L$ on a space $M$ for which the rules can be established, and the regularity indices in the rules decide the range in which the equation can be solved in this way.

Bailleul and Bernicot~\cites{bailleul2016heat,bailleul2019high} developed a heat semigroup approach for which the rules \eqref{rule:product}--\eqref{rule:heat-flow} are established under Gaussian heat kernel bounds and gradient estimates.
In a recent joint work with Hongyi Chen~\cite{chen2026wick}, the Wick renormalized $\Phi^4$ equation was treated in the Da Prato--Debussche regime~\cite{DPD} under the sub-Gaussian bounds of the heat kernel. The spatial (or parabolic) scale at time $t$ is then $t^{1/d_w}$ rather than $t^{1/2}$, where $d_w$ is the walk dimension, i.e., the heat kernel $p$ satisfies
\[
  p_t(x,y) \asymp t^{-d_h/d_w}\exp\bigl(-c \bigl(\frac{d(x,y)}{t^{1/d_w}}\bigr)^{\frac{d_w}{d_w-1}}\bigr),\qquad t \in(0,1],
\]
where $d_h \ge 1$ is the Hausdorff dimension of the space $(M,d)$.

Here, by following the methods of~\cite{bailleul2016heat} and using analytic infrastructures of~\cite{chen2026wick}, we establish rules~\eqref{rule:product}--\eqref{rule:heat-flow} under sub-Gaussian bounds and a spatial H\"older estimate of order $\Theta\in(0,1]$ for the heat kernel (Assumption~\ref{A:main} and Theorem~\ref{thm:rules_informal}).

The difficulty under the sub-Gaussian setting is that the space often lacks gradient structure and hence pointwise gradient estimates compared to~\cite{bailleul2016heat}. For $d_w >2$, the energy measure $\Gamma(f,f)$, which is a generalization of $|\nabla f|^2\mathrm d\mu$, exists only as a measure which is singular to the reference measure $\mu$. In this article, we prove a version of those estimates for energy measures (Section~\ref{subsec:energy measure}), which are the ingredients needed beyond~\cite{chen2026wick} for a paracontrolled calculus on fractals. Here, the pointwise estimates of gradients in~\cite{bailleul2016heat} are replaced by bounds on the heat semigroup acting on the energy measures, which involve the H\"{o}lder exponent $\Theta$. This is how $\Theta$ enters the resonant term and the commutator. Those estimates are also of interest in their own right.

As an application, we study the generalized parabolic Anderson model (gPAM), driven by spatial white noise $\xi$ and formally given by
\[
  \partial_tu=-Lu+g(u)\,\xi.
\]
The (g)PAM is a standard first example for paracontrolled calculus~\cites{GIP15,bailleul2016heat}. For $g(z)=z$ it is the heat flow of the Anderson Hamiltonian $L-\xi$. Its discrete counterpart on fractal lattices is studied in physics as a model of localisation in non-integer (spectral) dimension (see~\cites{SG96,LTLH26}).
Let $d_s=2d_h/d_w$ be the spectral dimension. For $g(z)=z$ we prove global well-posedness of the renormalised equation when
\[
    2\le d_s<\frac83,\qquad d_h-d_w<\Theta.
\]
For $g\in\mathcal C^4_\R$ we obtain local well-posedness if, in addition, $\Theta>d_h/4$ (Theorem~\ref{thm:pam_informal}).
The upper bound $8/3$ matches the predictions of~\cite[Theorem~5.4]{GIP15} and~\cite[Theorem~1.1]{bailleul2016heat}.
The condition $d_h-d_w<\Theta$ reflects the restriction on the commutator and is automatic in this range when $d_w=2$ and $\Theta=1$.
Surprisingly, on the square $M=F\times F$ of a fractal $F$, the condition $2\le d_s<8/3$ alone suffices for (local) well-posedness of (g)PAM (see Corollary~\ref{cor:pam_squares}).

\paragraph{Related work.}
SPDEs with random field solutions on general metric measure spaces have been studied for more than a decade. Besides the abstract formulation of~\cite{da2014stochastic}, the earliest results use Dirichlet forms~\cite{hinz2013vector} and heat kernel estimates for the semigroup~\cites{hinz2012semigroups,issoglio2015regularity}. On post-critically finite fractals, parabolic SPDEs are treated in~\cites{hambly2017continuous,hambly2018existence,hinz2022approximation} and stochastic wave equations in~\cite{hambly2020damped}; for metric graphs see~\cites{cerrai2017spdes,cerrai2019fast,cerrai2021incompressible,cerrai2024spdes,fan2021stochastic}. On spaces with sub-Gaussian heat kernels, the multiplicative stochastic heat equation is studied in~\cites{baudoin2025parabolic,BCCK26}; see also the lecture notes~\cite{Tin26}. In joint work with Louis Fan and Zhenyao Sun~\cite{FSY26}, a general framework for such solutions and their comparison principles was developed. On the Sierpi\'nski gasket, where $d_s<2$, the dynamical $\Phi^4$ equation arises in~\cite{ChenSYang26} as a scaling limit of Ising--Kac models. The singular $\Phi^4$ equation with a Wick-ordered polynomial interaction on fractals was studied in~\cite{chen2026wick}.

Hairer's theory of regularity structures~\cite{Hai14} organises local expansions by homogeneity and relates them at different base points through the structure group. For the algebraic theory see~\cites{BHZ19,BCCH20}, and for an introduction see~\cite{FHRoughPaths}. Hoshino~\cite{Hos25} gives a semigroup proof of reconstruction and the multilevel Schauder estimate. Together with paracontrolled calculus, the theory has been applied to many singular SPDEs, for instance the KPZ equation~\cite{GP17}, the dynamical sine-Gordon model~\cite{HS16} and the stochastic Yang--Mills equation~\cites{CCHS22,YMH3d,BCao1}. Regularity structures have been developed on manifolds and vector bundles~\cite{HairerSingh} and on homogeneous Lie groups~\cite{MSLieGrp}. Heuristically, the local expansions of this theory generalise the Taylor expansion. Since Taylor expansions are not available on a general metric measure space, we believe that rebuilding the theory in our setting needs new ideas. See~\cites{BH21I,bailleul2021paracontrolledII} for comparisons with regularity structures. Other approaches include the renormalisation group~\cite{Kup16} and flow equations~\cite{duch2025flow}.

On the two-dimensional torus, global well-posedness of gPAM is proved in~\cite{CFW24} with regularity structures and in~\cite{SZZ24} with paracontrolled calculus.
On manifolds, the PAM has been studied in~\cites{bailleul2016heat,DDD19} and the Anderson operator in~\cite{bailleul2025anderson}. See also~\cite{SixPerson_Heisenberg}  on Heisenberg groups, \cite{BDFT23} for the $\Phi^4_3$ measure on compact three-manifolds and~\cite{MP19} for paracontrolled distributions on lattices. In all these works the underlying space is a manifold, a group or a lattice.

\paragraph{Outline.}
The rest of this section states the main results, gives examples (Section~\ref{subsec:pam_window}) and discusses other equations. Section~\ref{sec:prelim} collects the estimates on the heat semigroup and on Besov spaces. Sections~\ref{sec:products} and~\ref{sec:commutator estimates} treat product and commutator estimates, respectively; the energy measure estimates are in Section~\ref{subsec:energy measure}. Section~\ref{sec:paracontrolled_calculus} develops the paracontrolled Schauder and composition estimates. Section~\ref{sec:stationary_pam} constructs the renormalised enhanced noise (Section~\ref{subsec:noise_reference}) and solves (g)PAM.

\subsection{Setting and main results}
Throughout the paper $(M,d)$ denotes a locally compact complete metric space and $\mu$ a Radon measure on $M$ with full support. We refer to the triple $(M,d,\mu)$ as a \emph{metric measure space}. Its diameter is $\mathrm{diam}(M):=\max_{x,y\in M} d(x,y).$ For simplicity, and in order to avoid weighted function spaces, we assume throughout that $(M,d)$ is \textbf{compact}. Without loss of generality we also take $\mathrm{diam}(M)= 1$ and $\mu(M)= 1$.

We write $\mathcal C_M$ for the space of continuous functions on $M$ and, for $p\ge 1$, we abbreviate $L^p_M:=L^p(M,\mu)$. For functions $f,g:M\to\R$, we write $f\lesssim g$ (equivalently $f(x)\lesssim g(x)$ uniformly in $x\in M$) if there is a constant $C>0$ such that $f(x)\le Cg(x)$ for every $x\in M$, and $f\asymp g$ if $f\lesssim g$ and $g\lesssim f$.   For $t,s \in \R$, we denote $t \wedge s:= \min\{t,s\}$ and $t\vee s:=\max\{t,s\}$. Finally we set $\Z_+:=\{0,1,2,\dots\}$ and $\N:=\Z_+\setminus\{0\}$.

We assume that $L$ is a non-negative, densely defined, self-adjoint operator on $L^2_M$ with domain $\mathcal D_2(L)$, and that $-L$ generates a Markov semigroup $(P_t)_{t\ge 0}$, written interchangeably as $e^{-tL}=P_t$. We further assume that $P_t$ is absolutely continuous with respect to $\mu$ for every $t>0$, so that there exists a symmetric, everywhere-defined continuous function $p_t:M\times M\to\R_+$ satisfying
\[
P_tf(x)=\int_M p_t(x,y)f(y)\,\mu(\mathrm dy)
\]
for every non-negative measurable $f$ and every $x\in M$ for which the integral converges. We call $p_t(x,y)$ the \emph{heat kernel} of $L$.

For $c>0$, $t>0$ and $x,y\in M$ we write
\begin{align}\label{ineq:generic g}
    \mathcal G_t(x,y) := t^{-\frac{d_h}{d_w}}\exp\Bigl(-c\bigl({d(x,y)}/{t^{1/d_w}}\bigr)^{\frac{d_w}{d_w-1}}\Bigr) \tag{$\mathrm{HK}_\mathcal G$}
\end{align}
for the sub-Gaussian kernel, with $d_h,d_w\ge 1$ as in Assumption~\ref{A:main} below, and $c$ in the exponent can vary from line to line.

We assume the following for the rest of the paper.

\begin{assumption}\label{A:main}
With $(M,d,\mu)$, $L$ and $(p_t(x,y),\ t>0,\ x,y\in M)$ as above, there exist constants $d_h,d_w $ with $2\le d_w\le d_h+1$ and $\Theta\in(0,1]$ such that the following hold.
\begin{itemize}[leftmargin=4.5em]
  \eqtagitem{$\mathrm{HKE_f}$}{ineq:sgu} Uniformly in $(t,x,y)\in(0,1]\times M^2$,
    $p_t(x,y) \asymp \mathcal G_t(x,y)$,
    for some choice of the constants in the two kernels $\mathcal G$, which may be different.
  \eqtagitem{$\mathrm{HC}_\Theta$}{ineq:holder_kernel} \emph{H\"older regularity.} Uniformly in $t\in(0,1]$ and $x,x',y\in M$ with $d(x,x')\le t^{1/d_w}$,
    \begin{align*}
      |p_t(x,y)-p_t(x',y)|
      \;\lesssim\;
      \bigl({\frac{d(x,x')}{t^{1/d_w}}}\bigr)^{\!\Theta}
      {\mathcal G_t(x,y)}.
    \end{align*}
  \eqtagitem{SC}{eq:s_complete} \emph{Stochastic completeness.} For every $t>0$ and $x\in M$, $\int_M p_t(x,y)\,\mu(\mathrm dy)=1.$
\end{itemize}
\end{assumption}
\begin{remark}\label{rem:assumption_scope}
 Besides compact Riemannian manifolds, Assumption~\ref{A:main} covers metric graphs and a large class of fractals. In fact, for every pair $(d_h,d_w)$ with $2\le d_w\le d_h+1$ there exists a compact geodesic metric measure space, equipped with a Dirichlet form, whose heat kernel satisfies~\eqref{ineq:sgu}; see \cites{murugan2024diffusions,murugan2024heat,barlow2004which} for graphs. Moreover,~\eqref{ineq:sgu} already implies~\eqref{ineq:holder_kernel} for some $\Theta\in(0,1]$ by \cites{barlow2012equivalence,alonso2021besov}. If $d_h<d_w$, then one can take $\Theta\ge d_w-d_h$, with equality for post-critically finite self-similar fractals \cites{barlow2006diffusions,alonso2021besov}. If $d_w\le d_h$, no general lower bound on $\Theta$ is available.
\end{remark}
\begin{remark}
  We do not expect the lower bound in~\eqref{ineq:sgu} to be essential in this paper and all results should hold without it.  We retain it since there are general constructions of spaces with two-sided heat kernel bounds and the theory of Dirichlet forms on such spaces is well developed. In addition, \eqref{eq:G heat comparison} simplifies many calculations.
\end{remark}
\noindent Here, we define the \textbf{spectral dimension} of $(M,d,\mu,L)$ to be
$
  d_s:= 2d_h/d_w.
$
Note that the lower bound in \eqref{ineq:sgu} and \eqref{eq:s_complete} give, uniformly in $0<t\le2$ and $x,y\in M$,
\begin{align}\label{eq:G heat comparison}
    \mathcal G_t(x,y)\lesssim p_{c't}(x,y),\qquad \int_M\mathcal G_t(x,z)\,\mu(\mathrm dz)\lesssim1, \tag{$\mathrm{HKE}_\mathcal G$}
\end{align}
for some $c'\ge1$ depending on the constant in $\mathcal G_t$.

In this article, we set $\mathcal S:=\{ f\in \mathcal C_M:\, L^n f \in \mathcal C_M\text{ for all }n \in \N\}$ and let $\mathcal S'$ be its topological dual.
\begin{definition}[Heat Besov spaces]\label{def:heat-besov}
For integers $k\ge0$ and $b\ge1$, denote $ \gamma_b=(b-1)!$, $p_b(z)=\sum_{j=0}^{b-1}\frac{z^j}{j!}$ for $z \in \mathbb R$ and define $Q_t^{(k)}=(tL)^kP_t,\, P_t^{(b)}=p_b(tL)P_t.$\\
For any integer $k>\max\{\sigma/d_w,0\}$ and $u \in \mathcal{S}$, define
\begin{align}\label{eq:pcs-besov-norm}
    \norm{u}_{\mathcal B_{p,q}^\sigma}:=\inorm{P_1u}_{L^p_M} + \Bigl(\int_0^1 \bigl(t^{-\frac{\sigma}{d_w}}\inorm{Q^{(k)}_t u}_{L^p_M}\bigr)^q\frac{\mathrm{d}t}{t}\Bigr)^{1/q},
\end{align}
with the usual modifications when $p=\infty$ or $q=\infty$. Define $\mathcal{B}^{\sigma}_{p,q}$ to be the completion of $\mathcal{S}$ in the norm $\inorm{\cdot}_{\mathcal{B}_{p,q}^\sigma}$.
\end{definition}

We summarize the estimates in Sections~\ref{sec:products}--\ref{sec:paracontrolled_calculus} that correspond to the calculus rules~\eqref{rule:product}--\eqref{rule:heat-flow}.
\begin{informaltheorem}[Rules of the calculus]\label{thm:rules_informal}
Under Assumption~\ref{A:main}, the following hold for the para-product $\Pi_g(f)$ of Definition~\ref{def:para_product}, the resonant term $\Pi(f,h)$ of~\eqref{eq:resonant term}, the commutator $\mathrm{com}(f,g,h)=\Pi\bigl(\Pi_g(f),h\bigr)-g\,\Pi(f,h)$ and the inverse $\mathcal L^{-1}$ of the heat operator $\mathcal L:=\partial_t+L$.
\begin{enumerate}[label=\textup{(\roman*)}]
  \item \emph{Para-product (Prop~\ref{prop:pe_para})} If $g\in L^\infty_M$ and $f\in\Binf\sigma$ with $\sigma\in(-d_w,d_w)$, then $\Pi_g(f)\in\Binf\sigma$.
  \item \emph{Resonant (Prop~\ref{prop:pe_re},~\ref{prop:pe_re_weak})} Let $f\in\Binf\sigma$ and $h\in\Binf\alpha$ with $\sigma+\alpha>0$. If $\sigma,\alpha<\Theta$, then $\Pi(f,h)\in\Binf{\sigma+\alpha}$. If $\alpha<0$ and $\Theta\le\sigma<d_w$, then $\Pi(f,h)\in\Binf{\sigma'+\alpha}$ for every $\sigma'<\Theta$.
  \item \emph{Commutator (Thm~\ref{thm:commutator estimates})} If $f\in\Binf\alpha$, $g\in\Binf\beta$ and $h\in\Binf\gamma$ with $\alpha\in(-d_w,d_w/2]$, $\beta\in(0,\Theta)$, $\gamma<0$, $\alpha+\gamma<0<\alpha+\beta+\gamma$ and $\alpha+\beta\ne\Theta$, then $\mathrm{com}(f,g,h)\in\Binf{(\alpha+\beta)\wedge\Theta+\gamma}$.
  \item \emph{Paralinearization (Lem~\ref{lem:paralinearization})} If $u\in\Binf \beta$ with $0<\beta<\Theta$ and $F\in\mathcal C^2_\R$, then $F(u)-\Pi_{F'(u)}(u)\in\Binf{2\beta}$.
  \item \emph{Heat flow (Sec~\ref{sec:pc_schauder})} If $\zeta$ is a continuous path in $\Binf{\alpha-d_w}$ with $0<\alpha<d_w$, then $\mathcal L^{-1}\zeta$ is a continuous path in $\Binf\alpha$. If moreover $f$ has regularity $\beta\in(0,\Theta)$ in space and $\beta/d_w$ in time, then $[\mathcal L^{-1},\Pi_f]\zeta$ is a continuous path in $\Binf{\alpha+\beta}$.
\end{enumerate}
\end{informaltheorem}
\noindent On the $n$-dimensional torus, the para-products of~\cite{GIP15} give the corresponding estimates with $d_w=2$ and $1$ in place of $\Theta$ in the conditions on $\beta$. The resonant term and commutator then retain the full sum of the input regularities in their respective ranges~\cite[Lemmas~2.1 and~2.4]{GIP15}. For paralinearization and the time-averaged para-product see~\cite[Lemmas~2.6 and~5.1]{GIP15}.

  \noindent For (g)PAM these estimates give the following result.
\begin{informaltheorem}[Well-posedness of (g)PAM]\label{thm:pam_informal}
  Under Assumption~\ref{A:main}, let $\xi$ be the spatial white noise on $(M,\mu)$ and suppose
  \begin{equation}\label{eq:pam_threshold}
    2\le d_s<\frac{8}{3}\quad \text{ and }\quad d_h - d_w < \Theta.
  \end{equation}
  Take $\alpha<d_w-d_h/2$ sufficiently close to $d_w-d_h/2$ and let $u_0\in\Binf\alpha$.
  \begin{enumerate}[label=\textup{(\roman*)}]
    \item \emph{Local well-posedness (Thm~\ref{thm:pam_main}, Prop~\ref{prop:pam_data_dependence})} Suppose either $g(z)=z$, or $g\in\mathcal C^4_\R$ and $\Theta>d_h/4$. Then the renormalised equation
    \begin{align}\label{eq:pam_intro_dim}
      \partial_tu=-Lu+g(u)\diamond\xi,\qquad u(0)=u_0,
    \end{align}
    has a unique paracontrolled solution up to a maximal time $T_*\in(0,\infty]$. The solution depends continuously on $(u_0,\xi,X\diamond\xi)$. Here $X:=(1+L)^{-1}\xi$ and $X\diamond\xi$ is the renormalised resonance of Proposition~\ref{prop:enhanced_noise}.
    \item \emph{Global well-posedness (Thm~\ref{thm:pam_global})} If $g(z)=z$ for all $z\in\R$, then $T_*=\infty$.
  \end{enumerate}
\end{informaltheorem}

Let us briefly explain the condition~\eqref{eq:pam_threshold} for the linear case ($g(z)=z$) based on Theorem~\ref{thm:rules_informal}.  By Proposition~\ref{prop:noise_regularity}, $(\xi,X) \in \Binf{\alpha - d_w}\times \Binf{\alpha}$ for every $\alpha<d_w - d_h/2$. One seeks a solution of the form $u = \Pi_{u}(X) + u^\sharp$ which has regularity $\alpha$ with $u^\sharp \in \Binf{\alpha+\beta}$ for some $\beta>0$.
 If $d_s \ge 2$, or equivalently $d_h \ge d_w$, then $2\alpha -d_w< 0$, so $u\cdot \xi$ is not defined. The term $\Pi(X,\xi)$ in the commutator is replaced by the renormalised term $X\diamond\xi$ of Proposition~\ref{prop:enhanced_noise}. One needs $\alpha+\beta +\alpha -d_w >0$ to make sense of the resonant term $\Pi(u^\sharp,\xi)$, which implies $d_w - 2\alpha < \beta$.

 The term $\Pi_\xi(u)\in \Binf{2\alpha - d_w}$ in the product decomposition enters $u^\sharp$ through its heat integral. By (v) of Theorem~\ref{thm:rules_informal}, we need $2\alpha - d_w +d_w> \alpha+\beta$, which implies $\beta < \alpha$. Furthermore, the commutator $\mathrm{com}(X,u,\xi)$ is at best in $\Binf{\Theta +\alpha - d_w}$, whose heat integral is also a part of the remainder $u^\sharp$. So, for $u^\sharp$ to have regularity $\alpha+\beta$, we would need $\Theta+\alpha - d_w + d_w>\alpha+\beta$, which implies $\beta< \Theta$. Collecting the three restrictions, we see one needs
 \begin{align*}
  d_w - 2\alpha < \beta < \min\{\alpha,\Theta\}.
 \end{align*}
 Taking $\alpha$ sufficiently close to $d_w - d_h/2$, one sees that such a $\beta$ exists if and only if $d_s<8/3$ and $d_h-d_w<\Theta$.

Here is a good place to point out a difference between our commutator estimate and that of~\cite[Proposition~B.13]{bailleul2016heat}. In the latter, both $\alpha$ and $\beta$ are taken below $\Theta$. In Theorem~\ref{thm:rules_informal}(iii), $\alpha$ is allowed to exceed $\Theta$. This is important for the linear PAM. Indeed, if we were to apply the commutator estimate with $X\in\Binf{\alpha'}$ for some $\alpha'<\Theta$, we would need at least $2\Theta +\alpha - d_w >0$ which would impose the additional condition $\Theta>d_h/4$ even in the linear case.

For nonlinear $g$, this additional condition arises from the paralinearization estimate. Indeed, the term $g(u)-\Pi_{g'(u)}(u)$ is part of the remainder of $g(u)$, and by Theorem~\ref{thm:rules_informal}(iv), it is in $\Binf{\alpha+\beta}$ when $(\alpha+\beta)/2<\Theta$. Since $\alpha+\beta>d_w-\alpha>d_h/2$, this requires $\Theta>d_h/4$.

\subsection{Examples for (g)PAM}\label{subsec:pam_window}
\emph{Smooth space with rough diffusion.} For simplicity, we take $M = \T^2$ and $-Lf = \mathrm{div} (A\nabla f)$ for some measurable, symmetric and uniformly elliptic matrix field $A$. The heat kernel of $L$ satisfies~\eqref{ineq:sgu} and~\eqref{eq:s_complete} with $d_h = d_w = 2$. In this case, condition~\ref{ineq:holder_kernel} holds for $\Theta>0$, since~\eqref{ineq:sgu} already implies~\eqref{ineq:holder_kernel} by~\cites{aronson1967bounds,sturm1996analysis}. Hence condition~\eqref{eq:pam_threshold} holds without further assumption on $A$. If $A$ is H\"{o}lder continuous, then \eqref{ineq:holder_kernel} holds with $\Theta = 1$ (see~\cite[Proposition~C.3]{chen2025operatordependentparacontrolledcalculus}), which is the Lipschitz assumption in~\cite{bailleul2016heat}, and then $\Theta>d_h/4$.

\begin{corollary}\label{cor:pam_rough_coefficients}
  Let $M=\T^2$ and $-Lf=\mathrm{div}(A\nabla f)$ for a measurable, symmetric and uniformly elliptic $A$. Then Theorem~\ref{thm:pam_informal} applies to the linear PAM. If $A$ is H\"older continuous, it applies to the nonlinear model as well.
\end{corollary}
\noindent In comparison, renormalised solutions of the two-dimensional equation are constructed in~\cite{singh2025canonical} for smooth coefficients, and periodic homogenisation is studied in~\cite{chen2024periodicgpam} for $A\in\mathcal C^3$ and in~\cite{hairer2025homogenisationsingularspdes} for $A\in\mathcal C^\gamma$ with $\gamma>1$; measurable $A$ sufficiently close in $L^\infty$ to a H\"older continuous one is treated in~\cite[Appendix~B]{bailleul2016heat}.

\emph{Fractals with sub-Gaussian diffusion.} Another class of examples comes from p.c.f.\ self-similar fractals with a regular harmonic structure and spectral dimension $d_s<2$~\cite[Section~8]{barlow2006diffusions}. There is no lack of examples with $d_s \ge 2$, for example, the Menger sponge~\cites{barlow1999brownian,chen2012bose}, but we lack a sufficient lower bound on $\Theta$ in general. However, the elementary example $\T^2=\T\times\T$ suggests taking products of factors with $d_h<d_w$, where we can estimate $\Theta$.

Let $(F_i,d_i,\mu_i)$ be metric measure spaces satisfying Assumption~\ref{A:main} with parameters $h_i,d_w,\Theta_i$ for $i = 1,2$. Then on $M = F_1\times F_2$ with the product metric, the product measure and the operator $L=L_1+L_2$, Assumption~\ref{A:main} holds with
\begin{align}\label{eq:product fractal dimension rules}
  d_w(M) = d_w,\quad d_h(M) = h_1+h_2,\quad \Theta(M) = \min\{\Theta_1,\Theta_2\},
\end{align}
see also \cite[Section~3]{alonso2021besov}. When $F_1= F_2$ with $h = d_h(F) < d_w$, we may take $\Theta = d_w - h$ by Remark~\ref{rem:assumption_scope}.

\begin{figure}[H]
  \centering
  \includegraphics[width=0.86\linewidth]{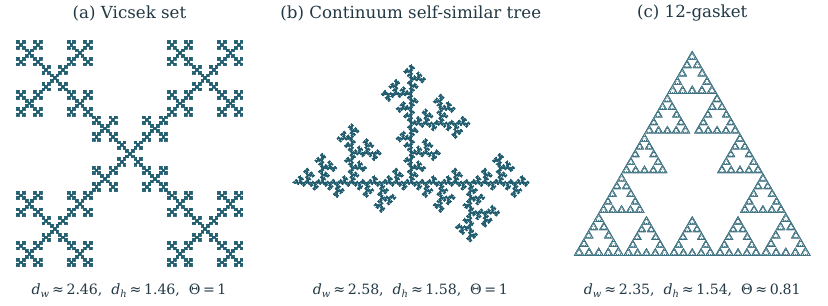}
  \caption{Fractals $F$ whose square $F\times F$ satisfies~\eqref{eq:pam_threshold}. The values under each picture are those of $F$. Sources:
  (a) \cite{baudoin2024heat};
  (b) \cite{bonk2021continuum,kigami1995harmonic};
  (c) \cite{kelleher2015gaps}.}
  \label{fig:pam_fractal_gallery}
\end{figure}

\begin{figure}[H]
  \centering
  \begin{minipage}[c]{0.28\linewidth}
    \centering
    \includegraphics[width=\linewidth]{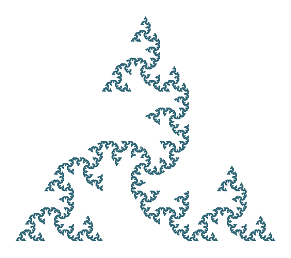}
  \end{minipage}\hspace{2.5em}
  \begin{minipage}[c]{0.50\linewidth}
    \centering\small
    \renewcommand{\arraystretch}{1.25}
    \begin{tabular}{@{}ccccl@{}}
      \hline
      $\gamma$ & $d_h$ & $d_w$ & $\Theta$ & same $d_w$ as\\
      \hline
      $1/3$ & $\approx1.26$ & $\approx2.26$ & $1$ & \\
      $\approx0.22$ & $\approx1.32$ & $\approx2.32$ & $1$ & Sierpi\'nski gasket\\
      $\approx0.15$ & $\approx1.38$ & $\approx2.38$ & $1$ & $9$-gasket\\
      $\approx0.12$ & $\approx1.40$ & $\approx2.40$ & $1$ & hexagasket\\
      \hline
    \end{tabular}
  \end{minipage}
  \caption{The Sierpi\'nski spiral $S_\gamma$, $\gamma\in(0,1/3]$, with the harmonic structure of \cite[Example~20.12]{kigami2012resistance}.
  The parameter $\gamma$ changes the metric and measure, hence $d_h$ and $d_w$, while the set itself stays fixed. Here $d_h$ solves $3((1-\gamma)/2)^{d_h}+\gamma^{d_h}=1$, $d_w=d_h+1$ and $\Theta=1$, and $S_\gamma\times S_\gamma$ satisfies~\eqref{eq:pam_threshold} for every $\gamma$.}
  \label{fig:pam_spiral}
\end{figure}

\begin{corollary}\label{cor:pam_squares}
  If $F$ satisfies Assumption~\ref{A:main} and $d_s(F)<4/3$, then Theorem~\ref{thm:pam_informal} applies to both the linear and the nonlinear model on $F\times F$.
\end{corollary}
\noindent Figures~\ref{fig:pam_fractal_gallery} and~\ref{fig:pam_spiral} list a few examples for which Corollary~\ref{cor:pam_squares} applies.

\begin{lemma}\label{lem:examples_squares}
Let $F$ be one of the three fractals of Figure~\ref{fig:pam_fractal_gallery} or a Sierpi\'nski spiral $S_\gamma$ of Figure~\ref{fig:pam_spiral} with $\gamma\in(0,1/3]$. Then $M=F\times F$ satisfies~\eqref{eq:pam_threshold} and $\Theta>d_h/4$. Hence Theorem~\ref{thm:pam_informal} applies on $M$, for the linear and for the nonlinear equation.
\end{lemma}
\begin{figure}[H]
  \centering
  \includegraphics[width=0.86\linewidth]{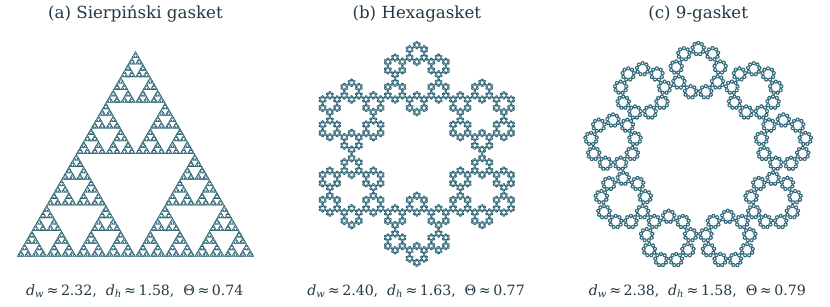}
  \caption{Fractals $F$ whose square does not satisfy~\eqref{eq:pam_threshold}: the spectral dimension $4d_h/d_w$ of $F\times F$ is approximately $2.73$ for (a) and $2.72$ for (b), and it is equal to $\frac83$ for (c). The values under each picture are those of $F$. Source: \cite{kelleher2015gaps}.}
  \label{fig:pam_fractal_products}
\end{figure}
Comparing the parameters with \eqref{eq:pam_threshold} we obtain the following.
\begin{lemma}\label{lem:examples_products}
Let $F$ be one of the three fractals of Figure~\ref{fig:pam_fractal_products} and $S_\gamma$ be the Sierpi\'nski spiral of Figure~\ref{fig:pam_spiral} with the same walk dimension as $F$. Then $M=F\times S_\gamma$ satisfies~\eqref{eq:pam_threshold} and $\Theta>d_h/4$. Hence Theorem~\ref{thm:pam_informal} applies on $M$, for the linear and for the nonlinear equation.
\end{lemma}

\begin{figure}[H]
  \centering
  \includegraphics[width=0.57\linewidth]{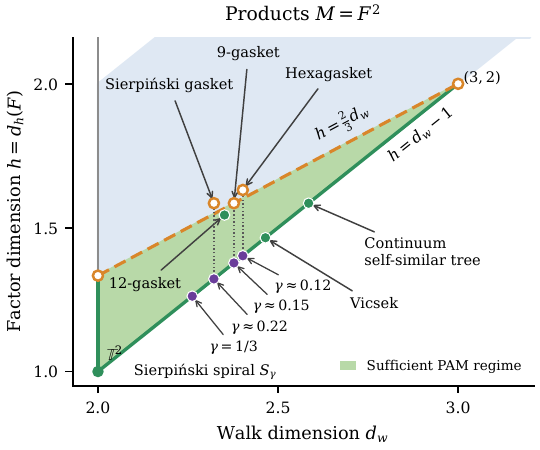}
  \caption{
  Hausdorff dimension $h$ and walk dimension $d_w$ of the factor $F$. The blue and green regions together show the admissible pairs with $d_w-1\le h<d_w$~\cites{murugan2024diffusions,barlow2004which}. In the green region $3h<2d_w$, so Theorem~\ref{thm:pam_informal} applies on $F\times F$ (Corollary~\ref{cor:pam_squares}). Filled points lie in the green region. Open points lie outside it.
  }
  \label{fig:pam_regime}
\end{figure}

\subsection{Discussions of other equations and extensions}
  We discuss three directions beyond the present paper: an equation to which the rules of Theorem~\mbox{\ref{thm:rules_informal}} apply in the same way, an equation which needs more than these rules, and a higher order calculus.

\emph{The dynamical $\Phi^4$ model.} Consider the $\Phi^4$ equation on $M = F^3$, where $F$ satisfies Assumption~\ref{A:main} with $h = d_h(F) < d_w$:
\[
  \partial_tu = -Lu - u^3 +\dot{\xi},
\]
where $\dot{\xi}$ is the space-time white noise on $M$. Here $d_s = d_s(M) = 6h/d_w \ge 3$. Take $X = \mathcal L^{-1}\dot{\xi}$ and let $X^{:2:}$ be its second Wick power. Then $X^{:2:}$ plays the role of $\xi$ in~\eqref{eq:pam_intro_dim}, and $\mathcal L^{-1}X^{:2:}$ has regularity $\alpha =d_w(4-d_s)/2$ up to a small loss. Since $\Theta\ge d_w-h\ge\alpha$, the condition $d_w - 2\alpha < \beta< \min\{\alpha,\Theta\}$ can be realized precisely when $3\alpha >d_w$, or equivalently, $d_s < 10/3$. Following the arguments in~\cite[Section~7]{GH21} for the fractional $\Phi^4_3$ model (where $d_s=3/\gamma$ for $(-\Delta)^\gamma$ in three dimensions), we expect the equation can be treated for $d_s<22/7$. Extending to $d_s<10/3$ should be possible within the first order calculus with further renormalisations. In the Euclidean setting, the fractional $\Phi^4_3$ model is studied in the full subcritical regime, which corresponds to $d_s<4$, in~\cites{DGRfracPhi4,EW24}. We leave the construction of the stochastic terms and the proof of well-posedness to future work.

\emph{The KPZ equation.} Gubinelli and Perkowski~\cite{GP17} solved the renormalised KPZ equation on the circle with the first-order paracontrolled calculus. Under Assumption~\ref{A:main}, the equation formally reads
\[
  \partial_t u = -L u + \Gamma(u,u) +\dot{\xi},
\]
where $\dot{\xi}$ is the space-time white noise and $\Gamma$ is the energy measure of Section~\ref{subsec:energy measure}, which replaces the square of the gradient. On the circle, where $d_w= 2$, the nonlinearity $(\partial_x u)^2$ can be handled by the product rule. When $d_w>2$, this is no longer the case: even for smooth $u$, $\Gamma(u,u)$ is singular with respect to $\mu$~\cite{kajino2020singularity}, and such a nonlinearity is beyond the scope of the present calculus. Nevertheless, when $d_s<2$, the Cole--Hopf solution can still be defined due to the strict positivity result in~\cite{FSY26} for the multiplicative stochastic heat equation.

\emph{Higher order expansions.} Bailleul and Bernicot~\cite{bailleul2019high} developed a higher order paracontrolled calculus and treated gPAM on $3$-dimensional closed manifolds. One ingredient of their calculus is a first order Taylor expansion in space, with remainder of order $d(x,y)^\sigma$, $\sigma\in(1,2)$ (\cite[Section~3.1.2 and Appendix~A, (A.8)]{bailleul2019high}). On the torus, Bruned and Moench~\cite{BM26} give a general paracontrolled ansatz for subcritical parabolic singular SPDEs and prove local well-posedness, and the proofs also use local expansions with polynomials. It is unclear whether such expansions are possible on fractals.

\subsection*{Acknowledgments}

The author thanks Isma\"el Bailleul for helpful discussions on the framework of paracontrolled calculus and its application to PAM, and Fabrice Baudoin and Mathav Murugan for discussions about analysis on fractals. The author is also grateful to Fabrice Baudoin and the other organizers of the 2026 Aarhus Summer School in Analysis and Probability and the Heat Kernels and Stochastic Analysis conference for the opportunity to discuss this work.

\subsection*{Use of AI tools}

The author carried out most mathematical arguments and calculations by hand. AI tools assisted with routine calculations, checks for correctness, the preparation of figures and simulations, and literature searches. They also helped refine the writing style and reorganize proofs under the author's direction. The author checked the output and takes full responsibility for the content of this paper.

\section{Heat semigroup and Besov spaces}\label{sec:prelim}

In this section we collect the estimates on the heat semigroup and on Besov spaces that are used throughout the paper. We first introduce heat blocks (Definition~\ref{def:heat block orders}), which include the operators $Q^{(k)}_t$ and $P^{(b)}_t$ of Definition~\ref{def:heat-besov}, and record the cancellation effects of their composition (Lemma~\ref{lem:pcs-direct-blocks} and Corollary~\ref{cor:heat-block-bounds}). We then state a H\"older-type bound for $P^{(b)}_t$ (Lemma~\ref{lem:mollified holder}) and two elementary properties of the kernel $\mathcal G$ (Lemma~\ref{lem:kernel facts}). The remaining results (Proposition~\ref{prop:holder=besov}, Lemmas~\ref{lem:pcs-smoothing} and~\ref{lem:besov-completion}) concern the Besov spaces and are taken from \cite{chen2026wick} or are slight modifications of results there. The proofs are given in Appendix~\ref{subsec:proofs prelim}.

\noindent Recall $Q^{(k)}_t$ and $P^{(b)}_t$ from Definition~\ref{def:heat-besov}. For $b \in \N$ they are related by
\begin{align}\label{eq:partial_t of P equals Q}
    t\partial_tP^{(b)}_t = -\gamma_b^{-1} Q_t^{(b)}.
\end{align}
The following definition will be convenient later.
\begin{definition}[Heat blocks]\label{def:heat block orders}
For $k\in\Z_+$, a \textbf{heat block of cancellation order $k$} is a family $\mathcal Q=(\mathcal Q_t)_{t>0}$ of the form $\mathcal Q_t=(tL)^kp(tL)P_t$ for some fixed real polynomial $p$. We set $\mathcal{HC}^k$ as the collection of heat blocks of cancellation order $k$ for $k =0,1,\dots$ and set $\mathcal{HC} := \mathcal{HC}^0$.
\end{definition}
\noindent Note that $tL\mathcal{HC}^k \subset \mathcal{HC}^{k+1}$, while $t\partial_t$ preserves $\mathcal{HC}^k$. If $\mathcal Q^i\in\mathcal{HC}^{k_i}$ for $i=1,2$, then $\mathcal Q_t^1\mathcal Q_t^2=\widetilde{\mathcal Q}_{2t}$ for some $\widetilde{\mathcal Q}\in\mathcal{HC}^{k_1+k_2}$.
The following lemma records the cancellation properties when composing multiple heat blocks of different orders.
\begin{lemma}\label{lem:pcs-direct-blocks}
  Let $N\ge1$, let $a_1,\dots,a_N\ge0$ be fixed integers, and fix $\mathcal Q^{(i)}\in\mathcal{HC}^{a_i}$ for $i=1,\dots,N$. Set $a:=\sum_{i=1}^Na_i$ and $t_{\sum}:=\sum_{i = 1}^N t_i$. Then there exist an integer $m\ge0$ and coefficients $b_j=b_j(t_1,\dots,t_N)$ such that, for all $t_1,\dots,t_N>0$,
  \begin{align}\label{eq:pcs-composite-identity}
    \mathcal Q^{(1)}_{t_1}\cdots\mathcal Q^{(N)}_{t_N}=\sum_{j=0}^{m}b_j\,Q^{(a+j)}_{t_{\sum}},
    \qquad
    |b_j|\lesssim\prod_{i=1}^N\pr{\frac{t_i}{t_{\sum}}}^{a_i}.
  \end{align}
  Consequently, if $K_{t_1,\dots,t_N}$ is the integral kernel of $\mathcal Q^{(1)}_{t_1}\cdots\mathcal Q^{(N)}_{t_N}$, then for each $T>0$,  it holds uniformly in $x,y \in M$ and $0 < t_1,\dots, t_N \le T$ that
  \begin{align}\label{eq:pcs-composite-kernel}
    |K_{t_1,\dots,t_N}(x,y)|+t_{\sum}|L_y K_{t_1,\dots,t_N}(x,y)| \lesssim
    \Bigl[\prod_{i=1}^N\pr{\frac{t_i}{ t_{\sum}}}^{a_i}\Bigr]
    \mathcal G_{t_{\sum}}(x,y).
  \end{align}
  \noindent In particular, let $\mathcal Q\in\mathcal{HC}^1$. For $-d_w<\sigma<d_w$, $v\in\Binf{\sigma}$, $0<s\le1$ and $0\le t\le T$,
  \begin{align}\label{eq:pcs-direct-input}
  \norm{\mathcal Q_sP_t v}_{L^\infty_M}
  \lesssim_T s(s+t)^{\sigma/d_w-1}\norm{v}_{\Binf{\sigma}}.
  \end{align}
\end{lemma}

\begin{corollary}[Heat-block bounds]\label{cor:heat-block-bounds}
Let $k\in\Z_+$, fix $\mathcal Q\in\mathcal{HC}^k$, and let
$\sigma\in\R$.
\begin{enumerate}[label=(\alph*)]
 \item Uniformly in $t >0$,
 $
  \norm{\mathcal Q_t}_{L^\infty_M\to L^\infty_M}
  +\norm{\mathcal Q_t}_{\Binf{\sigma}\to\Binf{\sigma}}
  \lesssim1.
 $
 \item For $\sigma<kd_w$,  it holds uniformly in $t \in (0,1]$ and $u \in \Binf{\sigma}$ that
 $
  \norm{\mathcal Q_tu}_{L^\infty_M}
  \lesssim t^{\sigma/d_w}\norm{u}_{\Binf{\sigma}}.
 $
\end{enumerate}
\end{corollary}

\noindent For $0<\beta\le1$, let $\mathcal C_M^\beta$ be the space of continuous functions with finite metric H\"older norm
\[
 \norm{g}_{\mathcal C_M^\beta}
 :=\norm{g}_{L^\infty_M}
   +\sup_{0<d(x,y)\le1}\frac{|g(x)-g(y)|}{d(x,y)^\beta}.
\]

\begin{lemma}\label{lem:mollified holder}
  Let $b_1,b_2 \in \N$ and $\beta \in (0,1]$.  Uniformly in $t,s \in [0,1]$, $x,y \in M$ and $g \in \mathcal B^\beta_\infty \cap \mathcal C^\beta_M$, $\abs{P_s^{(b_1)} g(x) - P^{(b_2)}_t g(y)} \lesssim (t\vee s)^{\beta/d_w} \norm{g}_{\Binf{\beta}}+ d(x,y)^\beta \norm{g}_{\mathcal C_M^\beta}.$
\end{lemma}

\begin{lemma}\label{lem:kernel facts}
  The following hold uniformly in $0<s,t\le2$ and $x,y\in M$,
  \begin{enumerate}[label=\textup{(\roman*)},ref=\textup{(\roman*)}]
    \item\label{item:kf-absorb} For each $a \ge 0$, $d(x,y)^a\,\mathcal G_t(x,y)\lesssim t^{a/d_w}\mathcal G_t(x,y)$ and $t^{-d_h/d_w}\mathcal G_t(x,y)\lesssim\mathcal G_t(x,y)^2$;
    \item\label{item:kf-convolution} $\int_M\mathcal G_s(x,z)\,\mathcal G_t(z,y)\,\mu(\mathrm dz)\lesssim\mathcal G_{s+t}(x,y)$.
  \end{enumerate}
\end{lemma}

\begin{prop}{\cite[Proposition 3.7]{chen2026wick}}\label{prop:holder=besov}
Recall $\Theta\in (0,1]$ in \eqref{ineq:holder_kernel} and assume $\sigma \in (0,\Theta)$. Then it holds uniformly for $f\in \Binf{\sigma}$ that
$
  \inorm{f}_{\mathcal B^\sigma_{\infty}} \asymp \inorm{f}_{\mathcal C^\sigma_{M}}.
$
\end{prop}

\noindent The next lemma is a slight modification of \cite[Lemma~3.5, first part]{chen2026wick}; we omit its proof.

\begin{lemma}[Semigroup smoothing]\label{lem:pcs-smoothing}
Let $\sigma\le\sigma'$ be real, $u\in\Binf{\sigma}$ and $t>0$. Then
$P_tu\in\Binf{\sigma'}$ and $\norm{P_tu}_{\Binf{\sigma'}}
 \lesssim(1\wedge t)^{(\sigma-\sigma')/d_w}\norm{u}_{\Binf{\sigma}} .$
\end{lemma}

\noindent The following lemma gives a criterion for membership in Besov spaces; its proof is similar to that of \cite[Lemma 3.6]{chen2026wick}.
\begin{lemma}\label{lem:besov-completion}
Let $\alpha\in\R$ and $\varepsilon>0$. If $u\in\mathcal S'$ has $\inorm{u}_{\Binf{\alpha+\varepsilon}}<\infty$, then $u\in\Binf{\alpha}$.
\end{lemma}

\noindent The following corollary is a direct consequence of Lemma~\ref{lem:besov-completion} and~\cite{richman2000fundamental}*{Theorem~4}.
\begin{corollary}\label{cor:besov-extension}\label{rem:besov-membership}
Let $n\in\N$, $\alpha_1,\ldots,\alpha_n,\sigma\in\R$ and $F:\mathcal S^n\to\mathcal S'$. Suppose that the following hold.
\begin{enumerate}[label=\textup{(\roman*)},ref=\textup{(\roman*)}]
  \item\label{item:besov-extension-membership} For every $f\in\mathcal S^n$, there exists $\varepsilon>0$ such that $\inorm{F(f)}_{\Binf{\sigma+\varepsilon}}<\infty$.
  \item\label{item:besov-extension-continuity} $F$ is uniformly continuous on bounded subsets of $\mathcal S^n$ under the norms of $\prod_{i = 1}^n \Binf{\alpha_i}$ and $\Binf{\sigma}$.
\end{enumerate}
Then $F$ extends uniquely to a continuous map $F:\Binf{\alpha_1}\times\cdots\times\Binf{\alpha_n}\longrightarrow\Binf{\sigma}$.
\end{corollary}

\section{Product estimates}\label{sec:products}
In Section~\ref{subsec:energy measure} we recall the Dirichlet form associated with $L$ and its energy measure, and state three estimates of energy measures. In Section~\ref{sec:sub_para_decomposition} we recall the para-product decomposition of a product and the corresponding estimates from \cite{chen2026wick} (see also \cite{bailleul2016heat}), and we extend the resonance estimate to a wider range of regularity indices in Proposition~\ref{prop:pe_re_weak}.

From this section onward, we fix a sufficiently large integer $b\ge3$ and suppress it in the notation. We write
\[
 \mathsf P_t:=P_t^{(b)},\qquad
 \mathsf Q_t:=Q_t^{(b-1)},\qquad
 c_\Pi:=\gamma_b^{-1}.
\]
Note that $\mathsf P_t$ is not the heat semigroup $P_t=e^{-tL}$. Implicit constants may depend on $b$.

\subsection{Dirichlet form and energy measure}\label{subsec:energy measure}
We recall the basic facts about Dirichlet forms and the energy measure, which are used in this section and in Section~\ref{sec:commutator estimates}. For a systematic treatment of Dirichlet forms we refer to \cite{FukushimaDF,chen2012symmetric,ma2012introduction}.

Recall from Section~\ref{sec:introduction} that $L$ is a non-negative self-adjoint operator on $L^2_M$ with domain $\mathcal D_2(L)$, and that $-L$ generates the Markov semigroup $(P_t)_{t\ge0}$. We associate with $L$ the symmetric bilinear form
\begin{align*}
    \mathcal F:=\mathcal D(L^{1/2}),\qquad
    \mathcal E(u,v):=\langle L^{1/2}u,L^{1/2}v\rangle_{L^2_M},\quad u,v\in\mathcal F.
\end{align*}
Then $\mathcal D_2(L)\subset\mathcal F$ and $\mathcal E(u, v) = \langle L u, v\rangle_{L^2_M}$ for $u \in \mathcal D_2(L)$, $v \in \mathcal F$ (see \cite[Theorem~1.3.1]{FukushimaDF} and \cite[Chapter~IX]{yosida2012functional}). We write $\mathcal D_\mathcal C(L):=\{u\in\mathcal D_2(L)\cap\mathcal C_M:\ Lu\in\mathcal C_M\}$ for the domain of $L$ in $\mathcal C_M$. Since $(P_t)_{t\ge0}$ is Markovian, $(\mathcal E,\mathcal F)$ is a Dirichlet form \cite[Theorem~1.4.1]{FukushimaDF}, and under Assumption~\ref{A:main} it is regular and strongly local; see \cite{baudoin2024heat}.

The energy measure $\Gamma(u,v)$ plays the role of $\nabla u\cdot\nabla v\,\mathrm dx$ on $\R^n$ or $\T^n$, where $\Delta(uv)=u\,\Delta v+v\,\Delta u+2\,\nabla u\cdot\nabla v$. For $L$ one has, formally,
\begin{align}\label{eq:dform product rule energy meausre def}
    -L(uv)=-u\,Lv-v\,Lu+2\,\Gamma(u,v).
\end{align}
This is only formal: when $d_w>2$ the measure $\Gamma(u,v)$ is singular with respect to $\mu$ under Assumption~\ref{A:main} (see \cite[Theorem~2.13(a)]{kajino2020singularity}), and the domain of $L$ is not an algebra (see \cite{ben1999not}), so $L(uv)$ need not exist as a function. The precise meaning of \eqref{eq:dform product rule energy meausre def} is the weak formulation \eqref{eq:energy measure def} below, which we now recall.

For every $u, v \in \mathcal F \cap L^\infty_M$, there exists a unique finite signed Radon measure $\Gamma(u,v)$ on $M$, called the \emph{energy measure} of $u$ and $v$, determined by the identity
\begin{align}\label{eq:energy measure def}
    \int_M \varphi \, \mathrm d \Gamma(u,v)
    = \frac{1}{2}\pr{\mathcal E(\varphi u, v) + \mathcal E(\varphi v, u) - \mathcal E(\varphi, uv)},
    \qquad \varphi \in \mathcal F \cap \mathcal C_M.
\end{align}
The construction extends by truncation to arbitrary $u,v \in \mathcal F$; see \cite[Section~3.2]{FukushimaDF}. We write $\Gamma(f):=\Gamma(f,f)$ for $f\in\mathcal F$. By \cite[Lemma 5.4.3]{FukushimaDF} (see also \cite[Lemma 2.6]{hino2010energy}), we have the following Cauchy--Schwarz inequality for energy measures: for $u,v \in \mathcal F$ and arbitrary Borel measurable $f,g$ on $M$,
\begin{align}\label{ineq:cs for energy measure}
    \int_M \abs{fg} \mathrm d\abs{\Gamma\pr{u,v}} \le \Bigl({\int_M f^2 \mathrm d\Gamma(u)}\Bigr)^{1/2}\Bigl({\int_M g^2 \mathrm d\Gamma(v)}\Bigr)^{1/2}.
\end{align}

Since $(\mathcal E,\mathcal F)$ is strongly local, $\mathcal E(u,v) = \int_M \mathrm d\Gamma(u,v)$ (see \cite[Lemma~3.2.3]{FukushimaDF}). Moreover, $\Gamma$ satisfies the Leibniz rule
\begin{align}\label{eq:leibniz rule}
    \mathrm d \Gamma(\varphi v,u) = \varphi\, \mathrm d\Gamma(v,u) + v\, \mathrm d\Gamma(\varphi,u),
    \qquad \varphi, \,u,\,v \in \mathcal F \cap L^\infty_M,
\end{align}
see \cite[Theorem~3.2.2]{FukushimaDF} or \cite[Chapter~4]{chen2012symmetric}. Therefore, if in addition $u \in \mathcal D_2(L)$, we see
\begin{align}\label{eq:weak ibp}
    \int_M \varphi \,\mathrm d\Gamma(v,u) = \int_M \varphi \, v \, Lu \,\mathrm d\mu - \int_M v \,\mathrm d\Gamma(\varphi, u).
\end{align}

Since $\Gamma$ plays the role of the dot product of gradients, the product estimates below and the estimates in Section~\ref{sec:commutator estimates} require substitutes for the classical gradient bounds (see~\cite{baudoin2026li} for Gaussian gradient bounds
on Dirichlet spaces). Here we collect three such estimates for later use; their proofs are given in Appendix~\ref{subsec:proofs products}. The first one, Lemma~\ref{lem:centered energy}, is a Caccioppoli-type inequality: it controls the energy of $u$ at scale $t$ by $Lu$ and the oscillation of $u$.
\begin{lemma}\label{lem:centered energy}
  There exists $c>0$ such that, uniformly in $x\in M$, $0<t\le1$ and $u\in\mathcal D_2(L)\cap\mathcal C_M$,
\begin{align}\label{ineq:CE centered energy}
 tP_{t}\Gamma(u)(x)
 \lesssim P_{ct}(|tLu|^2)(x)
         +P_{ct}(|u-u(x)|^2)(x).
\end{align}
\end{lemma}
\noindent The next lemma replaces the gradient bound $\iabs{\nabla_yp_s(x,y)}\lesssim s^{-1/2}\mathcal G_s(x,y)$ of the heat kernel.
\begin{lemma}\label{lem:resonance localized energy pairing}
  Let $\mathcal P\in\mathcal{HC}$. Then it holds uniformly in $s\in(0,2]$, $x,y\in M$, $u\in\mathcal F$ and Borel functions $\varphi\ge0$ on $M$ that
  \begin{align}
    \bigl[P_s\Gamma(\mathcal P_s(x,\cdot))(y)\bigr]^{1/2}&\lesssim s^{-1/2}\mathcal G_s(x,y),\label{ineq:reson_loc_energy_main}\\
    \int_M\varphi(y)\,|\Gamma(u,\mathcal P_s(x,\cdot))|(\mathrm dy)&\lesssim s^{-1/2}\Bigl[\int_M\mathcal G_s(x,y)\varphi(y)^2\,\Gamma(u)(\mathrm dy)\Bigr]^{1/2}.\label{ineq:reson_loc_weighted}
  \end{align}
\end{lemma}

\noindent The next lemma, similar to \cite[Theorem 4.5]{chen2026wick}, replaces the bound $\iabs{\nabla\mathcal P_sf}\lesssim s^{(\alpha-1)/2}\inorm{f}_{\mathcal C^\alpha}$ for a heat block applied to a H\"older function. This is also where the H\"older regularity \eqref{ineq:holder_kernel} of the heat kernel comes in.
\begin{lemma}\label{lem:gamma besov ts}
Let $\alpha \in (-\infty, \Theta)$,  $\mathcal P \in \mathcal{HC}$. Then it holds uniformly in $t,s \in (0,1]$ and $f \in \mathcal B_\infty^\alpha$ that
\begin{align*}
    \|{s\mathcal G_t \Gamma\bigl({\mathcal P_sf}\bigr)}\|_{L^\infty_M} \lesssim\bigl({t/s+ \pr{s/t}^{1-\frac{2\Theta}{d_w}} }\bigr)s^\frac{2\alpha}{d_w} \norm{f}_{\Binf{\alpha}}^2.
\end{align*}
Furthermore, let $\kappa<d_w$ and $\mathcal Q^1 \in \mathcal{HC}^1$.
Then, uniformly in $t,s\in(0,1]$ and $f\in\Binf{\kappa}$,
\begin{align}\label{ineq:gamma-positive-block}
    \inorm{s\mathcal P_t\Gamma(\mathcal Q^1_sf)}_{L^\infty_M}
    \lesssim \pr{1+s/t}s^{2\kappa/d_w}
    \inorm{f}_{\Binf{\kappa}}^2.
\end{align}
In particular, if $s\le t$, then
$\inorm{\mathcal P_t\Gamma(\mathcal Q^1_sf)}_{L^\infty_M}^{1/2}
\lesssim s^{\kappa/d_w-1/2}\inorm{f}_{\Binf{\kappa}}$.
\end{lemma}
\subsection{Para-products and resonant term}\label{sec:sub_para_decomposition}
On $\R^n$, Bony's decomposition writes a product as $fg=\Pi_gf+\Pi_fg+\Pi(f,g)$ in terms of their  Littlewood--Paley blocks. The para-product $\Pi_gf$ is always well defined and inherits the regularity of $f$ if $g$ is bounded, whereas the resonant term $\Pi(f,g)$ is defined when the regularities of $f$ and $g$ add up to a positive number. Here, we first recall a similar decomposition with the heat blocks $\mathsf{P}_t$ and $\mathsf{Q}_t$ in place of the Littlewood--Paley blocks in \cites{chen2026wick,bailleul2016heat}.

The para-products are written with the two pairs of operators
\begin{align}\label{eq:heat block pairs}
 (\mathcal Q_t^{1,1},\mathcal Q_t^{1,2})=((tL)\mathsf P_t,\mathsf Q_t),
 \qquad
 (\mathcal Q_t^{2,1},\mathcal Q_t^{2,2})=(\mathsf Q_t,(tL)\mathsf P_t).
\end{align}
Each family $\mathcal Q^{j,i}$ belongs to $\mathcal{HC}^1$.

\begin{definition}\label{def:para_product}
For $f\in\Binf\sigma$ with $\sigma>0$ and $g\in\mathcal C_M$, we define their \textbf{para-product} by
\begin{align}
  {\Pi_g}(f)
  &=c_\Pi\sum_{j=1}^2\int_0^1
 \mathcal Q_t^{j,1}(\mathcal Q_t^{j,2}f\cdot\mathsf P_tg)
 \frac{\mathrm dt}{t},\label{eq:CE repaired full paraproduct}
\end{align}
where the integral converges absolutely in $L^\infty_M$ by Corollary~\ref{cor:heat-block-bounds}.
\end{definition}
\noindent With this notation, Calderon's reproducing formula for $f,g \in \mathcal S$ becomes the point-wise identity
\begin{equation}\label{Calderon Paraproduct Formula}
  fg = {\Pi_g}(f) + {\Pi_f}(g) +{\Pi}(f,g) + {\Delta_{-1}}(f,g),
\end{equation}
with the ``low-frequency tail" $\Delta_{-1}(f,g):= {\mathsf P_1}\left({{\mathsf P_1}f} \cdot {\mathsf P_1} g \right)$ and the ``resonant term"
\begin{equation}\label{eq:resonant term}
    \begin{aligned}
    {\Pi}(f,g)
    &={-c_\Pi\sum_{j=1}^2\int_0^1\mathsf P_t\bigl(\mathcal Q_t^{j,2}f\cdot\mathcal Q_t^{j,1}g\bigr)\frac{\mathrm dt}{t}}{{}+2c_\Pi\sum_{(\mathcal P^1,\mathcal P^2,\mathcal P^3)}\int_0^1t\,\mathcal P_t^1\Gamma\bigl(\mathcal P_t^2f,\mathcal P_t^3g\bigr)\frac{\mathrm dt}{t},}
    \end{aligned}
\end{equation}
where the last sum is over the three triples
$
  \{(\mathsf P_t,\mathsf Q_t,\mathsf P_t),\,(\mathsf P_t,\mathsf P_t,\mathsf Q_t),\,(-\mathsf Q_t,\mathsf P_t,\mathsf P_t)\}
$
of heat blocks in $\mathcal{HC}$. Finally, since $\mathcal Q_t^{j,1}\mathcal Q_t^{j,2} =(tL)\mathsf Q_t\mathsf P_t$, we have the following identity
\begin{align}\label{eq:CE repaired normalization}
 c_\Pi\sum_{j=1}^2\int_0^1 \mathcal Q_t^{j,1}\mathcal Q_t^{j,2}f\frac{\mathrm dt}{t}
 =-\int_0^1\partial_t(\mathsf P_t)^2f\,\mathrm dt
 =f-(\mathsf P_1)^2f.
\end{align}

We recall the para-product and resonance estimates of~\cite{chen2026wick}.
\begin{prop}{\cite[Proposition 4.7]{chen2026wick}}\label{prop:pe_para}
  Suppose $\alpha\in(-d_w,d_w)$.
  \begin{itemize}
    \item Uniformly in $g \in L^\infty_M$ and $f \in \mathcal B^\alpha_{\infty}$, we have
      $
        \inorm{{\Pi_g}(f)}_{\mathcal B^\alpha_{\infty}} \lesssim \inorm{g}_{L^\infty_M} \inorm{f}_{\mathcal B^\alpha_{\infty}}.
        $
    \item If $\beta<0$ and $\alpha + \beta \in (-d_w ,d_w)$, then uniformly in $g \in \mathcal B^\beta_{\infty}$ and $f \in \mathcal B^\alpha_{\infty}$ we have
      $
        \inorm{{\Pi_g}(f)}_{\mathcal B^{\alpha+\beta}_{\infty}} \lesssim \inorm{g}_{\mathcal B^\beta_{\infty}} \inorm{f}_{\mathcal B^\alpha_{\infty}}.
      $
  \end{itemize}
  \end{prop}
  \begin{prop}{\cite[Proposition 4.8]{chen2026wick}}\label{prop:pe_re}
  For any $\alpha, \beta \in (-\infty,\Theta)$ with $\alpha+\beta>0$,   we have, uniformly in $f \in \mathcal B^\alpha_{\infty}$ and $g \in \mathcal B^\beta_{\infty}$,
  $
    \norm{{\Pi}(f,g)}_{\mathcal B^{\alpha+\beta}_{\infty}} \lesssim \norm{f}_{\mathcal B^\alpha_{\infty}} \norm{g}_{\mathcal B^\beta_{\infty}}.
  $
\end{prop}

\noindent Consequently, the spaces $\Binf\alpha$ with $0<\alpha<2\Theta$ are Banach algebras.
\begin{lemma}\label{lem:besov_product}
  Let $\alpha\in(0,2\Theta)$. Then it holds uniformly in $f,h\in\Binf\alpha$ that $fh\in\Binf\alpha$ and
  \begin{align*}
    \norm{fh}_{\Binf\alpha}\lesssim\norm{f}_{L^\infty_M}\norm{h}_{\Binf\alpha}
      +\norm{f}_{\Binf\alpha}\norm{h}_{L^\infty_M}.
  \end{align*}
\end{lemma}
\begin{proof}
  Let first $f,h\in\mathcal S$. Since $0<\alpha<2\Theta\le d_w$ and $\alpha/2<\Theta$, we see by~\eqref{Calderon Paraproduct Formula}, Proposition~\ref{prop:pe_para}, Proposition~\ref{prop:pe_re} with both indices equal to $\alpha/2$, and~\cite[Proposition~4.6]{chen2026wick},
  \begin{align*}
    \norm{fh}_{\Binf\alpha}
    &\le\norm{\Pi_h(f)}_{\Binf\alpha}+\norm{\Pi_f(h)}_{\Binf\alpha}
      +\norm{\Pi(f,h)}_{\Binf\alpha}+\norm{\Delta_{-1}(f,h)}_{\Binf\alpha}\\
    &\lesssim\norm{h}_{L^\infty_M}\norm{f}_{\Binf\alpha}
      +\norm{f}_{L^\infty_M}\norm{h}_{\Binf\alpha}
      +\norm{f}_{\Binf{\alpha/2}}\norm{h}_{\Binf{\alpha/2}}
      +\norm{f}_{\Binf0}\norm{h}_{\Binf0}.
  \end{align*}
  By the interpolation inequality in~\cite[Lemma~3.10]{chen2026wick} and \cite[Lemma~4.9]{chen2026wick}, we see
  \begin{align*}
    \norm{f}_{\Binf{\alpha/2}}\norm{h}_{\Binf{\alpha/2}}
    &\lesssim\bigl(\norm{f}_{\Binf0}\norm{h}_{\Binf\alpha}\bigr)^{1/2}
      \bigl(\norm{f}_{\Binf\alpha}\norm{h}_{\Binf0}\bigr)^{1/2}
    \lesssim\norm{f}_{L^\infty_M}\norm{h}_{\Binf\alpha}
      +\norm{f}_{\Binf\alpha}\norm{h}_{L^\infty_M}.
  \end{align*}
  Finally, since $\inorm{f}_{\Binf0}\lesssim \inorm{f}_{L^\infty_M}$, we see the desired  bound for $f,h\in\mathcal S$.
  Since $\alpha<2\Theta$, the bound also holds at an index in $(\alpha,2\Theta)$, where its right hand side is finite; hence $fh\in\Binf\alpha$ by Lemma~\ref{lem:besov-completion}.
  For general $f,h\in\Binf\alpha$, take $f_n,h_n\in\mathcal S$ converging to them in $\Binf\alpha$. By bilinearity, the bound above and \cite[Lemma~4.9]{chen2026wick}, $(f_nh_n)_n$ is a Cauchy sequence in $\Binf\alpha$ and converges uniformly to $fh$, so its limit in $\Binf\alpha$ is $fh$ and the bound passes to the limit.
\end{proof}

\noindent Here, we will need a weaker version of Proposition \ref{prop:pe_re} to allow for a wider range of regularity indices.
\begin{prop}\label{prop:pe_re_weak}
  Suppose $\gamma< 0<\rho<d_w$ with $\gamma+\rho >0$. Then for any $\alpha \in (0,\rho\wedge\Theta)$, the following inequality holds uniformly in  $f \in \mathcal B^\rho_\infty,\, h \in \mathcal B^\gamma_\infty$,
  \begin{align}
    \norm{{\Pi}(f,h)}_{\mathcal B^{\alpha+\gamma}_\infty} \lesssim \norm{f}_{\mathcal B^\rho_\infty}\norm{h}_{\mathcal B^\gamma_\infty}.
  \end{align}
\end{prop}

\noindent The following lemma, proved in the Appendix, will be useful.
\begin{lemma}\label{lem:integral-split}
  Let $a,b,c,\alpha\in\R$ and suppose $a+\alpha>0$. Then, uniformly in $\ell\in(0,1]$, we have
  \begin{align*}
    \int_0^1 \frac{t^a \ell^b}{(t\vee \ell)^{a+b}}(t\vee\ell)^c\,t^\alpha \frac{\mathrm dt}{t} \lesssim \begin{cases}
    \ell^{\alpha+c},&\text{if }b -c-\alpha >0,\\
    \ell^b,&\text{if }b -c-\alpha <0.
    \end{cases}
  \end{align*}
\end{lemma}

\begin{proof}[Proof of Proposition \ref{prop:pe_re_weak}]
  For $f,h \in \mathcal S$, $j=1,2$ and each of the three triples $(\mathcal P^1,\mathcal P^2,\mathcal P^3)$ in \eqref{eq:resonant term}, set
  \begin{align*}
    \mathcal A^j_t:=\mathsf P_t\bigl(\mathcal Q^{j,2}_tf\cdot\mathcal Q^{j,1}_th\bigr),\qquad
    \mathcal R_t:=t\mathcal P^1_t\Gamma(\mathcal P^2_tf,\mathcal P^3_th).
  \end{align*}
  Then by the definition of ${\Pi}$ in \eqref{eq:resonant term}, we have
  \begin{align*}
    {\Pi}(f,h) = -c_\Pi\sum_{j=1}^2\int_0^1\mathcal A^j_t\,\frac{\mathrm dt}{t} + 2c_\Pi\sum_{(\mathcal P^1,\mathcal P^2,\mathcal P^3)}\int_0^1\mathcal R_t\,\frac{\mathrm dt}{t}.
  \end{align*}
  Throughout this proof, we fix an integer $n>(\rho+\gamma)/d_w$.
  For a fixed family $\mathcal Q\in\mathcal{HC}$,
  let $K_{r,t}^{\mathcal Q}(x,y)$ be the kernel of $Q_r^{(n)}\mathcal Q_t$.
  By Lemma~\ref{lem:pcs-direct-blocks}, it holds uniformly in $r,t\in(0,1]$ and $x,y\in M$ that
  \begin{align}\label{ineq:weak_re_K}
    \abs{{K_{r,t}^{\mathcal Q}}(x,y)}+(r\vee t)\abs{L_y{K_{r,t}^{\mathcal Q}}(x,y)} \lesssim \Bigl({\frac{r}{t\vee r}}\Bigr)^n {\mathcal G_{r\vee t}(x,y)},
  \end{align}
  where we used the fact that $t+r\asymp r\vee t$.

  We first consider $\mathcal A$ terms. Since $\rho, \gamma < d_w$ and $n > \frac{\rho+\gamma}{d_w}>0$, we see that
  \begin{align*}
    \bigl\|Q^{(n)}_r \sum_{j=1}^2\int_0^1 \mathcal A^j_t \frac{\mathrm dt}{t}\bigr\|_{L^\infty_M} &\le \sum_{j=1}^2\int_0^1 \bigl\|Q^{(n)}_r \mathcal A^j_t\bigr\|_{L^\infty_M} \frac{\mathrm dt}{t}\\
    &{\overset{\text{Lem~\ref{lem:pcs-direct-blocks}}}{\lesssim}}\int_0^1 \pr{\frac{r}{r\vee t}}^nt^{\frac{\rho+\gamma}{d_w}}\frac{\mathrm dt}{t}\,\norm{f}_{\mathcal B^\rho_\infty} \norm{h}_{\mathcal B^\gamma_\infty}\\
    &{\overset{\mathrm{Lem~\ref{lem:integral-split}}}{\lesssim}} r^{\frac{\rho+\gamma}{d_w}}\norm{f}_{\mathcal B^\rho_\infty} \norm{h}_{\mathcal B^\gamma_\infty}.
  \end{align*}
  For the $\mathcal R$ terms, fix one  triple $(\mathcal P^1,\mathcal P^2,\mathcal P^3)$. Then it holds for all $x \in M$ and $0<r,t\le 1$ that
  \begin{align*}
    Q^{(n)}_r \mathcal R_t(x)& = tQ^{(n)}_r \mathcal P^1_t \Gamma(\mathcal P^2_tf, \mathcal P^3_th)(x)\\
    & = t\int_M K_{r,t}^{\mathcal P^1}(x,y) \Gamma(\mathcal P^2_tf, \mathcal P^3_th)(\mathrm dy)\\
    &{\overset{\eqref{eq:weak ibp}}{=}} \int_M K_{r,t}^{\mathcal P^1}(x,y) \mathcal P^3_th(y)\, tL \mathcal P^2_t f(y) \mu(\mathrm dy) - t \int_M \mathcal P^3_th(y) \Gamma\pr{K_{r,t}^{\mathcal P^1}(x,\cdot), \mathcal P^2_tf}(\mathrm dy)\\
    &=: I^1_{r,t}(x) + I^2_{r,t}(x).
  \end{align*}
  Since $\gamma <0$ and $n > \frac{\rho+\gamma}{d_w}$, we consider first that
  \begin{align*}
    \int_0^1 \norm{I_{r,t}^1}_{L^\infty_M} \frac{\mathrm dt}{t}&\le \int_0^1\norm{tL\mathcal P^2_tf}_{L^\infty_M} \norm{\mathcal P^3_th}_{L^\infty_M} \sup_{x \in M}\int_M \abs{K_{r,t}^{\mathcal P^1}(x,y)} \mu (\mathrm dy) \frac{\mathrm dt}{t} \\
    &{\overset{\text{Lem~\ref{lem:pcs-direct-blocks}}}{\lesssim}}\int_0^1\Bigl({\frac{r}{t+r}}\Bigr)^n t^{\frac{\rho+\gamma}{d_w}} \norm{f}_{\mathcal B^\rho_\infty} \norm{h}_{\mathcal B^\gamma_\infty} \frac{\mathrm dt}{t}\\
    &{\overset{\mathrm{Lem~\ref{lem:integral-split}}}{\lesssim}} r^{\frac{\rho+\gamma}{d_w}}\norm{f}_{\mathcal B^{\rho}_\infty} \norm{h}_{\mathcal B^\gamma_\infty}.
  \end{align*}

  Note that $-\gamma < \rho < d_w$ implies $-\gamma - d_w/2 < \min\{\rho, d_w/2\}$. Hence, we may choose $\max\{\alpha, -\gamma - d_w/2\} < \kappa < \min\{\rho, d_w/2\}$. Note that uniformly in $0 < t \le s \le 1$ and $f \in \mathcal S$, it holds that
  \begin{align}\label{ineq:weak_re_markov_Q}
    \norm{P_s \Gamma(\mathsf{Q}_tf)}_{L^\infty_M}^\frac{1}{2} {\overset{\mathrm{Lem~\ref{lem:gamma besov ts}}}{\lesssim}} t^{\frac{\kappa}{d_w} - \frac{1}{2}} \norm{f}_{\Binf{\kappa}}.
  \end{align}
  On the other hand, note that $\mathsf{P}_t = \mathsf{P}_s + c_\Pi\int_t^s(qL)\mathsf{Q}_q\frac{\mathrm dq}{q}$ for $0<t\le s\le1$. Since $(qL)\mathsf Q_q\in\mathcal{HC}^1$, by the Cauchy--Schwarz inequality for the energy measure, we see
  \begin{align*}
    \norm{P_s \Gamma(\mathsf{P}_tf)}_{L^\infty_M}^\frac{1}{2}
    &\le \norm{P_s\Gamma(\mathsf{P}_sf)}_{L^\infty_M}^\frac{1}{2}
       + c_\Pi\int_t^s \norm{P_s \Gamma((qL)\mathsf Q_qf)}_{L^\infty_M}^\frac{1}{2} \frac{\mathrm dq}{q}\\
    &
     {\overset{\mathrm{Lem~\ref{lem:gamma besov ts}}}{\lesssim}} \pr{s^{ \frac{\alpha}{d_w} - \frac{1}{2} }
      + \int_t^s q^{\frac{\kappa}{d_w} - \frac{1}{2}} \frac{\mathrm dq}{q}}\norm{f}_{\Binf{\rho}}\\
      &\lesssim \pr{s^{\frac{\alpha}{d_w} - \frac{1}{2}} +t^{\frac{\kappa}{d_w} - \frac{1}{2}}} \norm{f}_{\Binf{\rho}}.
  \end{align*}
  Combining this with \eqref{ineq:weak_re_markov_Q}, we obtain, uniformly in $\mathcal P^2\in\{\mathsf P,\mathsf Q\}$, $0<t\le s\le1$ and $f\in\mathcal S$,
  \begin{align}\label{ineq:weak_re_markov}
    \norm{P_s\Gamma(\mathcal P^2_tf)}_{L^\infty_M}^\frac{1}{2} \lesssim \norm{f}_{\Binf{\rho}} \pr{s^{\frac{\alpha}{d_w} - \frac{1}{2}} +t^{\frac{\kappa}{d_w} - \frac{1}{2}}}.
  \end{align}
  Apply~\eqref{eq:pcs-composite-identity} of Lemma~\ref{lem:pcs-direct-blocks} to $Q^{(n)}_r\mathcal P^1_t$, \eqref{ineq:reson_loc_weighted} of Lemma~\ref{lem:resonance localized energy pairing} with $\varphi\equiv1$ therein, \eqref{eq:G heat comparison} and the Markov property of $(P_t)_{t\ge0}$ to obtain, uniformly in $0<r,t\le1$ and $f,h\in\mathcal S$,
  \begin{align*}
    \norm{I^2_{r,t}}_{L^\infty_M}
    &\lesssim t\norm{\mathcal P^3_th}_{L^\infty_M}
       \pr{\frac{r}{r\vee t}}^n(r\vee t)^{-1/2}
       \norm{P_{r\vee t}\Gamma(\mathcal P^2_tf)}_{L^\infty_M}^{1/2}\\
    &{\overset{\eqref{ineq:weak_re_markov}}{\lesssim}}
       \pr{\frac{r}{r\vee t}}^n t^{1+\gamma/d_w}(r\vee t)^{-1/2}
       \pr{(r\vee t)^{\alpha/d_w-1/2}+t^{\kappa/d_w-1/2}}
       \norm{f}_{\Binf{\rho}}\norm{h}_{\mathcal B^\gamma_\infty}.
  \end{align*}
  Since $n>\frac{\rho+\gamma}{d_w}$ and $-\gamma-\frac{d_w}{2}<\kappa<\rho$, Lemma~\ref{lem:integral-split} gives
  \begin{align*}
    \int_0^1\norm{I^2_{r,t}}_{L^\infty_M}\,\frac{\mathrm dt}{t}
    \lesssim\bigl(r^{(\alpha+\gamma)/d_w}+r^{(\kappa+\gamma)/d_w}\bigr)\norm{f}_{\Binf{\rho}}\norm{h}_{\mathcal B^\gamma_\infty}
    \lesssim r^{(\alpha+\gamma)/d_w}\norm{f}_{\Binf{\rho}}\norm{h}_{\mathcal B^\gamma_\infty},
  \end{align*}
  where we used the fact that $\alpha < \kappa$ in the last inequality.
  Collecting the above estimates, we obtain
  \begin{align*}
    \bigl\|Q^{(n)}_r {\Pi}(f,h)\bigr\|_{L^\infty_M} \lesssim r^{\frac{\alpha+\gamma}{d_w}}\norm{f}_{\Binf{\rho}}\norm{h}_{\mathcal B^\gamma_\infty}.
  \end{align*}
  Repeating the argument for $P_1$, we obtain
  \begin{align*}
    \norm{P_1\Pi(f,h)}_{L^\infty_M}
    &\lesssim \int_0^1\left[
       t^\frac{\rho+\gamma}{d_w}+t^{1+\frac{\gamma}{d_w}}
       +t^{1/2+(\kappa+\gamma)/d_w}\right]\frac{\mathrm dt}{t}
       \norm{f}_{\Binf{\rho}}\norm{h}_{\mathcal B^\gamma_\infty}
       \lesssim
       \norm{f}_{\Binf{\rho}}\norm{h}_{\mathcal B^\gamma_\infty}.
  \end{align*}
  Therefore, we see uniformly in  $f,h \in \mathcal S$ that $\inorm{\Pi(f,h)}_{\Binf{\alpha+\gamma}}\lesssim\norm{f}_{\Binf{\rho}}\norm{h}_{\Binf{\gamma}}.$
  Since $\alpha<\rho\wedge\Theta$, the same bound holds with $\alpha+\varepsilon$ in place of $\alpha$ for some $\varepsilon>0$. Thus $\inorm{\Pi(f,h)}_{\Binf{\alpha+\gamma+\varepsilon}}<\infty$, and hence $\Pi(f,h)\in\Binf{\alpha+\gamma}$ by Lemma~\ref{lem:besov-completion}. The extension to $\Binf{\rho}\times \Binf{\gamma}$ is given by Corollary~\ref{cor:besov-extension}.
\end{proof}

\noindent Combining \eqref{Calderon Paraproduct Formula}, Propositions~\ref{prop:pe_para}, \ref{prop:pe_re} and~\ref{prop:pe_re_weak}, Lemma~\ref{lem:besov_product}, and \cite[Proposition~4.6]{chen2026wick}, we have the following corollary.
\begin{corollary}\label{cor:besov_product}
  Let $\alpha,\beta \in \R$ with $\alpha\in(0,d_w)$ and $\alpha+\beta>0$. Then for any $\kappa >0$, it holds uniformly in $f \in \mathcal B^\alpha_\infty$ and $g \in \mathcal B^\beta_\infty$ that
  \begin{align*}
    \norm{fg}_{\mathcal B^{\alpha\wedge\beta\wedge(2\Theta -\kappa)}_\infty} \lesssim \norm{f}_{\mathcal B^\alpha_\infty}\norm{g}_{\mathcal B^\beta_\infty}.
  \end{align*}
\end{corollary}

\noindent The following proposition shows that the upper bound $2\Theta$ on the regularity of the product in Corollary~\ref{cor:besov_product} cannot be improved if, for some $x\in M$, the optimal H\"older exponent of $p_1(x,\cdot)$ is $\Theta<1$.
\begin{prop}
  Suppose $0<\alpha<2$. If $u$ is real-valued and $u,u^2\in\Binf{\alpha}$, then $u\in\mathcal C^{\alpha/2}_M$.
\end{prop}
\begin{proof}
  For $x,y\in M$, we have $(u(x)-u(y))^2=u(y)^2-u(x)^2-2u(x)(u(y)-u(x))$. Multiply both sides by $p_t(x,y)$ and integrate over $y$ to obtain
  \begin{align}
    \int_M p_t(x,y)(u(x) - u(y))^2 \mu(\mathrm dy) = P_tu^2(x) - u(x)^2 - 2u(x)(P_tu(x) - u(x)).
  \end{align}
  Since $\alpha<d_w$, Corollary~\ref{cor:heat-block-bounds}(b) gives $\inorm{f-P_tf}_{L^\infty_M}\le \int_0^t \inorm{Q_s^{(1)}f}_{L^\infty_M}\frac{\mathrm ds}{s}\lesssim t^{\alpha/d_w}\inorm{f}_{\Binf{\alpha}}$ for $f\in\Binf{\alpha}$. Hence, uniformly in $(t,x)\in(0,1]\times M$,
  \begin{align}\label{eq:square difference mollify bound}
    \int_M p_t(x,y)(u(x) - u(y))^2 \mu(\mathrm dy) \lesssim t^{\alpha/d_w}\bigl(\inorm{u^2}_{\Binf{\alpha}}+\inorm{u}_{L^\infty_M} \inorm{u}_{\Binf{\alpha}}\bigr).
  \end{align}
  For $x\ne y$, take $2t=d(x,y)^{d_w}$. By~\eqref{ineq:sgu}, $\frac{p_t(x,z)p_t(y,z)}{p_{2t}(x,y)}\lesssim\min\{p_t(x,z),p_t(y,z)\}$ uniformly in $z\in M$ and integrates to one by symmetry and the semigroup property. Hence,
  \begin{align}
    |u(x) - u(y)|^2 &\le 2\int_M \frac{p_t(x,z)p_t(y,z)}{p_{2t}(x,y)} \bigl(|u(x) - u(z)|^2+|u(y) - u(z)|^2\bigr)\mu(\mathrm{d}z)\\
    &\lesssim \int_M p_t(x,z)|u(x) - u(z)|^2 \mu(\mathrm{d}z) + \int_M p_t(y,z)|u(y) - u(z)|^2 \mu(\mathrm{d}z )\\
    &{\overset{\eqref{eq:square difference mollify bound}}{\lesssim}}d(x,y)^\alpha  \bigl(\inorm{u^2}_{\Binf{\alpha}}+\inorm{u}_{L^\infty_M}\inorm{u}_{\Binf{\alpha}}\bigr).
  \end{align}
\end{proof}
\section{Commutator estimates}\label{sec:commutator estimates}
In this section we prove rule~\eqref{rule:commutator} in the Introduction for the para-products of Section~\ref{sec:products}. For $f,g,h \in \mathcal S$, we define the commutator as
\begin{align*}
      \mathrm{com}(f,g,h):= \Pi(\Pi_g(f),h) - g \Pi(f,h).
\end{align*}
\begin{theorem}[Commutator estimate]\label{thm:commutator estimates}
    Let  $\alpha \in (-d_w,d_w/2]$, $\beta \in (0,\Theta)$ and $\gamma<0$. Suppose $\alpha+\gamma<0<\alpha+\beta+\gamma$ and $\alpha+\beta \neq \Theta$.
    Then, setting $\eta:=\pr{\alpha+\beta}\wedge \Theta+\gamma$, it holds uniformly in $f,g,h \in \mathcal S$ that
    \begin{align*}
        \norm{\mathrm{com}(f,g,h)}_{\Binf{\eta}} \lesssim \norm{f}_{\Binf{\alpha}}\norm{g}_{\Binf{\beta}}\norm{h}_{\Binf{\gamma}}.
    \end{align*}
    Hence the commutator $\mathrm{com}$ extends continuously as a map from $\Binf{\alpha}\times \Binf{\beta}\times \Binf{\gamma}$ to $\Binf{\eta}$.
\end{theorem}
\begin{remark}
      In the $\Theta$-H\"{o}lder setting of~\cite[Proposition~B.13]{bailleul2016heat}, $\alpha,\beta$ are both below $\Theta$. In our setting, $\alpha$ may exceed $\Theta$.
\end{remark}
\begin{remark}
      On $\T^n$, the commutator has regularity $\alpha+\beta+\gamma$; see \cite[Lemma~2.4]{GIP15}. Here the regularity gain is capped by the H\"older exponent $\Theta$, which is natural since the contribution of $f$ to the regularity of the resonant term in Proposition~\ref{prop:pe_re_weak} is also capped at $\Theta$.
\end{remark}

Theorem~\ref{thm:commutator estimates} is the analogue of~\cite[Proposition~3.4]{bailleul2016heat} and~\cite[Proposition~B.13]{bailleul2016heat}. We follow the strategy of the proof given there. By the resonance term in \eqref{eq:resonant term}, let us consider for $x \in M$ that
\begin{align*}
      \mathrm{com}(f,g,h)(x) = \Pi(\Pi_g(f) - g(x)f,h)(x) = \mathrm{com}_\Gamma(f,g,h)(x) - \mathrm{com}_{\mathrm S}(f,g,h)(x),
\end{align*}
where, by treating $g(x)$ as a constant,
\begin{equation}\label{eq:commutator energy first level decomposition}
      \begin{gathered}
            \mathrm{com}_\Gamma(f,g,h)(x) = 2 c_\Pi \sum_{(\mathcal P^1,\mathcal P^2,\mathcal P^3)}\int_0^1 t \mathcal P_t^1\Gamma(\mathcal P_t^2(\Pi_gf - g(x)\cdot f), \mathcal{P}_t^3h)(x)\frac{\mathrm{d}t}{t},\\
            \mathrm{com}_{\mathrm S}(f,g,h)(x) = c_\Pi\sum_{j = 1}^2 \int_0^1 \mathsf{P}_t (\mathcal{Q}^{j,2}_t(\Pi_gf - g(x)\cdot f) \cdot \mathcal{Q}^{j,1}_t h)(x)\frac{\mathrm{d}t}{t}.
      \end{gathered}
\end{equation}
This motivates us to look at the difference $\Pi_g(f)(y) - g(x)f(y)$ for $x,y \in M$. Using \eqref{eq:CE repaired full paraproduct} and \eqref{eq:CE repaired normalization} and treating $g(x)$ as a constant, we obtain
\begin{align}\label{eq:para - product error}
      \Pi_gf(y) - g(x)f(y) = c_\Pi \sum_{j = 1}^2 \int_0^1 \mathcal{Q}^{j,1}_s[\mathcal Q^{j,2}_s f\cdot (\mathsf{P}_s g - g(x))](y) \frac{\mathrm{d}s}{s} - g(x)(\mathsf{P}_1)^2 f(y).
\end{align}
Here, we need an intermediate term with $g(x)$ replaced by $P_t g(z)$ in the integrand of~\eqref{eq:commutator energy first level decomposition}, where $z$ is the variable of integration of $\mathcal P_t^1$ and $\mathsf P_t$. Hence, for $\mathcal{P}^2\in\mathcal{HC}$ and a point $x\in M$, let us denote
\begin{align}\label{eq:Zjtsx}
 Z^j_{t,s,x}:=\mathcal P_t^2\mathcal Q_s^{j,1}
       (\mathcal Q_s^{j,2}f\cdot(\mathsf P_s g-P_t g(x))).
\end{align}
Applying $\mathcal P_t^2$ to~\eqref{eq:para - product error} with $P_tg(x)$ in place of $g(x)$, we obtain, as functions of $y$,
\begin{align}\label{eq:CE repaired frozen identity}
      \mathcal P_t^2\Pi_g(f)(y)-P_tg(x)\mathcal P_t^2f(y)
      = c_\Pi\sum_{j=1}^2\int_0^1Z^j_{t,s,x}(y)\frac{\mathrm ds}{s}
       -P_tg(x)\mathcal P_t^2(\mathsf P_1)^2f(y).
\end{align}

The proof of Theorem~\ref{thm:commutator estimates} differs from that of~\cite[Proposition~3.4]{bailleul2016heat} in two respects. First, in~\cite{bailleul2016heat} the energy measure $\Gamma(u,v)$ is a function, and the estimates use the pointwise bound of~\cite[Proposition~2.8]{bailleul2016heat} for $\Gamma(P_tf)(x)$. Here $\Gamma(u,v)$ is in general only a measure, and these bounds are replaced by Lemmas~\ref{lem:centered energy}--\ref{lem:gamma besov ts} for the term $P_t\Gamma(P_sf)(x)$. Second, the corresponding part of~\cite[Proposition~2.8]{bailleul2016heat} in this article is the first inequality of Lemma~\ref{lem:gamma besov ts}, which would only allow $\alpha < \Theta$ in the index range of Theorem~\ref{thm:commutator estimates}. Instead, similar to the proof of Proposition~\ref{prop:pe_re_weak}, we first integrate by parts with~\eqref{eq:weak ibp}: for $u=\Pi_g(f) - g(x)\cdot f$,
\begin{align}\label{eq:CE ibp one term}
  t\,\mathcal P_t^1\Gamma\bigl(\mathcal{P}_t^2 u,\mathcal P_t^3h\bigr)(x)
  =\mathcal P_t^1\bigl(tL\mathcal{P}_t^2u\cdot\mathcal P_t^3h\bigr)(x)
   -t\int_M\mathcal P_t^3h(z)\,
     \Gamma\bigl(\mathcal{P}_t^2u,\mathcal P_t^1(x,\cdot)\bigr)(\mathrm dz).
\end{align}
In both terms on the right-hand side we then replace $g(x)$ by $P_tg(z)$, where $z$ is the variable of integration; $P_tg(z)$ is treated as a constant, that is, $L$ and $\Gamma$ act on $\mathcal P_t^2f$ and not on $P_tg$.
Now the energy measure part can be dealt with by Lemma~\ref{lem:resonance localized energy pairing}. This is what allows $\alpha\le d_w/2$ in Theorem~\ref{thm:commutator estimates}. See Proposition~\ref{prop: commutator energy estiamtes part 1} and its proof for details.

The rest of this section is devoted to the proof of Theorem~\ref{thm:commutator estimates}: the $\mathrm{com}_{\mathrm S}$ part of~\eqref{eq:commutator energy first level decomposition} is estimated in Lemma~\ref{lem:CE scalar commutator} and $\mathrm{com}_\Gamma$ in Proposition~\ref{prop: commutator energy estiamtes part 1}. Since the proof replaces $g(x)$ by $P_tg(z)$, this produces two kinds of terms: those containing $\mathcal P_t^2\Pi_g(f)-P_tg(z)\,\mathcal P_t^2f$, and those containing $g(x)-P_tg(z)$. Lemmas~\ref{lem:CE centered generator} and~\ref{lem:CE frozen energy} bound the first kind, Lemmas~\ref{lem:CE weighted energy pairing} and~\ref{lem:CE frozen coefficient} the second.

For $0<\beta\le1$, let $\mathcal{BC}_M^\beta :=\Binf{\beta}\cap \mathcal C_M^\beta$ with the corresponding norm $\norm{\cdot}_{\mathcal{BC}_M^\beta}:=\norm{\cdot}_{\Binf{\beta}}+\norm{\cdot}_{\mathcal C_M^\beta}$. For $0<\beta<\Theta$, $\norm{\cdot}_{\mathcal{BC}_M^\beta} \asymp \norm{\cdot}_{\Binf{\beta}}$ by \cite[Proposition~3.7]{chen2026wick}.
\begin{lemma}\label{lem:CE centered generator}
      Let $\mathcal P^2\in\mathcal{HC}$, $-d_w<\alpha<d_w$, $0<\beta\le1$, and $\alpha+\beta<d_w$. Uniformly in $t\in(0,1]$ and $f,g\in\mathcal S$,
      \begin{align}\label{ineq:CE repaired generator difference}
            \norm{tL\mathcal P_t^2\Pi_g(f)-(P_tg)tL\mathcal P_t^2f}_{L^\infty_M}
            \lesssim t^{(\alpha+\beta)/d_w}
            \norm{f}_{\Binf{\alpha}}\norm{g}_{\mathcal{BC}_M^\beta}.
      \end{align}
\end{lemma}

\begin{proof}
      In light of \eqref{eq:CE repaired frozen identity}, we first estimate the $Z$ term.
      By Lemma~\ref{lem:pcs-direct-blocks}, it holds uniformly in $0<t,s\le 1$ and $y,z \in M$ that
      \begin{align}\label{ineq:CE repaired two kernels}
      |\mathcal P_t^2\mathcal Q_s^{j,1}(y,z)|
      &\lesssim\frac{s}{t\vee s}\mathcal G_{t+s}(y,z),\quad\text{ and }\quad
      |tL\mathcal P_t^2\mathcal Q_s^{j,1}(y,z)|
      \lesssim\min\{t/s,s/t\}\mathcal G_{t+s}(y,z).
      \end{align}
      Since $\beta\in(0,1]$, it follows from Lemma~\ref{lem:mollified holder} that, uniformly in $0<s,t\le1$, $z,x\in M$ and $g\in\mathcal{BC}^\beta_M$,
      \begin{align}\label{ineq:CE Vtsx bound}
      |\mathsf P_sg(z)-P_tg(x)|
      \lesssim((t\vee s)^{\beta/d_w}+d(x,z)^\beta)
                        \norm{g}_{\mathcal{BC}_M^\beta}.
      \end{align}
      Hence, we obtain
      \begin{align}\label{ineq:CE repaired generator local}
            |tLZ^j_{t,s,x}(y)| &{\overset{\eqref{ineq:CE repaired two kernels}}{\lesssim}} \min\{t/s, s/t\} \norm{\mathcal Q_s^{j,2}f}_{L^\infty_M} \int_M \mathcal{G}_{t+s}(y,z) \abs{\mathsf{P}_sg(z) - P_tg(x)}\mu(\mathrm dz)\nonumber\\
      &{\overset{\eqref{ineq:CE Vtsx bound}}{\lesssim}}\min\{t/s, s/t\} \norm{\mathcal Q_s^{j,2}f}_{L^\infty_M}\int_M \mathcal{G}_{t+s}(y,z) ((t\vee s)^{\beta/d_w}+d(x,z)^\beta)\mu(\mathrm{d}z)
                        \norm{g}_{\mathcal{BC}_M^\beta}\nonumber\\
            &{\overset{\mathrm{Cor~\ref{cor:heat-block-bounds}}}{\lesssim}}\min\{t/s,s/t\}
            (d(x,y)^\beta+(t\vee s)^{\beta/d_w})s^{\alpha/d_w}
            \norm{f}_{\Binf{\alpha}}\norm{g}_{\mathcal{BC}_M^\beta},
      \end{align}
      where we used the fact that $\alpha \in (-d_w, d_w)$  in the last line.  On the other hand, by Lemma~\ref{lem:pcs-direct-blocks}
      \begin{align}\label{ineq:CE repaired first order part}
            \norm{tL\mathcal P_t^2(\mathsf P_1)^2f}_{L^\infty_M} =t \norm{\mathcal P_t^2 L(\mathsf P_1)^2f}_{L^\infty_M}
            \lesssim t\norm{f}_{\Binf{\alpha}}.
      \end{align}
      Therefore, apply $tL$ in the variable $y$ to \eqref{eq:CE repaired frozen identity} and then set $y=x$ to see
      \begin{align*}
            \norm{tL\mathcal P_t^2\Pi_g(f)-(P_tg)tL\mathcal P_t^2f}_{L^\infty_M}&\lesssim\left[
            \int_0^1\frac{st}{(s\vee t)^2}\,(s\vee t)^{\beta/d_w}s^{\alpha/d_w}\frac{\mathrm ds}{s}+t\right]
            \norm{f}_{\Binf{\alpha}}\norm{g}_{\mathcal{BC}_M^\beta}\\
            &{\overset{\mathrm{Lem~\ref{lem:integral-split}}}{\lesssim}} t^{(\alpha+\beta)/d_w}
            \norm{f}_{\Binf{\alpha}}\norm{g}_{\mathcal{BC}_M^\beta},
      \end{align*}
      where we used the fact that $\alpha+\beta < d_w$ in the last inequality.
\end{proof}

\noindent The next lemma bounds the energy measure of the same difference.
\begin{lemma}\label{lem:CE frozen energy}
      Let $\mathcal P^2\in\mathcal{HC}$, $-d_w<\alpha<d_w$, $0<\beta\le1$ and $\alpha+\beta\ne\Theta$, and set $m=\min\{\alpha+\beta,\Theta\}$. For each $c>0$, it holds uniformly in $t\in(0,1]$ and $f,g\in\mathcal S$ that
      \begin{align}\label{ineq:CE repaired frozen energy}
            \sup_x\left[tP_{ct}\Gamma\left(
            \mathcal P_t^2\Pi_g(f)-P_tg(x)\mathcal P_t^2f\right)(x)\right]^{1/2}
            \lesssim t^{m/d_w}\norm{f}_{\Binf{\alpha}}
                              \norm{g}_{\mathcal{BC}_M^\beta}.
      \end{align}
      The nonnegative measures $\nu_t(\mathrm dx):=\Gamma \pr{\mathcal P_t^2 \Pi_g(f) - P_tg(x)\mathcal P_t^2f}(\mathrm dx)$ on $M$ satisfy
      \begin{align}\label{ineq:CE repaired nu estimate}
            \norm{tP_{ct}\nu_t}_{L^\infty_M}
            \lesssim t^{2m/d_w}\norm{f}_{\Binf{\alpha}}^2
                              \norm{g}_{\mathcal{BC}_M^\beta}^2.
      \end{align}
      Here $P_tg(x)$ is treated as a constant, that is,
      \begin{align*}
            \nu_t=\Gamma(\mathcal P_t^2\Pi_g(f))-2(P_tg)\,\Gamma(\mathcal P_t^2\Pi_g(f),\mathcal P_t^2f)+(P_tg)^2\,\Gamma(\mathcal P_t^2f).
      \end{align*}
\end{lemma}

\begin{proof}
      By~\eqref{eq:CE repaired frozen identity} and Minkowski's inequality, it holds uniformly that
       \begin{align}\label{ineq:main_1 CE repaired frozen energy}
            &\bigl[tP_{ct}\Gamma\pr{\mathcal P_t^2\Pi_g(f)-P_tg(x)\mathcal P_t^2f}(x)\bigr]^{1/2}\\
            &\quad\lesssim
            \sum_{j=1}^2\int_0^1\bigl[tP_{ct}\Gamma\bigl({Z^j_{t,s,x}}\bigr)(x)\bigr]^{1/2}\frac{\mathrm ds}{s}\
            + \bigl[tP_{ct}\Gamma\pr{P_tg(x)\mathcal P_t^2(\mathsf P_1)^2f}(x)\bigr]^{1/2}.
      \end{align}
      Let us first deal with the second term on the right hand side. We see it holds uniformly in $t \in (0,1]$ and $x,y \in M$ that
      \begin{align}\label{ineq:lower order prep CE repaired frozen identity}
            \norm{tL\mathcal P_t^2(\mathsf P_1)^2f}_{L^\infty_M}
            {\overset{\mathrm{Lem~\ref{lem:pcs-direct-blocks}}}{\lesssim}} t\norm{f}_{\Binf{\alpha}},\quad
            |\mathcal P_t^2(\mathsf P_1)^2f(y)
            -\mathcal P_t^2(\mathsf P_1)^2f(x)|
            {\overset{\eqref{ineq:holder_kernel}}{\lesssim}} d(x,y)^\Theta\norm{f}_{\Binf{\alpha}}.
      \end{align}
      Insert this into \eqref{ineq:CE centered energy} of Lemma~\ref{lem:centered energy} to see it holds uniformly in $t \in (0,1]$ and $x \in M$ that
      \begin{align}
            tP_{ct} \Gamma\bigl(\mathcal P_t^2 \pr{\mathsf{P}_1}^2 f\bigr)(x)
            &\lesssim
            P_{c't}\bigl(|tL\mathcal P_t^2 \pr{\mathsf{P}_1}^2 f|^2\bigr)(x)
                  + P_{c't}\pr{|\mathcal P_t^2(\mathsf P_1)^2f
                  - \mathcal P_t^2(\mathsf P_1)^2f(x)|^2}(x)\\
            &{\overset{\eqref{ineq:lower order prep CE repaired frozen identity}}{\lesssim}}
            t^2\norm{f}_{\Binf{\alpha}}^2 +  \int_M p_{c't}(x,y)d(x,y)^{2\Theta} \mu(\mathrm dy) \norm{f}_{\Binf{\alpha}}^2\\
            &{\overset{\mathrm{Lem~\ref{lem:kernel facts}}}{\lesssim}} t^{2\Theta /d_w} \norm{f}_{\Binf{\alpha}}^2,
      \end{align}
      where we used the fact that $0<\Theta \le 1 \le d_w/2$ in the last line. Therefore, uniformly in $t \in (0,1]$,
      \begin{align}\label{ineq:lower order bound CE repaired frozen identity}
            \sup_x tP_{ct}\Gamma\pr{P_tg(x)\mathcal P_t^2(\mathsf P_1)^2f}(x)
            &\le \norm{P_tg}_{L^\infty_M}^{2} \sup_x tP_{ct} \Gamma\pr{\mathcal P_t^2 \pr{\mathsf{P}_1}^2 f}(x) \\
            & \lesssim t^{2\Theta /d_w} \norm{f}_{\Binf{\alpha}}^{2}\norm{g}_{L^\infty_M}^{2}.
      \end{align}

      Now we deal with the $Z$ term in~\eqref{ineq:main_1 CE repaired frozen energy}. Let us first observe by Lemma \ref{lem:pcs-direct-blocks}, \eqref{ineq:holder_kernel} and Lemma~\ref{lem:kernel facts} that,  uniformly in $x,y,z\in M$ and $0<t,s\le1$
      \begin{align}\label{ineq:hk composed holder}
            \left|\bigl(\mathcal P_t^2\mathcal Q_s^{j,1}\bigr)(y,z)
                  -\bigl(\mathcal P_t^2\mathcal Q_s^{j,1}\bigr)(x,z)\right|
            \lesssim
            \frac{s}{t+s}
                  \min\Bigl\{1,\frac{d(x,y)^\Theta}{(t+s)^{\Theta/d_w}}\Bigr\}
                  \bigl(\mathcal G_{t+s}(x,z)+\mathcal G_{t+s}(y,z)\bigr).
      \end{align}
      Therefore, for $t,s \in (0,1]$ and $x,y \in M$, we have
      \begin{align*}
            \bigl|Z^j_{t,s,x}(y)-Z^j_{t,s,x}(x)\bigr|
            &{\overset{\eqref{eq:Zjtsx}}{\le }}
            \int_M
                  \bigl|\bigl(\mathcal P_t^2\mathcal Q_s^{j,1}\bigr)(y,z)
                  -\bigl(\mathcal P_t^2\mathcal Q_s^{j,1}\bigr)(x,z)\bigr|\cdot |\mathcal Q_s^{j,2}f(z)
                  \bigl(\mathsf P_sg(z)-P_tg(x)\bigr)|\,\mu(\mathrm dz)\\
                  &{\overset{\eqref{ineq:hk composed holder}}{\lesssim}}
                  \frac{s}{t+s}
                  \min\bigl\{1,\bigl(d(x,y)/(t+s)^{1/d_w}\bigr)^\Theta\bigr\}\\
                  &\qquad \qquad   \times \int_M
                  \bigl(\mathcal G_{t+s}(x,z)+\mathcal G_{t+s}(y,z)\bigr)
                  |\mathcal Q_s^{j,2}f(z)
                  \bigl(\mathsf P_sg(z)-P_tg(x)\bigr)|\,\mu(\mathrm dz)\\
                  &{\overset{\mathrm{Lem~\ref{lem:mollified holder}}}{\lesssim}}
                  \frac{s}{t+s}
                        \min\bigl\{1,\bigl(d(x,y)/(t+s)^{1/d_w}\bigr)^\Theta\bigr\}
                        s^{\alpha/d_w}\norm{f}_{\Binf\alpha}
                        \norm{g}_{\mathcal{BC}_M^\beta}\\
                  &\qquad \qquad \times \int_M
                        \bigl(\mathcal G_{t+s}(x,z)+\mathcal G_{t+s}(y,z)\bigr)
                        \bigl((t+s)^{\beta/d_w}+d(x,z)^\beta\bigr)\,\mu(\mathrm dz).
      \end{align*}
      Since $\beta\le1$, $d(x,z)^\beta\le d(x,y)^\beta+d(y,z)^\beta$, and hence Lemma~\ref{lem:kernel facts} and condition~\eqref{eq:s_complete} give
      \begin{align*}
            \int_M\bigl(\mathcal G_{t+s}(x,z)+\mathcal G_{t+s}(y,z)\bigr)
            \bigl((t+s)^{\beta/d_w}+d(x,z)^\beta\bigr)\,\mu(\mathrm dz)
            \lesssim(t+s)^{\beta/d_w}+d(x,y)^\beta.
      \end{align*}
      Insert this back into the previous inequality, and use the fact that $t \vee s \asymp t+s$ to see
      \begin{align}\label{ineq:CE frozen increment}
            &|Z^j_{t,s,x}(y)-Z^j_{t,s,x}(x)|\lesssim\frac{s}{t\vee s}
            \Bigl(\frac{d(x,y)}{(t\vee s)^{1/d_w}}\Bigr)^\Theta
            (d(x,y)^\beta+(t\vee s)^{\beta/d_w})s^{\alpha/d_w}
            \norm{f}_{\Binf{\alpha}}\norm{g}_{\mathcal{BC}_M^\beta}.
      \end{align}
      Insert this and \eqref{ineq:CE repaired generator local} into \eqref{ineq:CE centered energy} of Lemma \ref{lem:centered energy} and use a similar calculation to that of \eqref{ineq:lower order bound CE repaired frozen identity} to see
      \begin{align}\label{ineq:CE repaired frozen scale integral}
            &\int_0^1\sup_x[tP_{ct}\Gamma(Z^j_{t,s,x})(x)]^{1/2}
                                          \frac{\mathrm ds}{s}\nonumber\\*
            &\quad{\overset{\mathrm{Lem~\ref{lem:centered energy}}}{\lesssim}}
            \int_0^1\sup_x\Bigl[
            P_{c't}\bigl(|tLZ^j_{t,s,x}|^2\bigr)(x)
            +P_{c't}\bigl(|Z^j_{t,s,x}-Z^j_{t,s,x}(x)|^2\bigr)(x)
            \Bigr]^{1/2}\frac{\mathrm ds}{s}\nonumber\\*
      &\quad{\overset{\mathrm{Lem~\ref{lem:kernel facts}}}{\lesssim}}\int_0^1\frac{s\,t^{\Theta/d_w}}{(s\vee t)^{1+\Theta/d_w}}\,(s\vee t)^{\beta/d_w}s^{\alpha/d_w}\frac{\mathrm ds}{s}\,
      \norm{f}_{\Binf{\alpha}}\norm{g}_{\mathcal{BC}_M^\beta}\nonumber\\*
      &\quad{\overset{\mathrm{Lem~\ref{lem:integral-split}}}{\lesssim}} t^{m/d_w}\norm{f}_{\Binf{\alpha}}                                    \norm{g}_{\mathcal{BC}_M^\beta}.
      \end{align}
      We used Lemma~\ref{lem:integral-split} in the last step with $(a,b,c)=(1,\Theta/d_w,\beta/d_w)$ and exponent $\alpha/d_w$, which gives $t^{\Theta/d_w}$ if $\alpha+\beta>\Theta$ and $t^{(\alpha+\beta)/d_w}$ if $\alpha+\beta<\Theta$. Now insert this and \eqref{ineq:lower order bound CE repaired frozen identity} into \eqref{ineq:main_1 CE repaired frozen energy} to see \eqref{ineq:CE repaired frozen energy} holds.

      For \eqref{ineq:CE repaired nu estimate}, note that $\min\{\alpha,\Theta-\beta\}<\Theta$ and $\min\{\alpha,\Theta-\beta\}\le\alpha$. For $t\in(0,1]$ and $x\in M$, we have the following identity of measures in $y$
      \begin{equation}\label{eq:CE frozen energy measure decomposition}
            \begin{aligned}
                  &\Gamma \pr{\mathcal P_t^2 \Pi_g(f) - P_tg(y)\mathcal P_t^2f}(\mathrm dy)
                        - \Gamma \pr{\mathcal P_t^2 \Pi_g(f) - P_tg(x) \mathcal P_t^2f}(\mathrm dy)\\
                  &\quad =2 \left[ P_t g(x) - P_t g(y) \right]\Gamma \pr{\mathcal P_t^2 \Pi_g(f), \mathcal P_t^2f}(\mathrm dy)
                        + \left[P_t g(y)^2 - P_t g(x)^2\right]\Gamma \pr{\mathcal P_t^2 f}(\mathrm dy)\\
                  &\quad =2 \left[ P_t g(x) - P_t g(y) \right]\Gamma \pr{\mathcal P_t^2 \Pi_g(f), \mathcal P_t^2f}(\mathrm dy)
                        + \left[P_t g(y) - P_t g(x)\right]^2 \Gamma \pr{\mathcal P_t^2 f}(\mathrm dy)\\
                        &\qquad\qquad + 2\left[P_t g(y) - P_t g(x)\right] \Gamma \pr{P_t g(x) \mathcal P_t^2 f,\mathcal P_t^2 f}(\mathrm dy)\\
                  &\quad = 2\left[P_tg(x) - P_tg(y)\right]
                              \Gamma\pr{\mathcal P_t^2 \Pi_g(f) - P_tg(x) \mathcal P_t^2 f, \mathcal P_t^2 f}(\mathrm dy)\\
                        &\qquad\qquad+ \left[P_t g(y) - P_t g(x)\right]^2\Gamma \pr{\mathcal P_t^2 f}(\mathrm dy),
            \end{aligned}
      \end{equation}
      where the first term on the left-hand side is exactly $\nu_t(\mathrm dy)$. Consider the first term on the right hand side. By the energy measure Cauchy--Schwarz inequality~\eqref{ineq:cs for energy measure} and Young's inequality,
      \begin{align*}
            &2t\int_Mp_{ct}(x,y)\abs{P_tg(y)-P_tg(x)}\,
            \mathrm d\abs{\Gamma\pr{\mathcal P_t^2\Pi_g(f)
                              -P_tg(x)\mathcal P_t^2f,\mathcal P_t^2f}}(y)\\
            &\quad\le 2
            \pr{tP_{ct}\Gamma\pr{\mathcal P_t^2\Pi_g(f)
                              -P_tg(x)\mathcal P_t^2f}(x)}^{1/2}\\
            &\qquad\qquad\times
            \pr{t\int_Mp_{ct}(x,y)\abs{P_tg(y)-P_tg(x)}^2
                              \Gamma\pr{\mathcal P_t^2f}(\mathrm dy)}^{1/2}\\
            &\quad\le tP_{ct}\Gamma\pr{\mathcal P_t^2\Pi_g(f)
                              -P_tg(x)\mathcal P_t^2f}(x)
            +t\int_Mp_{ct}(x,y)\abs{P_tg(y)-P_tg(x)}^2
                              \Gamma\pr{\mathcal P_t^2f}(\mathrm dy).
      \end{align*}
      Insert this back into \eqref{eq:CE frozen energy measure decomposition} to see
      \begin{align*}
            tP_{ct}\nu_t(x)\le{}&
            2tP_{ct}\Gamma\bigl(\mathcal P_t^2\Pi_g(f) - P_tg(x)\mathcal P_t^2f\bigr)(x)
                        + 2t\int_Mp_{ct}(x,y)|P_tg(y)-P_tg(x)|^2
                                    \Gamma(\mathcal P_t^2f)(\mathrm dy)\\
            &{\overset{\eqref{ineq:CE repaired frozen energy}}{\lesssim}} t^{2m/d_w} \norm{f}_{\Binf{\alpha}}^2 \norm{g}_{\mathcal{BC}_M^\beta}^2
                        + 2t\int_Mp_{ct}(x,y)|P_tg(y)-P_tg(x)|^2
                                    \Gamma(\mathcal P_t^2f)(\mathrm dy).
      \end{align*}
      For the second term, we see by Lemma \ref{lem:mollified holder}, Lemma~\ref{lem:kernel facts}, \eqref{ineq:sgu} and \eqref{eq:G heat comparison} that
      \begin{align*}
            t\int_Mp_{ct}(x,y)|P_tg(y)-P_tg(x)|^2
                                    \Gamma(\mathcal P_t^2f)(\mathrm dy)
                                    &\lesssim t^{2\beta/d_w}\norm{g}_{\mathcal{BC}_M^\beta}^2
                              tP_{c't}\Gamma(\mathcal P_t^2f)(x)\\
            &{\overset{\mathrm{Lem~\ref{lem:gamma besov ts}}}{\lesssim}} t^{2(\beta +\min\{\alpha,\Theta-\beta\})/d_w} \norm{g}_{\mathcal{BC}_M^\beta}^2 \norm{f}_{\Binf{\alpha}}^2\\
            &\lesssim t^{2m/d_w}
                              \norm{f}_{\Binf{\alpha}}^2
                              \norm{g}_{\mathcal{BC}_M^\beta}^2.
      \end{align*}
      Inserting this back into the inequality above  proves~\eqref{ineq:CE repaired nu estimate}.
\end{proof}

\noindent The remaining two lemmas bound the terms containing $g(x)-P_tg(y)$. The first one is a weighted version of \eqref{ineq:reson_loc_weighted} in Lemma~\ref{lem:resonance localized energy pairing}.
\begin{lemma}\label{lem:CE weighted energy pairing}
Let $0<\beta\le1$ and fix $\mathcal P^1\in\mathcal{HC}$. There exists $c>0$ such that, uniformly in $x\in M$, $0<t\le s\le2$, $g\in\mathcal{BC}_M^\beta$ and $u\in\mathcal F$,
\begin{align}\label{ineq:CE unified weighted pairing}
      \int_M|g(x)-P_tg(y)|\,
          |\Gamma(u,\mathcal P_s^1(x,\cdot))|(\mathrm dy)
      \lesssim s^{\beta/d_w-1/2}\norm{g}_{\mathcal{BC}_M^\beta}
                        \bigl(P_{cs}\Gamma(u)(x)\bigr)^{1/2}.
\end{align}
\end{lemma}

\begin{proof}
We see by \eqref{ineq:reson_loc_weighted} of Lemma~\ref{lem:resonance localized energy pairing} with $\varphi=|g(x)-P_tg|$ that
\begin{align*}
      &\int_M|g(x)-P_tg(y)|\,|\Gamma(u,\mathcal P_s^1(x,\cdot))|(\mathrm dy)\\
      & {\overset{\mathrm{Lem~\ref{lem:resonance localized energy pairing}}}{\lesssim}}
      s^{-1/2}\Bigl[\int_M\mathcal G_s(x,y)|g(x)-P_tg(y)|^2\,\Gamma(u)(\mathrm dy)\Bigr]^{1/2}\\
      &{\overset{\mathrm{Lem~\ref{lem:mollified holder}}}{\lesssim}}
      s^{-1/2}\norm{g}_{\mathcal{BC}_M^\beta}
            \Bigl[\int_M\mathcal G_s(x,y)\bigl(s^{2\beta/d_w}+d(x,y)^{2\beta}\bigr)\Gamma(u)(\mathrm dy)\Bigr]^{1/2}\\
      &{\overset{\mathrm{Lem~\ref{lem:kernel facts}}}{\lesssim}} s^{\beta/d_w-1/2}\norm{g}_{\mathcal{BC}_M^\beta}
            \Bigl[\int_M\mathcal G_s(x,y)\,\Gamma(u)(\mathrm dy)\Bigr]^{1/2}\\
            &{\overset{\eqref{eq:G heat comparison}}{\lesssim}}
      s^{\beta/d_w-1/2}\norm{g}_{\mathcal{BC}_M^\beta}\bigl(P_{cs}\Gamma(u)(x)\bigr)^{1/2},
\end{align*}
where in the second line we used Lemma~\ref{lem:mollified holder} with $t\le s$.
\end{proof}

\noindent The second one is the corresponding bound for the terms without energy measures.
\begin{lemma}\label{lem:CE frozen coefficient}
Let $0<\beta\le1$ and fix $\mathcal P\in\mathcal{HC}$. Uniformly in $0<r,t\le1$, $g\in\mathcal{BC}_M^\beta$ and $F\in L^\infty_M$,
\begin{align}
 \Bigl\|\int_M\mathcal P_t(\,\cdot\,,y)\bigl(g(\,\cdot\,)-P_tg(y)\bigr)F(y)\,\mu(\mathrm dy)\Bigr\|_{L^\infty_M}
 &\lesssim t^{\beta/d_w}\norm{g}_{\mathcal{BC}_M^\beta}\norm{F}_{L^\infty_M},\label{ineq:CE frozen coefficient size}\\
 \Bigl\|Q_r^{(1)}\int_M\mathcal P_t(\,\cdot\,,y)\bigl(g(\,\cdot\,)-P_tg(y)\bigr)F(y)\,\mu(\mathrm dy)\Bigr\|_{L^\infty_M}
 &\lesssim (t\wedge r)^{\beta/d_w}\norm{g}_{\mathcal{BC}_M^\beta}\norm{F}_{L^\infty_M}.\label{ineq:CE frozen coefficient block}
\end{align}
\end{lemma}
\begin{proof}
      We first note that
      \begin{align*}
            \Bigl| \int_M \mathcal P_t(x,y) (g(x) - P_tg(y)) F(y) \, \mu(\mathrm dy) \Bigr|
            &{\overset{\mathrm{Lem~\ref{lem:mollified holder}}}{\lesssim}}
            \int_M \mathcal G_t(x,y) (t^{\beta/d_w} +d(x,y)^\beta) \mu(\mathrm dy) \inorm{g}_{\mathcal{BC}_M^\beta} \inorm{F}_{L^\infty_M}\\
            &{\overset{\mathrm{Lem~\ref{lem:kernel facts}}}{\lesssim}} t^{\beta/d_w} \inorm{g}_{\mathcal{BC}_M^\beta} \inorm{F}_{L^\infty_M},
      \end{align*}
      which is the first inequality. On the other hand, since $\inorm{Q^{(1)}_r}_{L^\infty_M \to L^\infty_M} \lesssim 1$, we see the $t^{\beta/d_w}$ part of the second inequality also holds. Now consider
      \begin{align*}
            &\Bigl|\int_M Q^{(1)}_r(x,z)\Bigl(\int_M \mathcal P_t(z, y)(g(z) - P_tg(y))F(y) \mu(\mathrm dy)\Bigr)\mu(\mathrm dz)\Bigr|\\
            &\quad\le \int_M |Q^{(1)}_r(x,z)|\,|g(z) - g(x)|\, |\mathcal P_tF(z)| \mu(\mathrm dz) + \int_M |(Q_r^{(1)}\mathcal P_t)(x,y)| \,|g(x) - P_tg(y)| \, |F(y)| \mu(\mathrm dy)\\
            &\quad \lesssim \Bigl[\int_M\mathcal G_r(x,z)d(x,z)^\beta\,\mu(\mathrm dz)+\frac{r}{r\vee t}\int_M\mathcal G_{r\vee t}(x,y)\bigl(t^{\beta/d_w}+d(x,y)^\beta\bigr)\mu(\mathrm dy)\Bigr]\norm{g}_{\mathcal{BC}_M^\beta}\norm{F}_{L^\infty_M}\\
            &\quad{\overset{\mathrm{Lem~\ref{lem:kernel facts}}}{\lesssim}}\Bigl[r^{\beta/d_w}+\frac{r}{r\vee t}(r\vee t)^{\beta/d_w}\Bigr]\norm{g}_{\mathcal{BC}_M^\beta}\norm{F}_{L^\infty_M}
 \le2r^{\beta/d_w}\norm{g}_{\mathcal{BC}_M^\beta}\norm{F}_{L^\infty_M},
      \end{align*}
      where we used the fact that $\beta \le 1 \le d_w$ in the last inequality.
\end{proof}

\noindent Lemmas~\ref{lem:CE centered generator} and~\ref{lem:CE frozen coefficient} now give the estimate of the part of the commutator without energy measures.
\begin{lemma}[{Commutator estimate without energy measures}]\label{lem:CE scalar commutator}
      Let $-d_w<\alpha<d_w$, $\gamma<d_w$, $0<\beta \le 1$ with $\alpha+\beta<d_w$, $\alpha+\beta+\gamma>0$, and $\alpha+\gamma <0$.  Let $\mathrm{com}_{\mathrm S}$ be as in~\eqref{eq:commutator energy first level decomposition}.
      Then it  holds uniformly in $f,g,h\in\mathcal S$ that
      $
            \norm{\mathrm{com}_{\mathrm{S}}(f,g,h)}_{\Binf{\alpha+\beta+\gamma}}
            \lesssim
            \norm{f}_{\Binf\alpha} \norm{g}_{\mathcal{BC}_M^\beta} \norm{h}_{\Binf\gamma}
      $.
\end{lemma}

\begin{proof}
Fix $j\in\{1,2\}$ and write $(\mathcal P_t^2,\mathcal P_t^3):=(\mathcal Q_t^{j,2},\mathcal Q_t^{j,1})$, which is $(\mathsf Q_t,(tL)\mathsf P_t)$ or $((tL)\mathsf P_t,\mathsf Q_t)$ by~\eqref{eq:heat block pairs}. It is enough to bound the $j$-th term of $\mathrm{com}_{\mathrm S}(f,g,h)$ in~\eqref{eq:commutator energy first level decomposition}.
We first observe that for each $x \in M$,
\begin{equation}\label{eq:CE I scalar decomposition}
      \begin{aligned}
            &\int_0^1\mathsf P_t\bigl(\mathcal P_t^2(\Pi_g(f)-g(x)f)\cdot\mathcal P_t^3h\bigr)(x)\frac{\mathrm dt}{t}\\
            &\quad=\int_0^1\mathsf P_t\left(
                  \bigl[\mathcal P_t^2\Pi_g(f)-(P_tg)\mathcal P_t^2f\bigr]
                                                \mathcal P_t^3h\right)(x)\frac{\mathrm dt}{t}\\
            &\qquad\qquad-\int_0^1\int_M\mathsf P_t(x,y)
                  \bigl(g(x)-P_t g(y)\bigr)
                  \mathcal P_t^2f(y)\mathcal P_t^3h(y)\,\mu(\mathrm dy)
                                                      \frac{\mathrm dt}{t}.
      \end{aligned}
\end{equation}
For the first term on the right hand side of \eqref{eq:CE I scalar decomposition}, since $\mathcal P^2,\mathcal P^3\in \mathcal{HC}^1$ and $\mathcal P_t^2=tL\widetilde{\mathcal P}_t$ for some $\widetilde{\mathcal P}\in\mathcal{HC}$, we see
\begin{align}\label{ineq:CE final scalar size}
      \norm{
            \bigl[\mathcal P_t^2\Pi_g(f)-(P_tg)\mathcal P_t^2f\bigr]
            \mathcal P_t^3h
            }_{L^\infty_M}
      & \le
      \norm{
            \bigl[\mathcal P_t^2\Pi_g(f)-(P_tg)\mathcal P_t^2f\bigr]
      }_{L^\infty_M}
      \norm{
            \mathcal P_t^3h
      }_{L^\infty_M}\\
      &{\overset{\mathrm{Lem~\ref{lem:CE centered generator}}}{\lesssim}} t^{(\alpha+\beta)/d_w} \norm{f}_{\Binf{\alpha}}\norm{g}_{\mathcal{BC}_M^\beta} \norm{\mathcal P^3_{t} h}_{L^\infty_M}\\
      &\lesssim
      t^{(\alpha+\beta+\gamma)/d_w}
      \norm{f}_{\Binf\alpha}\norm{g}_{\mathcal{BC}_M^\beta}
      \norm{h}_{\Binf\gamma}.
\end{align}
Therefore, by Lemma \ref{lem:pcs-direct-blocks}, it holds uniformly in $0<r,t \le 1$ that
\begin{align}\label{eq:CE I scalar decomposition 1}
      \bigl\|Q_r^{(1)}\mathsf P_t\left(
            \bigl[\mathcal P_t^2\Pi_g(f)-(P_tg)\mathcal P_t^2f\bigr]
                              \mathcal P_t^3h\right)\bigr\|_{L^\infty_M}
      \lesssim\frac r{r\vee t} t^{(\alpha+\beta+\gamma)/d_w}
      \norm{f}_{\Binf\alpha}\norm{g}_{\mathcal{BC}_M^\beta}\norm{h}_{\Binf\gamma}.
\end{align}
      For the second term on the right hand side of \eqref{eq:CE I scalar decomposition}, we apply Lemma~\ref{lem:CE frozen coefficient} with $\mathcal P=\mathsf P$ and $F=\mathcal P_t^2f\cdot\mathcal P_t^3h$. Since $\mathcal P^2,\mathcal P^3\in\mathcal{HC}^1$, $\norm{F}_{L^\infty_M}\lesssim t^{(\alpha+\gamma)/d_w}\norm{f}_{\Binf\alpha}\norm{h}_{\Binf\gamma}$. Therefore,
\begin{align*}
      \Bigl\|Q_r^{(1)}\int_M\mathsf P_t(\,\cdot\,,y)\bigl(g(\,\cdot\,)-P_tg(y)\bigr)\mathcal P_t^2f(y)\mathcal P_t^3h(y)\,\mu(\mathrm dy)\Bigr\|_{L^\infty_M}
      \lesssim(t\wedge r)^{\frac{\beta}{d_w}}t^{\frac{\alpha+\gamma}{d_w}}\norm{f}_{\Binf\alpha}\norm{g}_{\mathcal{BC}_M^\beta}\norm{h}_{\Binf\gamma}.
\end{align*}
      Insert this and \eqref{eq:CE I scalar decomposition 1} into \eqref{eq:CE I scalar decomposition}, for $j=1,2$, to see
\begin{align*}
      \norm{Q^{(1)}_r\mathrm{com}_{\mathrm S}(f,g,h)}_{L^\infty_M}
      &\lesssim\int_0^1\Bigl[\frac{r}{r\vee t}\,t^{(\alpha+\beta+\gamma)/d_w}+(t\wedge r)^{\beta/d_w}t^{(\alpha+\gamma)/d_w}\Bigr]\frac{\mathrm dt}{t}\,\norm{f}_{\Binf\alpha}\norm{g}_{\mathcal{BC}_M^\beta}\norm{h}_{\Binf\gamma}\\
      &\overset{\mathrm{Lem~\ref{lem:integral-split}}}{\lesssim}r^{(\alpha+\beta+\gamma)/d_w}\norm{f}_{\Binf\alpha}\norm{g}_{\mathcal{BC}_M^\beta}\norm{h}_{\Binf\gamma}.
\end{align*}
      Since $P_1$ is bounded on $L^\infty_M$, the same two bounds with $1$ in place of $r/(r\vee t)$ and $t$ in place of $t\wedge r$ give $\norm{P_1\mathrm{com}_{\mathrm S}(f,g,h)}_{L^\infty_M}\lesssim\int_0^1t^{(\alpha+\beta+\gamma)/d_w}\frac{\mathrm dt}{t}\,\norm{f}_{\Binf\alpha}\norm{g}_{\mathcal{BC}_M^\beta}\norm{h}_{\Binf\gamma}$, which is finite as $\alpha+\beta+\gamma>0$. Hence the desired result holds.
\end{proof}

To prove Theorem \ref{thm:commutator estimates},  it is enough to estimate the energy measure part $\mathrm{com}_\Gamma$ of~\eqref{eq:commutator energy first level decomposition}, which involves the sum over the three triples in~\eqref{eq:resonant term}. Let us fix one of the three energy triples and set
\begin{align}\label{eq:CE final split}
      \mathcal{J}(f,g,h)
      :=&\int_0^1t\left[
            \mathcal P_t^1\Gamma(\mathcal P_t^2\Pi_g(f),\mathcal P_t^3h)
                  -g\,\mathcal P_t^1\Gamma(\mathcal P_t^2f,\mathcal P_t^3h)
                  \right]\frac{\mathrm dt}{t}.
\end{align}
\begin{prop}\label{prop: commutator energy estiamtes part 1}
      Let $\mathcal J$ be as in \eqref{eq:CE final split}, and assume $\alpha,\beta,\gamma$ satisfy the conditions of Theorem \ref{thm:commutator estimates}. Then it holds uniformly in $f,g,h \in \mathcal S$ that
      \begin{align}
            \norm{\mathcal J(f,g,h)}_{\Binf{\min\{\alpha+\beta,\Theta\}+\gamma}}
            \lesssim
            \norm{f}_{\Binf{\alpha}}\norm{g}_{\Binf{\beta}}\norm{h}_{\Binf{\gamma}}.
      \end{align}
\end{prop}
\begin{proof}
We integrate by parts with~\eqref{eq:weak ibp} and then replace $g(z)$ by $P_tg(y)$, where $y$ is the variable of integration. For $0<t\le1$ and $z\in M$, this gives
\begin{align}\label{eq:CE unified combined ibp}
 &t\mathcal P_t^1\Gamma(\mathcal P_t^2\Pi_g(f),\mathcal P_t^3h)(z)
 -tg(z)\cdot\mathcal P_t^1\Gamma(\mathcal P_t^2f,\mathcal P_t^3h)(z) \nonumber\\
 &\quad\overset{\eqref{eq:weak ibp}}{=}
 \mathcal P_t^1\bigl(tL\mathcal P_t^2\Pi_g(f)\cdot\mathcal P_t^3h\bigr)(z)
 -t\int_M\mathcal P_t^3h(y)\,
     \mathrm d\Gamma\bigl(\mathcal P_t^1(z,\cdot),\mathcal P_t^2\Pi_g(f)\bigr)(y) \nonumber\\
 &\qquad-g(z)\cdot\mathcal P_t^1\bigl(tL\mathcal P_t^2f\cdot\mathcal P_t^3h\bigr)(z)
 +t\int_M\mathcal P_t^3h(y)\cdot g(z)\,
     \mathrm d\Gamma\bigl(\mathcal P_t^1(z,\cdot),\mathcal P_t^2f\bigr)(y) \nonumber\\
 &\quad=\mathcal P_t^1\bigl[
     (tL\mathcal P_t^2\Pi_g(f)-(P_tg)\cdot tL\mathcal P_t^2f)
       \cdot\mathcal P_t^3h\bigr](z) \nonumber\\
 &\qquad+t\int_M\mathcal P_t^3h(y)\,
     \Gamma\bigl(P_tg(y)\cdot\mathcal P_t^2f-\mathcal P_t^2\Pi_g(f),
                 \mathcal P_t^1(z,\cdot)\bigr)(\mathrm dy) \nonumber\\
 &\qquad+\mathcal P_t^1\bigl[
     (P_tg-g(z))\cdot tL\mathcal P_t^2f\cdot\mathcal P_t^3h\bigr](z) \nonumber\\
 &\qquad+t\int_M\mathcal P_t^3h(y)\cdot(g(z)-P_tg(y))\,
     \Gamma\bigl(\mathcal P_t^2f,\mathcal P_t^1(z,\cdot)\bigr)(\mathrm dy) =: \sum_{i = 1}^4 J^i_t.
\end{align}
Since $\alpha \in (-d_w, d_w)$, $0<\beta < \Theta$ and $\alpha+\beta < d_w$, we see
\begin{align}\label{ineq:CE energy I_1}
      \inorm{Q^{(1)}_r J_t^1}_{L^\infty_M} &\lesssim \frac{r}{r\vee t} \norm{
     (tL\mathcal P_t^2\Pi_g(f)-(P_tg)\cdot tL\mathcal P_t^2f)}_{L^\infty_M}
       \norm{\mathcal P_t^3h}_{L^\infty_M}\nonumber\\
       &{\overset{\mathrm{Lem~\ref{lem:CE centered generator}}}{\lesssim}} \frac{r}{r \vee t} t^{(\alpha+\beta+\gamma)/d_w} \norm{f}_{\mathcal B^\alpha_\infty} \norm{g}_{\Binf{\beta}}\norm{h}_{\Binf{\gamma}},
\end{align}
where we also used the fact that $\gamma < 0$ for the case where $\mathcal P^3 = \mathsf{P}$. Since $d_w - (\alpha+\beta+\gamma)>0$, Lemma~\ref{lem:integral-split} implies that
\begin{align}\label{ineq: CE energy B norm I1}
      \int_0^1 \bigl\|Q^{(1)}_r J_t^1\bigr\|_{L^\infty_M} \frac{\mathrm{d}t}{t}
      &\lesssim
            {\int_0^1\frac{r}{r\vee t}\,t^{\frac{\alpha+\beta+\gamma}{d_w}}\frac{\mathrm dt}{t}}\,
            \norm{f}_{\mathcal B^\alpha_\infty}\norm{g}_{\Binf{\beta}}\norm{h}_{\Binf{\gamma}}\\
            &{\overset{\mathrm{Lem~\ref{lem:integral-split}}}{\lesssim}} r^\frac{\alpha+\beta+\gamma}{d_w}\norm{f}_{\mathcal B^\alpha_\infty}\norm{g}_{\Binf{\beta}}\norm{h}_{\Binf{\gamma}}.
\end{align}

For $J^2$, consider that
\begin{align}
      Q^{(1)}_r J_t^2(x) = t \int_M \mathcal P_t^3 h(y) \Gamma \bigl({P_t g(y) \cdot \mathcal P_t^2 f - \mathcal{P}_t^2 \Pi_g(f),\, ({Q^{(1)}_r\mathcal P_t^1})(x,\cdot)}\bigr)(\mathrm dy).
\end{align}
Therefore, recalling $\nu_t$ in Lemma \ref{lem:CE frozen energy}, by the Cauchy--Schwarz inequality for energy measures~\eqref{ineq:cs for energy measure} and \eqref{eq:s_complete}, it holds uniformly in $x \in M$ that
\begin{align}\label{ineq:CE energy I_2}
      \bigl|Q^{(1)}_r J^2_t(x)\bigr|
      &\lesssim
            t^{\gamma/d_w+1}\norm{h}_{\Binf{\gamma}}
            \int_M \bigl|\Gamma \bigl({P_t g(y) \cdot \mathcal P_t^2 f - \mathcal{P}_t^2 \Pi_g(f),\, ({Q^{(1)}_r\mathcal P_t^1})(x,\cdot)}\bigr)\bigr|(\mathrm dy)\nonumber\\
      &=
            t^{\gamma/d_w+1}\norm{h}_{\Binf{\gamma}}
            \int_M P_{t+r}\abs{\Gamma \pr{P_t g(y) \cdot \mathcal P_t^2 f - \mathcal{P}_t^2 \Pi_g(f),\, \pr{Q^{(1)}_r\mathcal P_t^1}(x,\cdot)}}(y)\mu(\mathrm dy)\nonumber\\
      &\le
             t^{\gamma/d_w+1}\norm{h}_{\Binf{\gamma}}
             \int_M
                  \left[P_{t+r}\nu_t(y)\right]^\frac{1}{2}
                  \left[P_{t+r} \Gamma\pr{(Q^{(1)}_r\mathcal P_t^1)(x,\cdot)}(y)\right]^\frac{1}{2}
            \mu(\mathrm dy)\nonumber\\
      &{\overset{\mathrm{Lem~\ref{lem:CE frozen energy}}}{\lesssim}}
            t^{\frac{\gamma}{d_w}+1} t^{\frac{\min\{\alpha+\beta,\Theta\}}{d_w} - \frac{1}{2}} 
                  \norm{f}_{\Binf{\alpha}}\norm{g}_{\Binf{\beta}}\norm{h}_{\Binf{\gamma}}
                  \int_M \left[P_{t+r} \Gamma\pr{(Q^{(1)}_r\mathcal P_t^1)(x,\cdot)}(y)\right]^\frac{1}{2}
            \mu(\mathrm dy)\nonumber\\
      &{\overset{\mathrm{Lem~\ref{lem:resonance localized energy pairing}}}{\lesssim}}
            \frac{r}{t\vee r}\pr{\frac{t}{t\vee r}}^\frac{1}{2}
            t^{(\min\{\alpha+\beta,\Theta\}+\gamma)/d_w}
             \norm{f}_{\Binf{\alpha}}\norm{g}_{\Binf{\beta}}\norm{h}_{\Binf{\gamma}}.
\end{align}
      In the last line, we used~\eqref{eq:pcs-composite-identity} of Lemma \ref{lem:pcs-direct-blocks} for $Q^{(1)}_r\mathcal P^1_t$, Minkowski's inequality and \eqref{ineq:reson_loc_energy_main} of Lemma~\ref{lem:resonance localized energy pairing}.
      Since $\alpha+\beta+\gamma > 0$, we see $\gamma+\Theta > - \alpha \ge -d_w/2$. Hence,
\begin{align}\label{ineq: CE energy B norm I2}
      {\int_0^1 \inorm{Q^{(1)}_r J_t^2}_{L^\infty_M}\frac{\mathrm dt}{t}}\nonumber
      &\quad{\lesssim}\quad
            {\int_0^1\frac{r}{t\vee r}\Bigl(\frac{t}{t\vee r}\Bigr)^{\frac12}t^{(\min\{\alpha+\beta,\Theta\}+\gamma)/d_w}\frac{\mathrm dt}{t}}\,
            \norm{f}_{\Binf{\alpha}}\norm{g}_{\Binf{\beta}}\norm{h}_{\Binf{\gamma}}\nonumber\\
      &{\overset{\mathrm{Lem~\ref{lem:integral-split}}}{\lesssim}} {r^{(\min\{\alpha+\beta,\Theta\}+\gamma)/d_w}}\norm{f}_{\Binf{\alpha}}\norm{g}_{\Binf{\beta}}\norm{h}_{\Binf{\gamma}}.
\end{align}
For $J^3$, we see by Lemma~\ref{lem:CE frozen coefficient} with $F= tL\mathcal P_t^2f\cdot \mathcal P_t^3 h$ that
\begin{align}
      \int_0^1 \norm{Q_r^{(1)}J^3_t}_{L^\infty_M} \frac{\mathrm dt}{t} &{\overset{\mathrm{Lem~\ref{lem:CE frozen coefficient}}}{\lesssim}} \int_0^1 (t\wedge r)^\frac{\beta}{d_w} \norm{tL \mathcal P_t^2f\cdot \mathcal P_t^3 h}_{L^\infty_M}\frac{\mathrm dt}{t} \norm{g}_{\mathcal{BC}^\beta_M} \\
      &{\overset{\mathrm{Cor~\ref{cor:heat-block-bounds}}}{\lesssim}} \int_0^1 (t\wedge r)^\frac{\beta}{d_w} t^{\frac{\alpha+\gamma}{d_w}}\frac{\mathrm dt}{t} \inorm{f}_{\Binf{\alpha}} \norm{g}_{\mathcal{BC}^\beta_M} \inorm{h}_{\Binf{\gamma}}\\
      &{\overset{\mathrm{Lem~\ref{lem:integral-split}}}{\lesssim}} r^\frac{\alpha+\beta+\gamma}{d_w}\norm{f}_{\mathcal B^\alpha_\infty}
      \norm{g}_{\Binf{\beta}}\norm{h}_{\Binf{\gamma}},\label{ineq: CE energy B norm I3}
\end{align}
where we also used the fact that $(t\wedge r)^{\beta/d_w} t^{(\alpha+\gamma)/d_w} = (r/(t\vee r))^{\beta /d_w} t^{(\alpha+\beta+\gamma)/d_w}$ in the second line and $0< \beta < \Theta$ in the last line.

For the $J^4$ term, Lemma~\ref{lem:CE weighted energy pairing} first gives, uniformly in $x\in M$ and $0<r,t\le1$,
\begin{align}
      \abs{Q_r^{(1)}J_t^4(x)}
      &\lesssim
            t^{1+\gamma/d_w}\norm{h}_{\Binf{\gamma}}
            \int_M \mathcal G_r(x,z)
                  \int_M \abs{g(z)-P_tg(y)}
                        \abs{\Gamma(\mathcal P_t^2f,\mathcal P_t^1(z,\cdot))}
                        (\mathrm dy)\mu(\mathrm dz)\\
      &\overset{\mathrm{Lem~\ref{lem:CE weighted energy pairing}}}{\lesssim}
            t^{1/2+(\beta+\gamma)/d_w}
            \norm{h}_{\Binf{\gamma}}\norm{g}_{\Binf{\beta}}
            \int_M \mathcal G_r(x,z)
                  \bigl[P_{ct}\Gamma(\mathcal P_t^2f)(z)\bigr]^{1/2}
                  \mu(\mathrm dz)\\
      &\lesssim
            t^{1/2+(\beta+\gamma)/d_w}
            \norm{h}_{\Binf{\gamma}}\norm{g}_{\Binf{\beta}}
            \bigl[P_{c(t+r)}\Gamma(\mathcal P_t^2f)(x)\bigr]^{1/2}.\label{ineq:CE energy I4 first}
\end{align}
In the last step,  we used $\mathcal G_r\lesssim p_{cr}$ by \eqref{eq:G heat comparison}, Jensen's inequality and the semigroup property.

On the other hand, we consider for $t,r \in (0,1]$ and  $x \in M$ that
\begin{align}\label{eq:CE energy I4 decomposition}
      Q^{(1)}_r J^4_t(x)&=t \int_M Q^{(1)}_r(x,z)\int_M \mathcal P_t^3h(y) \cdot \pr{g(z) - g(x)} \Gamma\pr{\mathcal P_t^2f,\mathcal P_t^1(z,\cdot)}(\mathrm dy)\mu(\mathrm dz)\\
      &\quad + t  \int_M \mathcal P^3_th(y) \cdot\pr{g(x) - P_tg(y)} \Gamma \pr{\mathcal P_t^2f, (Q^{(1)}_r\mathcal{P}_t^1)(x,\cdot)}(\mathrm dy)\\
      &\quad =: J^{4,1}_{t,r}(x) + J^{4,2}_{t,r}(x).
\end{align}
Now consider for $x \in M$ that
\begin{align*}
 |J^{4,1}_{t,r}(x)|
 &\lesssim t^{1+\gamma/d_w}
 \norm{h}_{\Binf{\gamma}}
 \norm{g}_{\mathcal {BC}_M^\beta}
 \int_M\mathcal G_r(x,z) d(x,z)^\beta
       \int_M\bigl|\Gamma\bigl(
       \mathcal P_t^2f,\mathcal P_t^1(z,\cdot)
       \bigr)\bigr|(\mathrm dy)\,\mu(\mathrm dz)\\
 &{\overset{\mathrm{Lem~\ref{lem:kernel facts}}}{\lesssim}} t^{1+\gamma/d_w} r^{\beta/d_w}
 \norm{h}_{\Binf{\gamma}}\norm{g}_{\mathcal {BC}_M^\beta}
 \int_Mp_{cr}(x,z)
       \int_M\bigl|\Gamma\bigl(
       \mathcal P_t^2f,\mathcal P_t^1(z,\cdot)
       \bigr)\bigr|(\mathrm dy)\,\mu(\mathrm dz)\\
 &{\overset{\mathrm{Lem~\ref{lem:resonance localized energy pairing}}}{\lesssim}} t^{1/2+\gamma/d_w} r^{\beta/d_w}
 \norm{h}_{\Binf{\gamma}}\norm{g}_{\mathcal {BC}_M^\beta}
 \int_Mp_{cr}(x,z)
       \bigl[P_{c't}\Gamma(\mathcal P_t^2f)(z)\bigr]^{1/2}\,\mu(\mathrm dz)\\
 &\lesssim t^{1/2+\gamma/d_w} r^{\beta/d_w}
 \norm{h}_{\Binf{\gamma}}\norm{g}_{\Binf{\beta}}
 \norm{P_{c'(t+r)}\Gamma(\mathcal P_t^2f)}_{L^\infty_M}^{1/2},
\end{align*}
where we used~\eqref{eq:G heat comparison} in the second line, \eqref{ineq:reson_loc_weighted} of Lemma~\ref{lem:resonance localized energy pairing} with $\varphi\equiv1$ and \eqref{eq:G heat comparison} in the third line,  Jensen's inequality, the semigroup property and the fact that $0< \beta< \Theta$ in the last line. Also
\begin{align}\label{ineq: CE energy I42 step 1}
      \abs{J_{t,r}^{4,2}(x)} & \lesssim t^{\gamma/d_w +1} \norm{h}_{\Binf{\gamma}} \int_M \abs{g(x) - P_t g(y)} \abs{\Gamma(\mathcal P_t^2f, (Q^{(1)}_r\mathcal P_t^1)(x,\cdot))}(\mathrm dy).
\end{align}
By \eqref{eq:pcs-composite-identity} of Lemma \ref{lem:pcs-direct-blocks} for $Q^{(1)}_r\mathcal P^1_t$, it holds that
\begin{align*}
      &\int_M |{g(x) - P_t g(y)}|\, |{\Gamma(\mathcal P_t^2f, (Q^{(1)}_r\mathcal P_t^1)(x,\cdot))}|(\mathrm dy)\\
      &\quad\lesssim\sum_{j = 0}^m\frac{r}{t+r}\int_M \abs{g(x) - P_t g(y)}\, |{\Gamma(\mathcal P_t^2f, Q^{(1+j)}_{t+r}(x,\cdot))}|(\mathrm dy)\\
      &\quad{\overset{\mathrm{Lem~\ref{lem:CE weighted energy pairing}}}{\lesssim}}
             \frac{r}{t+r}(t+r)^{\beta/d_w - \frac{1}{2}}\norm{g}_{\Binf{\beta}}\norm{P_{c'(t+r)}\Gamma(\mathcal P_t^2 f)}_{L^\infty_M}^\frac{1}{2}.
\end{align*}
Insert this into \eqref{ineq: CE energy I42 step 1}  to see it holds uniformly in $t,r \in (0,1]$ that
\begin{align}
      \inorm{J^{4,2}_{t,r}}_{L^\infty_M}
      &\lesssim t^{1+\gamma/d_w}\frac{r}{t+r}(t+r)^{\beta/d_w - \frac{1}{2}}
            \inorm{h}_{\Binf{\gamma}}\inorm{g}_{\Binf{\beta}}
            \inorm{P_{c'(t+r)}\Gamma(\mathcal P_t^2f)}_{L^\infty_M}^{1/2}\\
      &\le  t^{1/2+\gamma/d_w} r^{\beta/d_w}
            \inorm{h}_{\Binf{\gamma}}\inorm{g}_{\Binf{\beta}}
            \inorm{P_{c'(t+r)}\Gamma(\mathcal P_t^2f)}_{L^\infty_M}^{1/2}.
\end{align}
Combining this with the estimate for $J^{4,1}$, we obtain
\begin{align}\label{ineq: CE energy I4 half}
      \inorm{Q_r^{(1)}J^{4}_t}_{L^\infty_M}\lesssim t^{1/2+\gamma/d_w} r^{\beta/d_w}
            \norm{h}_{\Binf{\gamma}}\norm{g}_{\Binf{\beta}}
            \norm{P_{c'(t+r)}\Gamma(\mathcal P_t^2f)}_{L^\infty_M}^{1/2}.
\end{align}
Combine this with \eqref{ineq:CE energy I4 first} to see it holds uniformly in $t,r \in (0,1]$ that
\begin{align}\label{ineq: CE energy I4}
      \inorm{Q_r^{(1)}J^4_t}_{L^\infty_M} \lesssim (t\wedge r)^{\beta/d_w} t^{\gamma/d_w +1/2} \norm{h}_{\Binf{\gamma}}\norm{g}_{\Binf{\beta}} \norm{P_{t+r}\Gamma(\mathcal P_t^2 f)}_{L^\infty_M}^\frac{1}{2}.
\end{align}
For the $\Gamma(\mathcal P_t^2f)$ term, recall that $\mathcal P^2\in\{\mathsf P,\mathsf Q\}$. For $\mathcal P^2 = \mathsf Q\in\mathcal{HC}^1$, since $\alpha<d_w$, Lemma~\ref{lem:gamma besov ts} gives
\begin{align}\label{ineq: CE energy Gamma f term}
      \norm{P_{t+r}\Gamma(\mathsf Q_tf)}_{L^\infty_M}^{1/2}
      &\lesssim
            t^{\alpha/d_w-1/2}\norm{f}_{\Binf{\alpha}}.
\end{align}
On the other hand, for $\mathcal P^2 = \mathsf{P}$, the identity
\[
      \mathsf P_t
      =\mathsf P_{t+r}
       +c_\Pi\int_t^{t+r}(\ell L)\mathsf Q_\ell
                        \frac{\mathrm d\ell}{\ell}
\]
and the Cauchy--Schwarz inequality for energy measures imply
\begin{align*}
      \norm{P_{t+r}\Gamma(\mathsf P_tf)}_{L^\infty_M}^{1/2}
      &\le
            c_\Pi\int_t^{t+r}
                  \norm{P_{t+r}\Gamma((\ell L)\mathsf Q_\ell f)}
                        _{L^\infty_M}^{1/2}
                  \frac{\mathrm d\ell}{\ell}
            +\norm{P_{t+r}\Gamma(\mathsf P_{t+r}f)}
                        _{L^\infty_M}^{1/2}\\
      &\lesssim
            \norm{f}_{\Binf{\alpha}}
            \int_t^{t+r}\ell^{\alpha/d_w-1/2}
                  \frac{\mathrm d\ell}{\ell}
            +(t+r)^{\min\{\alpha,\Theta-\beta\}/d_w-1/2}
                  \norm{f}_{\Binf{\alpha}}\\
      &\lesssim \bigl({
            t^{\frac{\alpha}{d_w}-\frac{1}{2}}\log\bigl({\frac{t+r}{t}}\bigr) + (t+r)^{\min\{\alpha, \Theta - \beta\}/d_w - \frac{1}{2}}
                  } \bigr)\norm{f}_{\Binf{\alpha}} .
\end{align*}
Here we used $(\ell L)\mathsf Q_\ell\in\mathcal{HC}^1$ for the integral term, and  Lemma~\ref{lem:gamma besov ts}  in the second line and the fact that $\alpha \le \frac{d_w}{2}$ in the last line. Combining this with \eqref{ineq: CE energy Gamma f term}, we obtain
\begin{align*}
      \norm{P_{t+r}\Gamma(\mathcal P_t^2f)}_{L^\infty_M}^{1/2}
      &\lesssim
            \Bigl[{(t+r)^{\frac{\min\{\alpha,\Theta-\beta\}}{d_w}-\frac{1}{2}} + t^{\frac{\alpha}{d_w} -\frac{1}{2}} \bigl({1+\log \frac{t+r}{t}}\bigr)}\Bigr]
            \norm{f}_{\Binf{\alpha}}.
\end{align*}
Let $\eta=\min\{\alpha,\Theta-\beta\}+\beta+\gamma = \min\{\alpha+\beta, \Theta\}+\gamma$. Our assumptions imply
\[
      1/2+ {(\beta+\gamma)}/{d_w}
      \ge ({\alpha+\beta+\gamma})/{d_w}>0,
      \qquad
      \eta-\beta\le\alpha+\gamma<0.
\]
Therefore, the substitution $t=ru$ gives
\begin{gather*}
      \int_0^1
            (t\wedge r)^{\beta/d_w}
            t^{1/2+\gamma/d_w}
            (t+r)^{\min\{\alpha,\Theta-\beta\}/d_w-1/2}
            \frac{\mathrm dt}{t}
      \lesssim r^{\eta/d_w},\\
      \int_0^1
            (t\wedge r)^{\beta/d_w}
            t^{(\alpha+\gamma)/d_w}
            \Bigl({1+\log\frac{t+r}{t}}\Bigr)
            \frac{\mathrm dt}{t}
      \lesssim r^{(\alpha+\beta+\gamma)/d_w}.
\end{gather*}
Combining these estimates with \eqref{ineq: CE energy I4}, and using $\eta\le\alpha+\beta+\gamma$ and $0<r\le1$, we conclude that
\begin{align*}
      \int_0^1\inorm{Q_r^{(1)}J_t^4}_{L^\infty_M}
            \frac{\mathrm dt}{t}
      &\lesssim
            \pr{r^{\eta/d_w}+r^{(\alpha+\beta+\gamma)/d_w}}
            \norm{f}_{\Binf{\alpha}}
            \norm{g}_{\Binf{\beta}}\norm{h}_{\Binf{\gamma}}\\
      &\lesssim
            r^{\eta/d_w}
            \norm{f}_{\Binf{\alpha}}
            \norm{g}_{\Binf{\beta}}\norm{h}_{\Binf{\gamma}}.
\end{align*}
Combine this with \eqref{ineq: CE energy B norm I1}, \eqref{ineq: CE energy B norm I2} and \eqref{ineq: CE energy B norm I3} to see uniformly in $r \in (0,1]$ that
\begin{align*}
      \inorm{Q^{(1)}_r\mathcal J(f,g,h)}_{L^\infty_M }
      \lesssim  r^{\eta/d_w}
            \norm{f}_{\Binf{\alpha}}\norm{g}_{\Binf{\beta}}\norm{h}_{\Binf{\gamma}}.
\end{align*}
The low-frequency block is estimated in the same way, replacing $Q_r^{(1)}$ by $P_1$. Hence the desired result holds.
\end{proof}
\begin{proof}[Proof of Theorem \ref{thm:commutator estimates}]
By  Lemma~\ref{lem:CE scalar commutator} and Proposition \ref{prop: commutator energy estiamtes part 1}, we see uniformly in $f,g,h \in \mathcal{S}$ that
\begin{align}\label{ineq:CE final heat norm}
 \norm{\mathrm{com}(f,g,h)}_{\Binf\eta}
 \lesssim\norm{f}_{\Binf\alpha}\norm{g}_{\Binf\beta}\norm{h}_{\Binf\gamma}.
\end{align}
To obtain the membership in the completion, we note the above estimate holds with $\gamma+\varepsilon$ in place of $\gamma$ for sufficiently small $\varepsilon >0$. Hence, by Corollary~\ref{cor:besov-extension}, $\mathrm{com}$ extends continuously from $\Binf{\alpha}\times\Binf{\beta}\times\Binf{\gamma}$ to $\Binf{\eta}$.
\end{proof}

\section{Para-controlled calculus}
\label{sec:paracontrolled_calculus}
In this section, we first recall the definition of a paracontrolled distribution. We prove a version of the paracontrolled Schauder estimate in Section~\ref{sec:pc_schauder}. The corresponding paralinearization and controlled composition estimates are shown in Section~\ref{sec:paralinearization}.
We retain the fixed parameter and notation of Section~\ref{sec:commutator estimates}.
\subsection{Para-controlled distributions}\label{subsec:pc distributions}
We use the first-order paracontrolled pairs of~\cite[Definition~3.6]{GIP15} and their heat-semigroup formulation in~\cite[Section~4.1]{bailleul2016heat}. We keep the regularities of the Gubinelli derivative and the remainder separate, as in~\cite[Definition~3.4]{martini2025additive}.

\begin{definition}\label{def:para-controlled distribution}
Let $\alpha\in(-d_w,d_w)$, $\beta,\rho>0$, and $Z\in\Binf\alpha$. A pair $(f,f')\in\Binf\alpha\times\Binf\rho$ is \textbf{paracontrolled by $Z$} if
\begin{align*}
 f^\sharp:=\pr{f,f'}^\sharp:=f-\Pi_{f'}(Z)
       \in\Binf{\alpha+\beta}.
\end{align*}
We call $f'$ its \textbf{Gubinelli derivative} and $f^\sharp$ its \textbf{remainder}, and write $(f,f')\in\mathcal C_\alpha^{\beta,\rho}(Z)$.
For $\alpha>0$ and $\rho=\alpha$, we write $\mathcal C_\alpha^\beta(Z):=\mathcal C_\alpha^{\beta,\alpha}(Z)$.
\end{definition}

Here $\beta$ is the gain in the remainder and $\rho$ is the regularity of the derivative. Since $\rho>0$, \cite[Lemma~4.9]{chen2026wick} gives $f'\in L^\infty_M$; hence Proposition~\ref{prop:pe_para} and the controlled expansion
\begin{align}\label{eq:controlled expansion}
 f=\Pi_{f'}(Z)+f^\sharp
\end{align}
imply $f\in\Binf\alpha$ and $\inorm{f}_{\Binf\alpha}\lesssim\inorm{f'}_{\Binf\rho}\inorm{Z}_{\Binf\alpha} + \inorm{f^\sharp}_{\Binf{\alpha+\beta}}.$

Suppose $f\in\Binf\alpha$ and $\zeta\in\Binf\gamma$, where $0<\alpha<d_w$ and $-d_w<\gamma<0$. Bony's decomposition is formally
\begin{align}\label{eq:pcp bony}
 f\zeta=\Pi_f(\zeta)+\Pi_\zeta(f)+\Pi(f,\zeta)
                                      +\Delta_{-1}(f,\zeta).
\end{align}
Only the resonance may be undefined. By the definition of the commutator, for a controlled pair with $f = \Pi_{f'}(Z)+f^\sharp$, it splits formally into
\begin{align}\label{eq:pcp commutator split}
 \Pi(f,\zeta) = \mathrm{com}(Z,f',\zeta)+f'\Pi(Z,\zeta)+\Pi(f^\sharp,\zeta).
\end{align}
On the right-hand side of \eqref{eq:pcp commutator split}, the commutator is estimated in Theorem~\ref{thm:commutator estimates} and $\Pi(f^\sharp,\zeta)$ in Proposition~\ref{prop:pe_re_weak}, whereas $\Pi(Z,\zeta)$ has to be given.

\subsection{Para-controlled Schauder estimate}\label{sec:pc_schauder}

In this subsection we prove that solving the heat equation and taking a para-product commute up to a more regular remainder. We follow the time averaging argument of \cite[Lemma~5.1]{GIP15}, keeping the spatial para-product of Definition~\ref{def:para_product}.

Fix $T>0$. For a Banach space $X$, write $\mathcal C_TX=\mathcal C([0,T];X)$ and $\mathcal C_T^\alpha X=\mathcal C^\alpha([0,T];X)$ for $0<\alpha<1$, with their natural norms, and set
\[
 E_T^\beta:=\mathcal C_T\Binf{\beta}\cap \mathcal C_T^{\beta/d_w}L^\infty_M,
 \qquad
 \norm{f}_{E_T^\beta}:=\norm{f}_{\mathcal C_T\Binf{\beta}}
       +\norm{f}_{\mathcal C_T^{\beta/d_w}L^\infty_M},\quad f \in E_T^\beta.
\]
Throughout this subsection the indices satisfy
\begin{align}\label{eq:pcs-range}
 0<\beta<\Theta,\qquad 0<\alpha<d_w.
\end{align}

For a time-dependent source $f$, denote the heat integral with zero initial value by
\begin{align}\label{eq:pcs-Z}
 \mathcal Z(f)_t:=\int_0^tP_{t-s}f_s\,\mathrm ds.
\end{align}
The following lemma is a slight modification of \cite[Proposition 4.10]{chen2026wick}. We give its proof in Appendix~\ref{sec:appendix}.
\begin{lemma}[Schauder estimate]\label{lem:pcs-schauder}
Fix $T>0$. Let $0<\sigma<2d_w$ and $f\in \mathcal C_T\Binf{\sigma-d_w}$. Then the integral \eqref{eq:pcs-Z} converges absolutely in $\mathcal C_M$ and
\[
 \mathcal Z(f)\in \mathcal C_T\Binf{\sigma},\qquad \norm{\mathcal Z(f)}_{\mathcal C_T\Binf{\sigma}} \lesssim\norm{f}_{\mathcal C_T\Binf{\sigma-d_w}}.
\]
If $0<\sigma<d_w$, then $\mathcal Z(f)\in E_T^\sigma$ and $\inorm{\mathcal Z(f)}_{E_T^\sigma}\lesssim\inorm{f}_{\mathcal C_T\Binf{\sigma-d_w}}$, with constants independent of $T\in(0,1]$.
Finally, for $0<\sigma<2d_w$, it holds uniformly in $\zeta\in\Binf{\sigma-d_w}$ that $\inorm{(1+L)^{-1}\zeta}_{\Binf\sigma}\lesssim\inorm{\zeta}_{\Binf{\sigma-d_w}}$.
\end{lemma}

We define the following norm for later uses. For $a\in\R$ and $b\ge0$, we denote by $\mathcal V^{(a,b)}_T$ the collection of functions in $\mathcal C((0,T];\Binf{a+b})$ with finite norm
\begin{align}\label{eq:pam_weighted_spaces}
  \norm{f}_{\mathcal V^{(a,b)}_T}:=\sup_{0<t\le T}t^{b/d_w}\norm{f_t}_{\Binf{a+b}}.
\end{align}
The following variant of Lemma~\ref{lem:pcs-schauder} is proved in Appendix~\ref{sec:appendix}.

\begin{lemma}\label{lem:pam_weighted_schauder}
      Let $\alpha,\beta,\delta>0$ with $\alpha+\beta+\delta<d_w$. The following hold uniformly in $T\in(0,1]$.
      \begin{enumerate}
            \item If $f\in\Binf\alpha$, then
            \begin{equation}\label{eq:pam_initial_alpha}
                  \norm{P_tf}_{E_T^\alpha\cap \mathcal V^{(\alpha,\beta)}_T}\lesssim\norm{f}_{\Binf\alpha}.
            \end{equation}
            \item If $f\in \mathcal{V}^{(\alpha + \delta - d_w,\beta)}_T$, then $\mathcal Z(f) \in E_T^\alpha\cap {\mathcal{V}^{(\alpha,\beta)}_T}$ with $\mathcal Z(f)_0 \equiv 0$, and
            \begin{equation}\label{eq:pam_weighted_duhamel}
                  \norm{\mathcal Z(f)}_{E_T^\alpha\cap \mathcal V^{(\alpha,\beta)}_T}
                  \lesssim T^{\delta/d_w} \norm{f}_{\mathcal V^{(\alpha+\delta - d_w,\beta)}_T}.
            \end{equation}
            In particular, if $f\in\mathcal C_T\Binf\alpha$, then $\inorm{\mathcal Z(f)}_{E_T^\alpha\cap \mathcal V^{(\alpha,\beta)}_T}\lesssim T^{\delta/d_w}\inorm{f}_{\mathcal C_T\Binf\alpha}$.
      \end{enumerate}
\end{lemma}

\noindent Let $f\in E_T^\beta$, $\zeta\in \mathcal C_T\Binf{\alpha-d_w}$ and $Z=\mathcal Z(\zeta)$. Proposition~\ref{prop:pe_para} and Lemma~\ref{lem:pcs-schauder} already place $\mathcal Z(\Pi_f\zeta)$ and $\Pi_fZ$ in $\mathcal C_T\Binf{\alpha}$.

\begin{theorem}[Para-controlled Schauder estimate]\label{thm:pc-schauder}
      Under \eqref{eq:pcs-range}, suppose $T>0$. For $f\in E_T^\beta$ and $\zeta\in\mathcal C_T\Binf{\alpha-d_w}$, set $Z=\mathcal Z(\zeta)$. Then
      $
      \mathcal Z(\Pi_f\zeta)-\Pi_fZ
      \in \mathcal C_T\Binf{\alpha+\beta}\cap \mathcal C_T^{\beta/d_w}L^\infty_M.
      $
      The following bound holds uniformly in $f$ and $\zeta$.
      \begin{align}\label{eq:pcs-direct-conclusion}
            &\norm{\mathcal Z(\Pi_f\zeta)-\Pi_fZ}_{\mathcal C_T\Binf{\alpha+\beta}\cap \mathcal C_T^{\beta/d_w}L^\infty_M}
            \lesssim\norm{f}_{E_T^\beta} \norm{\zeta}_{\mathcal C_T\Binf{\alpha-d_w}}.
      \end{align}
      The implicit constant does not depend on $T\in(0,1]$.
\end{theorem}

\begin{remark}\label{rem:massive_duhamel}
Later in Section~\ref{sec:stationary_pam}, it is more convenient to use the massive heat integral:
\begin{equation}\label{eq:massive_duhamel}
  (\mathcal IF)_t:=\int_0^te^{-(t-s)}P_{t-s}F_s\,\mathrm ds .
\end{equation}
Since $(\mathcal IF)_t=e^{-t}\mathcal Z(e^{s}F_s)_t$ and multiplication by $e^{\pm t}$ is bounded on $\mathcal C_T\Binf a$, $E^a_T$ and $\mathcal V^{(a,b)}_T$ for $T\le1$, Lemma~\ref{lem:pcs-schauder}, Lemma~\ref{lem:pam_weighted_schauder} and Theorem~\ref{thm:pc-schauder} hold with $\mathcal I$ in the place of $\mathcal Z$.
\end{remark}

Throughout this subsection, we fix a non-negative $\varphi\in \mathcal C_c^\infty(\R)$ with $\int_\R\varphi(u)\,\mathrm du=1$. For $0<s\le1$, write $\varphi_s(r):=s^{-1}\varphi(r/s)$ and by extending $f$ constantly outside $[0,T]$, which preserves its spatial and temporal regularities, set
\[
 (\varphi_s^\star f)_t:=\int_\R\varphi_s(t-r)f_r\,\mathrm dr=\int_\R\varphi(u)f_{t-su}\,\mathrm du.
\]

\noindent We use the same heat-block notation as in \eqref{eq:CE repaired full paraproduct}: $(\mathcal Q_s^{1,1},\mathcal Q_s^{1,2})=((sL)\mathsf P_s,\mathsf Q_s)$,\text{ and } $(\mathcal Q_s^{2,1},\mathcal Q_s^{2,2})=(\mathsf Q_s,(sL)\mathsf P_s).$
For a time-dependent path $v$, we define the time-smoothed para-product
\begin{align}\label{eq:pcs-averaged}
 (\widetilde\Pi_fv)_t
 &:=c_\Pi\sum_{j=1}^2\int_0^1
 \mathcal Q_s^{j,1}\big((\mathsf P_s(\varphi_s^\star f)_t)\mathcal Q_s^{j,2}v_t\big)\,\frac{\mathrm ds}{s}.
\end{align}
Since $\mathcal LZ=\zeta$ for $\mathcal L=\partial_t+L$ and $Z_0=0$, we have the decomposition
\begin{align}\label{eq:pcs-resolved-transfer}
      \mathcal Z(\Pi_f\zeta)-\Pi_fZ
      &=\mathcal Z\big((\Pi_f-\widetilde\Pi_f)\zeta\big)
            +\mathcal Z(\widetilde\Pi_f\zeta)-\widetilde\Pi_fZ
            +(\widetilde\Pi_f-\Pi_f)Z \nonumber\\
      &=\mathcal Z\big((\Pi_f-\widetilde\Pi_f)\zeta\big)
            -\mathcal Z\big([\mathcal L,\widetilde\Pi_f]Z\big)
            +(\widetilde\Pi_f-\Pi_f)Z.
\end{align}
The following lemma gives the needed estimates for the right-hand side. Its proof is given in Section~\ref{subsec:proof_pcs_averaged_errors}.

\begin{lemma}\label{lem:pcs-averaged-errors}
      Let $f\in E_T^\beta$, $\zeta\in\mathcal C_T\Binf{\alpha-d_w}$, and $Z=\mathcal Z(\zeta)$.
      \begin{enumerate}[label=\textup{(\roman*)},ref=\textup{(\roman*)},wide=0pt,nosep]
            \item\label{item:pcs-averaged-errors-i}
            $(\Pi_f-\widetilde\Pi_f)\zeta,\,[\mathcal L,\widetilde\Pi_f]Z \in \mathcal C_T\Binf{\alpha+\beta-d_w}$ and satisfy
            \begin{align}\label{eq:pcs-error-spatial}
                  &\bigl\|(\Pi_f-\widetilde\Pi_f)\zeta\bigr\|_{\mathcal C_T\Binf{\alpha+\beta-d_w}}
                  +\bigl\|\ [\mathcal L,\widetilde\Pi_f]Z\ \bigr\|_{\mathcal C_T\Binf{\alpha+\beta-d_w}}
                  \lesssim \norm{f}_{E_T^\beta}
                                          \norm{\zeta}_{\mathcal C_T\Binf{\alpha-d_w}}.
            \end{align}
            \item\label{item:pcs-averaged-errors-ii}
            $
                  (\widetilde\Pi_f-\Pi_f)Z \in \mathcal C_T\Binf{\alpha+\beta}\cap\mathcal C_T^{\beta/d_w}L^\infty_M
            $
            and satisfies
            \begin{align}\label{eq:pcs-error-time}
            &\bigl\|(\widetilde\Pi_f-\Pi_f)Z\bigr\|_{\mathcal C_T\Binf{\alpha+\beta}}
            +\bigl\|(\widetilde\Pi_f-\Pi_f)Z\bigr\|_{\mathcal C_T^{\beta/d_w}L^\infty_M}
            \lesssim \norm{f}_{E_T^\beta}
                              \norm{\zeta}_{\mathcal C_T\Binf{\alpha-d_w}}.
            \end{align}
      \end{enumerate}
\end{lemma}

\begin{proof}[Proof of Theorem~\ref{thm:pc-schauder}]
Since $0<\alpha+\beta<2d_w$, apply the spatial estimate of Lemma~\ref{lem:pcs-schauder} with $\sigma=\alpha+\beta$ to see
\begin{align}\label{eq:pcs-resolved-spatial-bound}
 &\norm{\mathcal Z(\Pi_f\zeta)-\Pi_fZ}
                            _{\mathcal C_T\Binf{\alpha+\beta}}
 \nonumber\\*
 &\quad\le
      \bigl\|\mathcal Z\big((\Pi_f-\widetilde\Pi_f)\zeta\big)\bigr\|
                            _{\mathcal C_T\Binf{\alpha+\beta}}
      +\bigl\|\mathcal Z\big([\mathcal L,\widetilde\Pi_f]Z\big)\bigr\|
                            _{\mathcal C_T\Binf{\alpha+\beta}}
      +\bigl\|(\widetilde\Pi_f-\Pi_f)Z\bigr\|
                            _{\mathcal C_T\Binf{\alpha+\beta}}
 \nonumber\\*
 &\quad\overset{\mathrm{Lem~\ref{lem:pcs-schauder}}}{\lesssim}
 \bigl\|(\Pi_f-\widetilde\Pi_f)\zeta\bigr\|
                            _{\mathcal C_T\Binf{\alpha+\beta-d_w}}
 +\bigl\|[\mathcal L,\widetilde\Pi_f]Z\bigr\|
                            _{\mathcal C_T\Binf{\alpha+\beta-d_w}}
                            +\bigl\|(\widetilde\Pi_f-\Pi_f)Z\bigr\|
                            _{\mathcal C_T\Binf{\alpha+\beta}}
 \nonumber\\*
 &\quad\overset{\mathrm{Lem~\ref{lem:pcs-averaged-errors}}}{\lesssim}
 \norm{f}_{E_T^\beta}\norm{\zeta}_{\mathcal C_T\Binf{\alpha-d_w}}.
\end{align}

For the time estimate, $\alpha>0$ gives the embedding $\mathcal C_T\Binf{\alpha+\beta-d_w} \hookrightarrow \mathcal C_T\Binf{\beta-d_w}.$ Since $0<\beta<d_w$, apply Lemma~\ref{lem:pcs-schauder} with $\sigma=\beta$ to obtain
\begin{align}\label{eq:pcs-resolved-time-bound}
 &\norm{\mathcal Z(\Pi_f\zeta)-\Pi_fZ}
                            _{\mathcal C_T^{\beta/d_w}L^\infty_M}
 \nonumber\\*
 &\quad\le
 \bigl\|\mathcal Z\big((\Pi_f-\widetilde\Pi_f)\zeta\big)\bigr\|
                            _{\mathcal C_T^{\beta/d_w}L^\infty_M}
 +\bigl\|\mathcal Z\big([\mathcal L,\widetilde\Pi_f]Z\big)\bigr\|
                            _{\mathcal C_T^{\beta/d_w}L^\infty_M}
                            +\bigl\|(\widetilde\Pi_f-\Pi_f)Z\bigr\|
                            _{\mathcal C_T^{\beta/d_w}L^\infty_M}
 \nonumber\\*
 &\quad\overset{\mathrm{Lem~\ref{lem:pcs-schauder}}}{\lesssim}
 \bigl\|(\Pi_f-\widetilde\Pi_f)\zeta\bigr\|
                            _{\mathcal C_T\Binf{\beta-d_w}}
 +\bigl\|[\mathcal L,\widetilde\Pi_f]Z\bigr\|
                            _{\mathcal C_T\Binf{\beta-d_w}}
                            +\bigl\|(\widetilde\Pi_f-\Pi_f)Z\bigr\|
                            _{\mathcal C_T^{\beta/d_w}L^\infty_M}
 \nonumber\\*
 &\quad\lesssim
 \bigl\|(\Pi_f-\widetilde\Pi_f)\zeta\bigr\|
                            _{\mathcal C_T\Binf{\alpha+\beta-d_w}}
 +\bigl\|[\mathcal L,\widetilde\Pi_f]Z\bigr\|
                            _{\mathcal C_T\Binf{\alpha+\beta-d_w}}
                            +\bigl\|(\widetilde\Pi_f-\Pi_f)Z\bigr\|
                            _{\mathcal C_T^{\beta/d_w}L^\infty_M}
 \nonumber\\*
 &\quad\overset{\mathrm{Lem~\ref{lem:pcs-averaged-errors}}}{\lesssim}
 \norm{f}_{E_T^\beta}\norm{\zeta}_{\mathcal C_T\Binf{\alpha-d_w}}.
\end{align}
Combining \eqref{eq:pcs-resolved-spatial-bound} and \eqref{eq:pcs-resolved-time-bound} proves \eqref{eq:pcs-direct-conclusion}. For $T\le1$, extend $f$ and $\zeta$ constantly from $[0,T]$ to $[0,1]$. This changes neither the right side of~\eqref{eq:pcs-direct-conclusion} nor $\mathcal Z(\Pi_f\zeta)-\Pi_fZ$ on $[0,T]$, so the constant for $T=1$ serves for every $T\in(0,1]$.
\end{proof}

\subsection{Paralinearization and controlled composition}\label{sec:paralinearization}
In this subsection we show that the composition $g(u)$ of a para-controlled pair $(u,u')$ with a smooth function $g$ is again para-controlled, with Gubinelli derivative $g'(u)u'$ (Proposition~\ref{prop:controlled_composition}). The two ingredients are the paralinearization of $F(u)$, which says that $F(u)-\Pi_{F'(u)}(u)$ is twice as regular as $u$ (Lemma~\ref{lem:paralinearization}), and the composition of two para-products (Lemma~\ref{lem:associator}).

\begin{lemma}[Paralinearization]\label{lem:paralinearization}
  Let $0<s<\Theta$ and $F\in\mathcal C^2_\R$. For all $u \in \Binf{s}$, we have $F(u) - \Pi_{F'(u)}(u) \in \Binf{2s}$. Furthermore, it holds uniformly in $u \in \Binf{s}$ that
  \begin{align}\label{ineq:para-linearization-besov-bounds}
    \inorm{F(u) - \Pi_{F'(u)}(u)}_{\Binf{2s}}\lesssim \inorm{F(u)}_{L^\infty_M} +\inorm{F''(u)}_{L^\infty_M}\,\inorm{u}_{\Binf{s}}^2,
  \end{align}
  and the map $\Binf{s}\ni u\mapsto F(u)-\Pi_{F'(u)}(u)\in\Binf{2s}$ is continuous. If $F \in \mathcal C^3_\R$, $K>0$ and $I:=[-K,K]$, then it holds uniformly in $u,v \in \Binf{s}$ with $\inorm{u}_{L^\infty_M},\,\inorm{v}_{L^\infty_M}\le K$ that
  \begin{align}\label{eq:pl-lipschitz}
   & \inorm{\bigl[F(u)-\Pi_{F'(u)}(u)\bigr]-\bigl[F(v)-\Pi_{F'(v)}(v)\bigr]}_{\Binf{2s}}\\
    &\lesssim \inorm{F}_{\mathcal C^3_I}\Bigl[\inorm{u-v}_{L^\infty_M}
    +\bigl(\inorm{u}_{\Binf{s}}+\inorm{v}_{\Binf{s}}\bigr)\,\inorm{u-v}_{\Binf{s}}
    +\bigl(\inorm{u}_{\Binf{s}}+\inorm{v}_{\Binf{s}}\bigr)^2\,\inorm{u-v}_{L^\infty_M}\Bigr].
  \end{align}
  Here $\inorm{F}_{\mathcal C^k_I}:=\max_{0\le j\le k}\sup_{y\in I}\iabs{F^{(j)}(y)}$ for $F\in\mathcal C^k_\R$ and an interval $I\subset\R$, and the hidden constants do not depend on $F$ or $K$.
\end{lemma}
\noindent The proof of Lemma~\ref{lem:paralinearization} is given in Appendix~\ref{subsec:proofs paralinearization}.

\begin{lemma}[Composition in $\Binf\alpha$]\label{lem:besov_composition}
  Let $0 < \alpha < 2\Theta$, $K>0$ and $I:=[-K,K]$. If $F \in \mathcal C_\R^2$ and $u \in \Binf{\alpha}$, then $F(u)\in \Binf{\alpha}$. Furthermore, it holds uniformly in $u \in \Binf{\alpha}$ that
  \begin{align}
    \inorm{F(u)}_{\Binf{\alpha}} \lesssim \inorm{F(u)}_{L^\infty_M}
      + \inorm{F'(u)}_{L^\infty_M}\,\inorm{u}_{\Binf{\alpha}}
      + \inorm{F''(u)}_{L^\infty_M}\,\inorm{u}_{\Binf{\alpha/2}}^2.
  \end{align}
  \begin{enumerate}[label=\textup{(\alph*)}]
     \item\label{lem:besov_composition_a} If $\Theta  \le \alpha < 2\Theta$ and $F \in \mathcal C^3_\R$, then it holds uniformly for all $u,v \in \Binf{\alpha}$ with $\|{u}\|_{L^\infty_M},\,\|{v}\|_{L^\infty_M}\le K$ that
    \begin{equation}
      \begin{aligned}
      &\inorm{F(u)-F(v)}_{\Binf\alpha}\\
      &\lesssim
 \inorm{F}_{\mathcal C^3_I}\Bigl[\inorm{u-v}_{\Binf\alpha}
 +\bigl(\inorm{u}_{\Binf{\alpha/2}}+\inorm{v}_{\Binf{\alpha/2}}\bigr)
   \inorm{u-v}_{\Binf{\alpha/2}}\\
 &\qquad\qquad\qquad\qquad{+\bigl(\inorm{u}_{\Binf\alpha}+\inorm{v}_{\Binf\alpha}
   +\inorm{u}_{\Binf{\alpha/2}}^2+\inorm{v}_{\Binf{\alpha/2}}^2\bigr)
   \inorm{u-v}_{L^\infty_M}\Bigr]}.
      \end{aligned}
    \end{equation}
    \item\label{lem:besov_composition_b}  If $0< \alpha < \Theta$ and $F \in \mathcal C^2_\R$, then it holds uniformly for all $u,v \in \Binf{\alpha}$ with $\inorm{u}_{L^\infty_M},\,\inorm{v}_{L^\infty_M}\le K$ that
    \begin{equation}
      \begin{gathered}
      \inorm{F(u)-F(v)}_{\Binf\alpha}\lesssim
 \inorm{F}_{\mathcal C^2_I}\Bigl[\inorm{u-v}_{\Binf\alpha}
 +\bigl(\inorm{u}_{\Binf\alpha}+\inorm{v}_{\Binf\alpha}\bigr)
   \inorm{u-v}_{L^\infty_M}\Bigr].
      \end{gathered}
    \end{equation}
  \end{enumerate}
  The implicit constants do not depend on $F$ or $K$.
\end{lemma}
\begin{proof}
  Note that $0< \alpha/2 < \Theta$, so by Lemma \ref{lem:paralinearization}, it holds uniformly in $u \in \mathcal S$ that
  \begin{align}
    \inorm{F(u)}_{\Binf{\alpha}} &\le \inorm{\Pi_{F'(u)}(u)}_{\Binf{\alpha}}
    + \inorm{F(u)-\Pi_{F'(u)}(u)}_{\Binf{\alpha}}\\
    &\lesssim \inorm{F(u)}_{L^\infty_M}
      + \inorm{F'(u)}_{L^\infty_M}\,\inorm{u}_{\Binf{\alpha}}
      + \inorm{F''(u)}_{L^\infty_M}\,\inorm{u}_{\Binf{\alpha/2}}^2,
  \end{align}
  where in the last inequality, we used Proposition~\ref{prop:pe_para} to bound the first term and Lemma \ref{lem:paralinearization} for the second term.

  Next, we prove \ref{lem:besov_composition_a}. By adding and subtracting $\Pi_{F'(u)}(v)$, we obtain
  \begin{align}
     F(u)-F(v)&=\Pi_{F'(u)}(u-v)+\Pi_{F'(u)-F'(v)}(v)\\
     &\qquad +\bigl(\bigl[F(u)-\Pi_{F'(u)}(u)\bigr]-\bigl[F(v)-\Pi_{F'(v)}(v)\bigr]\bigr).
  \end{align}
  By Proposition~\ref{prop:pe_para}, we see it holds uniformly in $u,v \in \mathcal S$ that
  \begin{align}
    &\inorm{\Pi_{F'(u)}(u-v)}_{\Binf{\alpha}}+\inorm{\Pi_{F'(u)-F'(v)}(v)}_{\Binf{\alpha}}\\
    &\lesssim \inorm{F'(u)}_{L^\infty_M}\,\inorm{u-v}_{\Binf{\alpha}}
    +\inorm{F'(u)-F'(v)}_{L^\infty_M}\,\inorm{v}_{\Binf{\alpha}}\\
    &\lesssim \inorm{F'(u)}_{L^\infty_M}\,\inorm{u-v}_{\Binf{\alpha}} + \sup_{I}|F''|\, \inorm{u - v}_{L^\infty_M}\,\inorm{v}_{\Binf{\alpha}}.
  \end{align}
  Combining this estimate with Lemma~\ref{lem:paralinearization} applied to the third term proves~\ref{lem:besov_composition_a}.

  For \ref{lem:besov_composition_b}, since $0< \alpha < \Theta$, by Proposition~\ref{prop:holder=besov}, it is enough to verify \ref{lem:besov_composition_b} with the $\mathcal C^\alpha_M$ norm in place of the $\Binf{\alpha}$ norm. We may perform a first order Taylor expansion of $F(u(y))$ around $u(x)$, and set $w := u - v$ to see
  \begin{align}
    &\abs{F(u(y)) -F(v(y)) -\bigl(F(u(x)) - F(v(x))\bigr)} \\
    &\quad\le \abs{w(x) - w(y)} \int_0^1 \abs{F'((1-s)u(x)+su(y))} \mathrm ds\\
    &\qquad  + \abs{v(x) - v(y)} \int_0^1 \abs{F'((1-s)v(x)+sv(y))-F'((1-s)u(x)+su(y))} \mathrm ds\\
    &\quad\lesssim d(x,y)^\alpha \inorm{w}_{\mathcal C_M^\alpha} \inorm{F'(u)}_{L^\infty_M}
      + d(x,y)^\alpha \inorm{v}_{\mathcal C_M^\alpha} \sup_{I}|F''|\, \inorm{w}_{L^\infty_M}.
  \end{align}
  Divide both sides by $d(x,y)^\alpha$ with $x \neq y$ and take the supremum to see the desired result.
\end{proof}

\begin{lemma}[Composition of paraproducts]\label{lem:associator}
Let $0<\alpha<d_w$ and $0<\beta<\Theta$ with $\alpha+\beta<d_w$. For
$a\in\mathcal C_M$, $b\in\Binf\beta$ and $Z\in\Binf\alpha$, one has
$\Pi_a\pr{\Pi_b(Z)}-\Pi_{ab}(Z)\in\Binf{\alpha+\beta}$ and
\[
 \inorm{\Pi_a\pr{\Pi_b(Z)}-\Pi_{ab}(Z)}_{\Binf{\alpha+\beta}}\lesssim
 \inorm{a}_{L^\infty_M}\inorm{b}_{\Binf\beta}\inorm{Z}_{\Binf\alpha}.
\]
\end{lemma}
\noindent The proof of Lemma~\ref{lem:associator} is given in Appendix~\ref{subsec:proofs paralinearization}.

\begin{prop}[Controlled composition]\label{prop:controlled_composition}
  Let $\alpha, \beta >0$ with
  \begin{align}\label{eq:cc_window}
    \beta\le \alpha,\qquad \alpha+\beta<2\Theta.
  \end{align}
  Let $\beta \le \rho \le \alpha$ and $Z \in \Binf{\alpha}$.
  \begin{enumerate}[label=\textup{(\roman*)}]
  \item\label{prop:controlled_composition_i} If $g \in \mathcal C^3_\R$ and $(u,u')\in\mathcal C_\alpha^{\beta,\rho}(Z)$, then $(g(u),g'(u)u')\in\mathcal C_\alpha^{\beta,\rho}(Z)$ with
  \begin{equation}\label{eq:composition_remainder}
    g(u)^\sharp=\bigl[g(u)-\Pi_{g'(u)}(u)\bigr]+\Pi_{g'(u)}(u^\sharp)
      +\bigl[\Pi_{g'(u)}\pr{\Pi_{u'}(Z)}-\Pi_{g'(u)u'}(Z)\bigr].
  \end{equation}
  Furthermore, uniformly in $g$, $(u,u')$ and $Z$,
  \begin{equation}\label{eq:composition_remainder_bound}
    \begin{aligned}
      \inorm{g(u)^\sharp}_{\Binf{\alpha+\beta}}
      &\lesssim{}
      \inorm{g(u)}_{L^\infty_M}
          +
          \inorm{g''(u)}_{L^\infty_M}\,\inorm{u}_{\Binf{(\alpha+\beta)/2}}^2\\
          &\qquad+
          \inorm{g'(u)}_{L^\infty_M}\,\bigl(\inorm{u^\sharp}_{\Binf{\alpha+\beta}}
          +
          \inorm{u'}_{\Binf\beta}\inorm{Z}_{\Binf\alpha}\bigr).
 \end{aligned}
\end{equation}
  \item\label{prop:controlled_composition_ii} If in addition $g\in\mathcal C^4_\R$ in the case $\Theta\le\alpha<2\Theta$, then $(u',u^\sharp,Z)\mapsto(g'(u)u',g(u)^\sharp)$, with $u=\Pi_{u'}(Z)+u^\sharp$, is locally Lipschitz as a map from $\Binf\rho\times\Binf{\alpha+\beta}\times\Binf\alpha$ to  $\Binf\rho\times\Binf{\alpha+\beta}$.

  More precisely, let $K>0$ and let $(u',u^\sharp,Z)$, $(\bar u',\bar u^\sharp,\bar Z)$ be such that the norms of $u$, $\bar u$, $Z$, $\bar Z$ in $\Binf\alpha$ and of $u'$, $\bar u'$ in $\Binf\rho$ are at most $K$, where $\bar u=\Pi_{\bar u'}(\bar Z)+\bar u^\sharp$. Then there is a bounded interval $I$, depending only on $K$, such that
  \begin{align}
    \inorm{g'(u)u'-g'(\bar u)\bar u'}_{\Binf\rho}
    &\lesssim\inorm{g}_{\mathcal C^k_I}\,(1+K)^3\bigl(\inorm{u-\bar u}_{\Binf\alpha}+\inorm{u'-\bar u'}_{\Binf\rho}\bigr),\label{eq:composition_derivative_lipschitz}\\
    \|{g(u)^\sharp-g(\bar u)^\sharp}\|_{\Binf{\alpha+\beta}}
    &\lesssim\inorm{g}_{\mathcal C^k_I}\,(1+K)^3\,
       \Bigl[\bigl(1+\|u^\sharp\|_{\Binf{\alpha+\beta}}\bigr)\inorm{u-\bar u}_{\Binf\alpha}
       +\inorm{u'-\bar u'}_{\Binf\rho}\notag\\
    &\qquad\qquad\qquad\qquad\quad
       +\|u^\sharp-\bar u^\sharp\|_{\Binf{\alpha+\beta}}
       +\|{Z-\bar Z}\|_{\Binf\alpha}\Bigr].\label{eq:composition_lipschitz}
  \end{align}
  Here $k=3$ if $\alpha<\Theta$ and $k=4$ if $\Theta\le\alpha<2\Theta$, $\inorm{g}_{\mathcal C^k_I}$ is as in Lemma~\ref{lem:paralinearization}, and the hidden constants do not depend on $K$ or on $g$.
  \end{enumerate}
\end{prop}
\begin{proof}
  We first prove part~\ref{prop:controlled_composition_i}. Note that \eqref{eq:cc_window} implies that $0< \alpha < 2\Theta$. Since $g \in \mathcal C^3_\R$, we see by Lemma~\ref{lem:besov_composition} that $g(u) \in \Binf{\alpha}$ and $g'(u) \in \Binf{\alpha}$. Therefore, since $\rho \le \alpha$, we see by Lemma~\ref{lem:besov_product} that $g'(u)u' \in \Binf\rho$. In other words, $(g(u), g'(u)u') \in \Binf{\alpha}\times\Binf{\rho}$.

  Let us now verify the identity for the remainder term $g(u)^\sharp$. By adding and subtracting $\Pi_{g'(u)}(u)$ and using the identity $u = \Pi_{u'}(Z)+u^\sharp$, we see the identity \eqref{eq:composition_remainder} holds. For the bound in \eqref{eq:composition_remainder_bound}, we consider each of the three terms on its right hand side.
  Since $(\alpha+\beta)/2< \Theta$ and $g \in \mathcal C^2_\R$, we see by Lemma~\ref{lem:paralinearization} that
  \begin{align}
    \bigl\|g(u)-\Pi_{g'(u)}(u)\bigr\|_{\Binf{\alpha+\beta}} &\lesssim \inorm{g(u)}_{L^\infty_M} + \inorm{g''(u)}_{L^\infty_M}\inorm{u}_{\Binf{(\alpha+\beta)/2}}^2.
  \end{align}
  Since $u^\sharp \in \Binf{\alpha+\beta}$ with $\alpha+\beta <d_w$, we see by Proposition~\ref{prop:pe_para} that
  \begin{align}
    \inorm{\Pi_{g'(u)}(u^\sharp)}_{\Binf{\alpha+\beta}}
    \lesssim \inorm{g'(u)}_{L^\infty_M}\inorm{u^\sharp}_{\Binf{\alpha+\beta}}.
  \end{align}
  For the third term, note that \eqref{eq:cc_window} implies $\beta < \Theta$. Hence, by Lemma~\ref{lem:associator} and the assumption on the parameters~\eqref{eq:cc_window}, it holds that
  \begin{align}
    \bigl\|\Pi_{g'(u)}\pr{\Pi_{u'}(Z)}-\Pi_{g'(u)u'}(Z)\bigr\|_{\Binf{\alpha+\beta}}\lesssim \inorm{g'(u)}_{L^\infty_M}\inorm{u'}_{\Binf\beta}\inorm{Z}_{\Binf\alpha}.
  \end{align}
  Insert these three estimates into \eqref{eq:composition_remainder} to see \eqref{eq:composition_remainder_bound} holds. Hence, $(g(u),g'(u)u') \in \mathcal C_{\alpha}^{\beta, \rho}(Z)$.

  It remains to prove part~\ref{prop:controlled_composition_ii}. Let $(u',u^\sharp,Z)$ and $(\bar u',\bar u^\sharp,\bar Z)$ be as in the statement, whose norms are bounded by $K>0$. By \cite[Lemma~4.9]{chen2026wick} there is a constant $c_0$, independent of $K$, such that
  $\inorm{u}_{L^\infty_M}+\inorm{\bar u}_{L^\infty_M}\le c_0K$. We take
  $
   I:=\bigl[-c_0K,\,c_0K\bigr].
  $
  Thus Lemmas~\ref{lem:paralinearization} and~\ref{lem:besov_composition} apply with $c_0K$ in place of $K$.
  By the mean value theorem,
  \begin{equation}\label{eq:cc-lip-slope}
   \begin{gathered}
   \inorm{g'(u)-g'(\bar u)}_{L^\infty_M}
   \le\sup_I\abs{g''}\,\inorm{u-\bar u}_{L^\infty_M}
    \lesssim\inorm{g}_{\mathcal C^2_I}\,\inorm{u-\bar u}_{\Binf\alpha},\\
   \inorm{g'(u)}_{L^\infty_M}+\inorm{g'(\bar u)}_{L^\infty_M}
   \le2\inorm{g}_{\mathcal C^1_I}.
   \end{gathered}
  \end{equation}
  We first consider the derivative term. Since $0<\rho<2\Theta$, we see by Lemma~\ref{lem:besov_product} with index $\rho$ and \cite[Lemma~4.9]{chen2026wick} that
  \begin{align}
    \inorm{g'(u)u' - g'(\bar u) \bar u'}_{\Binf\rho}
    &\le
     \inorm{\pr{g'(u) - g'(\bar u)}u'}_{\Binf\rho} + \inorm{g'(\bar u)(u' - \bar u')}_{\Binf\rho}\\
    &\lesssim K\inorm{g'(u) - g'(\bar u)}_{\Binf{\rho}}+\inorm{g'(\bar u)}_{\Binf{\rho}}\inorm{u' - \bar u'}_{\Binf\rho}.\label{ineq:cc derivative split}
  \end{align}
  Apply Lemma~\ref{lem:besov_composition} with $F=g'$ to see that
  \begin{align}
   \inorm{g'(\bar u)}_{\Binf\rho}
   \lesssim\inorm{g}_{\mathcal C^3_I}\bigl(1+\inorm{\bar u}_{\Binf\rho}+\inorm{\bar u}_{\Binf{\rho/2}}^2\bigr)
   \lesssim\inorm{g}_{\mathcal C^3_I}\,(1+K)^2.\label{ineq:g prime difference bounds}
  \end{align}
  For the difference we use Lemma~\ref{lem:besov_composition} part~\ref{lem:besov_composition_b} if $\rho<\Theta$, and part~\ref{lem:besov_composition_a} if $\Theta\le\rho<2\Theta$, where the second case requires $g'\in\mathcal C^3_\R$. In both cases
  \begin{align}
   \inorm{g'(u)-g'(\bar u)}_{\Binf\rho}
   \lesssim\inorm{g}_{\mathcal C^k_I}\,(1+K)^2\inorm{u-\bar u}_{\Binf\alpha}.
  \end{align}
  Insert these two bounds into \eqref{ineq:cc derivative split} to see
  \begin{align}
   \inorm{g'(u)u' - g'(\bar u) \bar u'}_{\Binf\rho}
   \lesssim\inorm{g}_{\mathcal C^k_I}\,(1+K)^3\bigl(\inorm{u-\bar u}_{\Binf\alpha}+\inorm{u'-\bar u'}_{\Binf\rho}\bigr),
  \end{align}
  which is \eqref{eq:composition_derivative_lipschitz}; only the bounds on $u,\bar u$ in $\Binf\alpha$ and on $u',\bar u'$ in $\Binf\rho$ were used.

  Next we deal with the three terms in the remainder \eqref{eq:composition_remainder}, and hence $g(u)^\sharp-g(\bar u)^\sharp$ is the sum of their differences. For the first difference, note that $s:=(\alpha+\beta)/2<\Theta$. Since $g \in \mathcal C^3_\R$, we see from Lemma \ref{lem:paralinearization} that
  \begin{align}
    &\inorm{\bigl[g(u)-\Pi_{g'(u)}(u)\bigr]
         -\bigl[g(\bar u)-\Pi_{g'(\bar u)}(\bar u)\bigr]}_{\Binf{\alpha+\beta}}\\
    &\quad{}\lesssim \inorm{g}_{\mathcal C_I^3}\bigl[\inorm{u-\bar u}_{L^\infty_M}
       +\bigl(\inorm{u}_{\Binf s}+\inorm{\bar u}_{\Binf s}\bigr)\inorm{u-\bar u}_{\Binf s}
       +\bigl(\inorm{u}_{\Binf s}+\inorm{\bar u}_{\Binf s}\bigr)^2\inorm{u-\bar u}_{L^\infty_M}\bigr]\\
    &\quad{}\lesssim \inorm{g}_{\mathcal C_I^3}\,(1+K)^2\inorm{u-\bar u}_{\Binf\alpha}.
  \end{align}
  For the second term, use the bi-linearity of the paraproduct to see
  \begin{align}
    \inorm{\Pi_{g'(u)}(u^\sharp)-\Pi_{g'(\bar u)}(\bar u^\sharp)}_{\Binf{\alpha+\beta}}
   &\le
    \inorm{\Pi_{g'(u)-g'(\bar u)}(u^\sharp)}_{\Binf{\alpha+\beta}}
    +\inorm{\Pi_{g'(\bar u)}(u^\sharp-\bar u^\sharp)}_{\Binf{\alpha+\beta}}\\
    &{\overset{\mathrm{Prop~\ref{prop:pe_para}}}{\lesssim}}
    \inorm{g'(u)-g'(\bar u)}_{L^\infty_M}\inorm{u^\sharp}_{\Binf{\alpha+\beta}}
    +\inorm{g'(\bar u)}_{L^\infty_M}\inorm{u^\sharp-\bar u^\sharp}_{\Binf{\alpha+\beta}}\\
    &{\overset{\eqref{eq:cc-lip-slope}}{\lesssim}}
    \inorm{g}_{\mathcal C^2_I}\,\bigl(\|u^\sharp\|_{\Binf{\alpha+\beta}}\inorm{u-\bar u}_{\Binf\alpha}
    +\|u^\sharp-\bar u^\sharp\|_{\Binf{\alpha+\beta}}\bigr),
  \end{align}
  where we also used the fact that $\alpha+\beta<d_w$ in the second line.

  For the last term in \eqref{eq:composition_remainder}, for notational convenience, let us denote $A(a,b,Y):= \Pi_a(\Pi_b(Y)) - \Pi_{ab}(Y)$ which is trilinear in $(a,b,Y)$. Therefore,
  \begin{align}
    &\inorm{A(g'(u),u',Z)-A(g'(\bar u),\bar u',\bar Z)}_{\Binf{\alpha+\beta}}\\
    &\quad\le
    \inorm{A\bigl(g'(u)-g'(\bar u),u',Z\bigr)}_{\Binf{\alpha+\beta}}
     +\inorm{A\bigl(g'(\bar u),u'-\bar u',Z\bigr)}_{\Binf{\alpha+\beta}}
     +\inorm{A\bigl(g'(\bar u),\bar u',Z-\bar Z\bigr)}_{\Binf{\alpha+\beta}}\\
     &\quad{\overset{\mathrm{Lem~\ref{lem:associator}}}{\lesssim}}
     \inorm{g'(u)-g'(\bar u)}_{L^\infty_M}\inorm{u'}_{\Binf\beta}\inorm{Z}_{\Binf\alpha}
     +\inorm{g'(\bar u)}_{L^\infty_M}\inorm{u'-\bar u'}_{\Binf\beta}\inorm{Z}_{\Binf\alpha}\\
     &\qquad\qquad \qquad+\inorm{g'(\bar u)}_{L^\infty_M}\inorm{\bar u'}_{\Binf\beta}\inorm{Z-\bar Z}_{\Binf\alpha}\\
     &\quad{\overset{\eqref{eq:cc-lip-slope}}{\lesssim}}
     \inorm{g}_{\mathcal C^2_I}\,(1+K)^2\bigl(\|{u-\bar u}\|_{\Binf\alpha}
     +\|{u'-\bar u'}\|_{\Binf\rho}+\|{Z-\bar Z}\|_{\Binf\alpha}\bigr).
  \end{align}
  The three bounds for the remainder add up to~\eqref{eq:composition_lipschitz}.

  Finally we show that the map is locally Lipschitz. Suppose $(u',u^\sharp,Z)$ and $(\bar u',\bar u^\sharp,\bar Z)$ have norms at most $R$ in $\Binf\rho\times\Binf{\alpha+\beta}\times\Binf\alpha$. Since $u=\Pi_{u'}(Z)+u^\sharp$ and $\bar u=\Pi_{\bar u'}(\bar Z)+\bar u^\sharp$, Proposition~\ref{prop:pe_para} gives
  \begin{align*}
   \inorm{u}_{\Binf\alpha}+\inorm{\bar u}_{\Binf\alpha}&\lesssim R+R^2,\\
   \inorm{u-\bar u}_{\Binf\alpha}&\lesssim(1+R)\bigl(\inorm{u'-\bar u'}_{\Binf\rho}+\inorm{u^\sharp-\bar u^\sharp}_{\Binf{\alpha+\beta}}+\inorm{Z-\bar Z}_{\Binf\alpha}\bigr).
  \end{align*}
  Inserting these two bounds into~\eqref{eq:composition_derivative_lipschitz} and~\eqref{eq:composition_lipschitz}, with $K$ a constant multiple of $R+R^2$, we see that the map is locally Lipschitz on $\Binf\rho\times\Binf{\alpha+\beta}\times\Binf\alpha$, which completes the proof.
\end{proof}

\section{Solution theorem for (g)PAM} \label{sec:stationary_pam}

Let $\xi$ be the spatial white noise on $(M,\mu)$.  In this section, we use the para-controlled calculus developed in Sections~\ref{sec:products}--\ref{sec:paracontrolled_calculus} to solve the (g)PAM model on $(M,d,\mu)$, formally written as
\begin{equation}\label{eq:gpam_formal}
 \partial_tu=-Lu+g(u)\diamond\xi,\qquad u(0)=u_0,
\end{equation}
where $g:\R\to\R$ is a given coefficient, with $g(z)=z$ for the linear PAM, and $\diamond$ denotes the renormalised product introduced in Section~\ref{subsec:renormalised_product} below; the renormalisation is forced by the fact that, in the regime of~\eqref{eq:pam_threshold}, the pointwise product $u\,\xi$ is analytically ill defined.  By Proposition~\ref{prop:noise_regularity}, the spatial white noise $\xi$ on a space with Hausdorff dimension $d_h$ and walk dimension $d_w$ has heat-Besov regularity $-d_h/2-\kappa$ for every $\kappa>0$.  Hence, we fix, once and for all, a small parameter $\kappa>0$ and set
\begin{equation}\label{eq:alpha_def}
  \alpha:=d_w-\frac{d_h}{2}-\kappa,
\end{equation}
so that $\xi\in\Binf{\alpha-d_w}$ and the reference field $X=(1+L)^{-1}\xi$ lies in $\Binf{\alpha}$.  The exponent $\alpha$ measures the regularity of $X$, and is the analogue of the exponent $1-\kappa$ in the two-dimensional Euclidean theory. Since $d_w-2\alpha=d_h-d_w+2\kappa$, the conditions $d_s<\frac83$ and $d_h-d_w<\Theta$ in \eqref{eq:pam_threshold} are equivalent to $d_w - 2\alpha < \min\{\alpha,\Theta\}$ for all sufficiently small $\kappa>0$. We take $\kappa$ this small and fix $\beta$ with
\begin{align}\label{eq:pam_window}
  d_w - 2\alpha < \beta < \min\{\alpha,\Theta\};
\end{align}
it is the regularity gained by the remainder of the solution. In addition, we assume $d_s\ge2$, that is, $d_w\le d_h$, which places the equation in the singular case: it gives $\alpha<d_w/2$, so that the regularities $\alpha$ and $\alpha-d_w$ of $u$ and $\xi$ do not add up to a positive number.

The section is organised as follows. In Section~\ref{subsec:noise_reference} we construct the enhanced noise $\Xi=(\xi,X\diamond\xi)$. In Section~\ref{subsec:renormalised_product} we define the renormalised product and write the equation as a fixed point problem. Section~\ref{subsec:pam_ansatz} contains the estimates for the solution map. In Section~\ref{subsec:pam_fixed_point} we prove local well-posedness and continuity with respect to the input data (Theorem~\ref{thm:pam_main}, Proposition~\ref{prop:pam_data_dependence} and Corollary~\ref{thm:gpam_approximation}), and in Section~\ref{subsec:pam_global} that the linear equation is globally well-posed (Theorem~\ref{thm:pam_global}).

\subsection{The enhanced noise}\label{subsec:noise_reference}

The spatial white noise $\xi$ on $(M,\mu)$ is the centred Gaussian field indexed by $L^2_M$ with covariance
\begin{equation}\label{eq:white_noise_cov}
  \E\bigl[\xi(f)\,\xi(g)\bigr]=\int_M f\,g\,\mathrm d\mu,
  \qquad f,g\in L^2_M .
\end{equation}
We will define $X:= (L+1)^{-1}\xi$.  We first record its regularity in the heat-Besov scale.
\begin{prop}[Noise regularity]\label{prop:noise_regularity}
      Let $\alpha$ be as in~\eqref{eq:alpha_def}. Then $(\xi,X)\in\Binf{\alpha - d_w}\times \Binf{\alpha}$ almost surely with
            $\E[\|\xi\|_{\Binf{\alpha - d_w}}^p] <\infty$ for all $p \ge 1$ and $\|X\|_{\Binf{\alpha}} \lesssim \|\xi\|_{\Binf{\alpha - d_w}}$ almost surely.
\end{prop}
\begin{proof}
      It suffices to prove the estimates, since membership in the stated Besov spaces follows by taking a smaller $\kappa>0$ in~\eqref{eq:alpha_def} and applying Lemma~\ref{lem:besov-completion}.

      Fix an integer $N\ge1$. By \eqref{eq:white_noise_cov} and Lemma~\ref{lem:pcs-direct-blocks}, it holds uniformly in $t \in (0,1]$ and $x\in M$ that
      \begin{align*}
            \E\bigl[ \bigl(Q^{(N)}_t\xi(x)\bigr)^2\bigr] = \int_M Q^{(N)}_t(x,y)^2\,\mu(\mathrm dy) \lesssim t^{-d_h/d_w}.
      \end{align*}
      Similarly, $\E[P_1 \xi(x)^2]\lesssim 1$. By Gaussian hypercontractivity, for all $p\ge 2$ we have
            $\E[ |Q^{(N)}_t\xi(x)|^p] \lesssim t^{-pd_h/(2d_w)}$ and $\E[ |{P_1\xi(x)}|^p] \lesssim 1.$
      Therefore, for any $\varepsilon>0$,
      \begin{align*}
            \E\bigl[\inorm{\xi}_{\Besov{-d_h/2-\varepsilon}{p}{p}}^p\bigr]
            &\lesssim \E\bigl[\bigl\|P_1\xi\bigr\|_{L^p_M}^p\bigr] + \int_0^1 t^{p\frac{d_h/2+\varepsilon}{d_w}}\int_M \E\bigl[|Q^{(N)}_t\xi(x)|^p\bigr]\,\mu(\mathrm dx) \frac{\mathrm{d}t}{t} \\
            &\lesssim 1 +\int_0^1 t^{p\varepsilon/d_w}\frac{\mathrm{d}t}{t},
      \end{align*}
      which is finite. Taking $\varepsilon=\kappa/2$ and $p\ge2$ with $d_h/p<\kappa/2$, we obtain from \cite[Proposition~3.11]{chen2026wick}
      \begin{align*}
            \E\bigl[\bigl\|\xi\bigr\|_{\Binf{\alpha - d_w}}^p\bigr] \lesssim \E\bigl[\bigl\|\xi\bigr\|_{\Binf{-d_h/2-\varepsilon-d_h/p}}^p\bigr] \lesssim \E\bigl[\bigl\|\xi\bigr\|_{\Besov{-d_h/2-\varepsilon}{p}{p}}^p\bigr] < \infty.
      \end{align*}
      The last assertion is given  by Lemma~\ref{lem:pcs-schauder}.
\end{proof}

Since $2\alpha-d_w=d_w-d_h-2\kappa<0$, the resonant product $\Pi(X,\xi)$ requires renormalisation. For $\varepsilon\in(0,1]$ we write $\xi_\varepsilon:=P_\varepsilon\xi$ and $X_\varepsilon:=(1+L)^{-1}\xi_\varepsilon$. Following~\cite[Lemma~5.8]{GIP15}, \cite[Theorem~5.5]{bailleul2016heat}, and~\cite[Lemma~5.11]{chen2026wick}, we define the renormalizing function and product to be
\begin{equation}\label{eq:counterterm}
 C_\varepsilon(x)
 :=\E\bigl[\Pi(X_\varepsilon,\xi_\varepsilon)(x)\bigr],
 \qquad
 \xi_\varepsilon^{(2)}
 :=\Pi(X_\varepsilon,\xi_\varepsilon)-C_\varepsilon.
\end{equation}
Observe that for each $\varepsilon >0$, $C_\varepsilon$ and $\xi_\varepsilon^{(2)}$ are continuous on $M$. The following proposition constructs the enhanced noise as the limit of these regularised objects.
\begin{prop}[Enhanced noise]\label{prop:enhanced_noise}
Suppose $d_h<2d_w$. For every  $\sigma<\min\{d_w-d_h,\Theta-d_h/2\}$,
\begin{equation}\label{eq:pam_enhancement_convergence}
      (\xi_\varepsilon,\xi_\varepsilon^{(2)}) \longrightarrow (\xi,X\diamond\xi)
      \quad\text{in }L^q\bigl(\Omega;\Binf{\alpha-d_w}\times\Binf\sigma\bigr),\quad\text{as }\varepsilon\to0 \text{ for every }q\ge1.
\end{equation}
\end{prop}
\noindent To obtain the regularity index of $\xi^{(2)}_\varepsilon$, we consider for some integer $N \ge 1$ and $x \in M$
\begin{align*}
      Q^{(N)}_\ell \xi^{(2)}_\varepsilon (x)
      =
      \int_0^\infty
            e^{-t}
            \big(
                  Q^{(N)}_\ell\Pi(P_t\xi_\varepsilon,\xi_\varepsilon)(x) - \E[Q^{(N)}_\ell\Pi(P_t\xi_\varepsilon,\xi_\varepsilon)(x)]
            \big)\,\mathrm dt.
\end{align*}
Since $Q^{(N)}_\ell\Pi(P_t\cdot, \cdot)(x)$ is bilinear, it would be convenient for Gaussian calculations if it had an integral kernel $\mathcal K^{(N)}_{\ell,t,x}(y,z)$ such that for all $f,g \in \mathcal S$,
\begin{align}\label{eq:pam_bilinear_kernel}
     Q^{(N)}_\ell\Pi(P_tf,g)(x)
 = \int_{M^2}  \mathcal K^{(N)}_{\ell,t,x}(y,z)\,f(y)\,g(z)\,\mu(\mathrm dy)\,\mu(\mathrm dz).
\end{align}
The following lemma gives the bounds we need for such kernels. Its proof is given in Section~\ref{subsec:proof_pam_chaos_kernel}.
\begin{lemma}[Bilinear kernel bound]\label{lem:pam_chaos_kernel}
      Let $N \ge 0$ be an integer.  For each $t,\ell>0$ and $x\in M$, there exists an integral kernel $\mathcal K^{(N)}_{\ell,t,x}\in L^2(M^2)$ such that \eqref{eq:pam_bilinear_kernel} holds. Furthermore, it holds uniformly in $x\in M$, $t>0$ and $0<\ell\le1$, with $\ell=1$ when $N=0$, that
      \begin{equation}\label{eq:pam_chaos_kernel}
            \bigl\|\mathcal K^{(N)}_{\ell,t,x}\bigr\|_{L^2(M^2)}
            \lesssim\begin{cases}
            (\ell t)^{-d_h/(2d_w)}\min\bigl\{1,\bigl(\ell/t\bigr)^{\Theta/d_w}\bigr\}, & 0<t\le1,\\
            \ell^{(\Theta-d_h/2)/d_w}, & t>1.
            \end{cases}
      \end{equation}
      If moreover $d_h<2d_w$, set $\rho_*:=\min\{d_w-d_h,\Theta-d_h/2\}$. Then $\mathcal A^{(N)}_{\ell,x}:=\int_0^\infty e^{-t}\mathcal K^{(N)}_{\ell,t,x}\,\mathrm dt$ belongs to $L^2(M^2)$ and satisfies, uniformly in $0<\ell\le1$ and $x\in M$, with $\ell=1$ when $N=0$,
      \begin{equation}\label{ineq:pam_A_bound}
            \bigl\|\mathcal A^{(N)}_{\ell,x}\bigr\|_{L^2(M^2)}
            \lesssim\ell^{\rho_*/d_w}(1+\abs{\log\ell}).
      \end{equation}
\end{lemma}
\begin{proof}[Proof of Proposition~\ref{prop:enhanced_noise}]
      Fix an integer $N\ge1$, and let $\mathcal A^{(N)}_{\ell,x}$ be as in Lemma~\ref{lem:pam_chaos_kernel}. We see by Proposition~\ref{prop:noise_regularity}, Lemma~\ref{lem:pcs-smoothing} and \cite[Proposition~3.7]{chen2026wick} that, for $\varepsilon >0$, $\xi_\varepsilon \in \mathcal S$ almost surely. In addition, symmetry and the semigroup property of the heat kernel imply for all $\varepsilon, \delta>0$ that
      \begin{align*}
            \E\bigl[\xi_\varepsilon(w)\xi_\delta(z)\bigr]
       \overset{\eqref{eq:white_noise_cov}}{=}p_{\varepsilon+\delta}(w,z),\qquad w,z\in M.
      \end{align*}
      On the other hand, Lemma~\ref{lem:pam_chaos_kernel} and Fubini's theorem give, for all $\ell\in(0,1]$, $\varepsilon>0$ and $x\in M$,
      \begin{align*}
            Q^{(N)}_\ell\Pi(X_\varepsilon,\xi_\varepsilon)(x)
            =\int_0^\infty e^{-t}Q^{(N)}_\ell\Pi(P_t\xi_\varepsilon,\xi_\varepsilon)(x)\,\mathrm dt
            \overset{\eqref{eq:pam_bilinear_kernel}}{=}\int_{M^2}\mathcal A^{(N)}_{\ell,x}(w,z)\,\xi_\varepsilon(w)\xi_\varepsilon(z)\,\mu(\mathrm dw)\mu(\mathrm dz).
      \end{align*}
      Inserting these two expressions into \eqref{eq:counterterm} gives
      \begin{align}\label{eq:pam_chaos_representation}
            Q^{(N)}_\ell \xi^{(2)}_\varepsilon(x)
            &=\iint_{M^2}\mathcal A^{(N)}_{\ell,x}(w,z)
            \bigl[\xi_\varepsilon(w)\xi_\varepsilon(z)-p_{2\varepsilon}(w,z)\bigr]
            \,\mu^{\otimes 2}(\mathrm dw,\mathrm dz).
      \end{align}
      By Wick's formula \cite[Lemma~10.3 and Remark~10.4]{Hai14}, if $Z_1,\dots, Z_4$ are jointly centered Gaussian, then
      $$
      \E[(Z_1Z_2-\E[Z_1Z_2])(Z_3Z_4-\E[Z_3Z_4])]=\E[Z_1Z_3]\E[Z_2Z_4]+\E[Z_1Z_4]\E[Z_2Z_3].
      $$
      Let us denote $\mathcal A^{(N,\ast)}_{\ell,x}(w,z):=\mathcal A^{(N)}_{\ell,x}(z,w)$. Applying this formula to the integrand in \eqref{eq:pam_chaos_representation} to see, it holds for all $\varepsilon >0$, $\ell \in (0,1]$ and $x,y \in M$ that
      \begin{equation}\label{eq:tensor_chaos_representation}
      \begin{aligned}
            &\E\bigl[Q^{(N)}_\ell\xi^{(2)}_\varepsilon(x)\,Q^{(N)}_\ell\xi^{(2)}_\delta(y)\bigr]\\
            &\quad=\int_{M^4}\mathcal A^{(N)}_{\ell,x}(w,z)\mathcal A^{(N)}_{\ell,y}(w',z')
            \bigl[p_{\varepsilon+\delta}(w,w')p_{\varepsilon+\delta}(z,z')
            +p_{\varepsilon+\delta}(w,z')p_{\varepsilon+\delta}(z,w')\bigr]\,\mathrm d\mu^{\otimes4}\\
            &\quad = \langle\mathcal A_{\ell,x}^{(N)}, (P_{\varepsilon+\delta}\otimes P_{\varepsilon+\delta}) \mathcal A_{\ell, y}^{(N)} \rangle_{L^2(M^2)}
            + \langle\mathcal A_{\ell,x}^{(N)}, (P_{\varepsilon+\delta}\otimes P_{\varepsilon+\delta}) \mathcal A_{\ell, y}^{(N,\ast)} \rangle_{L^2(M^2)}\\
            &\quad = \langle (P_\varepsilon \otimes P_\varepsilon) \mathcal A_{\ell, x}^{(N)}, (P_\delta\otimes P_\delta) (\mathcal A^{(N)}_{\ell, y}+\mathcal A^{(N,\ast)}_{\ell,  y})\rangle_{L^2(M^2)},
      \end{aligned}
      \end{equation}
      where we used the semigroup property of $P_t$ in the last step. On the other hand,  approximating $\mathcal A^{(N)}_{\ell,x}$ in $L^2(M^2)$ by elements of the linear span of $\{f\otimes g,\, f,g \in \mathcal C_M\}$ shows that \eqref{eq:pam_chaos_representation} lies in the second Gaussian chaos \cite[Section~10.1]{Hai14}. Hence, by the hypercontractivity~\cite[Lemma~10.5]{Hai14} and contractivity of $P_t\otimes P_t$ in $L^2(M^2)$, for every $2\le p<\infty$, it holds uniformly in $\varepsilon,\ell\in(0,1]$ and $x\in M$ that
  \begin{equation}\label{eq:pam_chaos_block_bound}
    \bigl\|Q^{(N)}_\ell\xi^{(2)}_\varepsilon(x)\bigr\|_{L^p_\Omega}
    \lesssim
    \bigl\|Q^{(N)}_\ell\xi^{(2)}_\varepsilon(x)\bigr\|_{L^2_\Omega}
    \le
    \sqrt2\bigl\|\mathcal A^{(N)}_{\ell,x}\bigr\|_{L^2(M^2)}
    \overset{\mathrm{Lem~\ref{lem:pam_chaos_kernel}}}{\lesssim}
    \ell^{\rho_*/d_w}(1+\abs{\log\ell}),
  \end{equation}
  where $\rho_*$ is as in Lemma~\ref{lem:pam_chaos_kernel}. Using the same calculation for $P_1\xi^{(2)}_\varepsilon=Q^{(0)}_1\xi^{(2)}_\varepsilon$, that is, with $N=0$ and $\ell=1$, we see by Fubini's theorem that, for all $\sigma < \rho_*$, it holds uniformly in $\varepsilon>0$ that
  \begin{align}\label{ineq:chaos_uniformly_boundedness}
      \E\bigl[\bigl\|\xi^{(2)}_\varepsilon\bigr\|_{\mathcal B^\sigma_{p,p}}^p\bigr]
      &\lesssim
      \E\bigl[\bigl\|P_1\xi_\varepsilon^{(2)}\bigr\|_{L^p_M}^p\bigr] + \int_0^1 \ell^{-p\frac{\sigma}{d_w}} \int_M \E\bigl[\bigl|Q^{(N)}_\ell \xi^{(2)}_\varepsilon(x)\bigr|^p\bigr]\mu(\mathrm dx) \frac{\mathrm d\ell}{\ell}\\
      &{\overset{\eqref{eq:pam_chaos_block_bound}}{\lesssim}} 1 + \int_0^1 \ell^{p(\rho_*-\sigma)/d_w}(1+\abs{\log\ell})^p\frac{\mathrm d\ell}{\ell}
      \lesssim 1,
  \end{align}
  where we also used the fact that $M$ is compact. Therefore, we may take $p \ge 2$ to be sufficiently large, and use the Besov embedding theorem~\cite[Proposition~3.11]{chen2026wick} to see, for each $p \ge 2$ and $\sigma< \rho_*$, it holds uniformly in $\varepsilon \in (0,1]$ that
  \[
    \E\bigl[\bigl\|\xi^{(2)}_\varepsilon\bigr\|_{\Binf{\sigma}}^p\bigr]
    \lesssim 1.
  \]
  This establishes the membership of $\xi^{(2)}_\varepsilon$ in $L^p(\Omega;\mathcal B^\sigma_{\infty})$ for $\sigma < \rho_*$.

  Next, for $\varepsilon,\delta>0$, $p\ge2$ and $\sigma<\rho_*$, we have
      \begin{align}\label{eq:chaos_cauchy_Besov_norm}
            \E\bigl[\bigl\|\xi_\varepsilon^{(2)} - \xi_\delta^{(2)}\bigr\|_{\mathcal{B}_{p,p}^\sigma}^{p}\bigr] \lesssim \E\bigl[\bigl\|P_1(\xi_\varepsilon^{(2)} - \xi_\delta^{(2)})\bigr\|_{L^{p}_M}^{p}\bigr] + \int_0^1 \ell^{-p\frac{\sigma}{d_w}}\E\bigl[\bigl\|Q^{(N)}_\ell(\xi_\varepsilon^{(2)} - \xi_\delta^{(2)})\bigr\|_{L^{p}_M}^{p}\bigr]\,\frac{\mathrm d\ell}{\ell}.
      \end{align}
      We will only deal with the second term on the right hand side as the first term can be done in a similar way. By the semigroup property and Minkowski's inequality, for each $\ell >0$, it holds uniformly in $\varepsilon,\delta\in(0,1]$ and $x\in M$ that
      \begin{align*}
        \bigl\|Q^{(N)}_{2\ell}(\xi^{(2)}_\varepsilon-\xi^{(2)}_\delta)(x)\bigr\|_{L^p(\Omega)}
        &\lesssim
         \int_M
            p_\ell (x,y)\bigl\|Q^{(N)}_\ell(\xi^{(2)}_\varepsilon-\xi^{(2)}_\delta)(y)\bigr\|_{L^p(\Omega)}\mu(\mathrm dy)\\
        &{\overset{\eqref{ineq:sgu}}{\lesssim}}\ell^{-\frac{d_h}{d_w}}
        \int_M
            \bigl\|Q^{(N)}_\ell(\xi^{(2)}_\varepsilon-\xi^{(2)}_\delta)(y)\bigr\|_{L^p(\Omega)}\mu(\mathrm dy)\\
            &{\overset{\eqref{eq:tensor_chaos_representation}}{\lesssim}}
            \ell^{-\frac{d_h}{d_w}}
             \int_M
                   \bigl\|(P_\varepsilon \otimes P_\varepsilon - P_\delta\otimes P_\delta)\mathcal A^{(N)}_{\ell, y}\bigr\|_{L^2(M^2)}
                  \mu(\mathrm dy),
      \end{align*}
      which converges to zero uniformly in $x \in M$ as $\varepsilon,\delta\downarrow0$ by the strong continuity of $P_t\otimes P_t$ on $L^2(M^2)$, the compactness of $M$, the dominated convergence theorem and Lemma \ref{lem:pam_chaos_kernel}. Therefore, by \eqref{ineq:chaos_uniformly_boundedness} and the dominated convergence theorem, we see for each $\sigma<\rho_*$ that
      \begin{align}
           \lim_{\varepsilon, \delta \downarrow 0} \int_0^1 \ell^{-p\frac{\sigma}{d_w}}\E\bigl[\bigl\|Q^{(N)}_\ell(\xi_\varepsilon^{(2)} - \xi_\delta^{(2)})\bigr\|_{L^{p}_M}^{p}\bigr]\,\frac{\mathrm d\ell}{\ell} = 0.
      \end{align}
      Insert this back into \eqref{eq:chaos_cauchy_Besov_norm} and use the Besov embedding \cite[Proposition~3.11]{chen2026wick} to conclude that $(\xi_\varepsilon^{(2)})_{\varepsilon>0}$ is Cauchy in $L^p(\Omega;\Binf{\sigma})$ for every $\sigma<\rho_*$ and $p \ge 2$. We denote the limit by $X\diamond\xi$. Finally, the convergence for $\xi_\varepsilon$ is given by \cite[Lemma 3.6]{chen2026wick}, Proposition~\ref{prop:noise_regularity} and the dominated convergence theorem. This completes the proof.
\end{proof}

\begin{remark}[Counterterm estimates]\label{prop:pam_counterterm}
If $d_w\le d_h<2d_w$, then one can show that the counterterm in~\eqref{eq:counterterm} satisfies, as $\varepsilon\downarrow0$,
\begin{equation}\label{eq:pam_counterterm_order}
 \bigl\|C_\varepsilon\bigr\|_{L^\infty_M}\asymp
 \begin{cases}
 \log(1/\varepsilon),&d_h=d_w,\\
 \varepsilon^{1-d_h/d_w},&d_w<d_h<2d_w.
 \end{cases}
\end{equation}
We will leave the proof to the interested reader, since it is not needed for the results of this paper.
\end{remark}

\subsection{Renormalised equation} \label{subsec:renormalised_product}

Recall $\mathcal C^\beta_\alpha(X)$ as in Definition \ref{def:para-controlled distribution} and suppose for now $u \in \mathcal C_\alpha^\beta(X)$ with $u,u' \in \Binf{\alpha}$ and $u^\sharp \in \Binf{\alpha+\beta}$ with
\begin{align}
      u = \Pi_{u'}(X) + u^\sharp.
\end{align}
In view of \eqref{eq:pcp bony} and \eqref{eq:pcp commutator split}, with $Z=X$ and $\zeta=\xi$, we replace $\Pi(X,\xi)$ by $X\diamond\xi$, where $\Xi=(\xi,X\diamond\xi)$ is the enhanced noise of Proposition~\ref{prop:enhanced_noise}.

\begin{definition}[Renormalised product]\label{def:diamond_product}
      For $v,v'\in\Binf{\alpha}$ and $w\in\Binf{\alpha+\beta}$, set
      \begin{equation}\label{eq:post_cancellation}
            \Phi^\sharp_\Xi(v,v',w)
            :=\Pi_\xi(v)+v'(X\diamond\xi)+\mathrm{com}(X,v',\xi) + \Pi(w,\xi)+\Delta_{-1}(v,\xi).
      \end{equation}
      For $(v,v') \in \mathcal C_\alpha^\beta(X)$ with $v = \Pi_{v'}(X) + v^\sharp$, define the renormalised product as $v \diamond \xi := \Pi_v(\xi) + {\Phi^\sharp_\Xi(v,v',v^\sharp)}.$
\end{definition}
\begin{remark}
      Here $\Phi^\sharp_\Xi$ collects all terms of the product except the least regular one, $\Pi_v(\xi)$, and it is linear in the triple $(v,v',w)$ and in $\xi,X$. Note that the $\diamond$ product is defined for the pair $(v,v')$, where we suppressed its dependence on $v'$.
\end{remark}

The regularity index $\sigma$ of $X\diamond\xi$ enters only through the term $v'(X\diamond\xi)$ in~\eqref{eq:post_cancellation}, and it is constrained from both sides. On the one hand, Proposition~\ref{prop:enhanced_noise} gives $X\diamond\xi\in\Binf\sigma$ for every $\sigma<\min\{d_w-d_h,\Theta-d_h/2\}$. On the other hand, since $\sigma<0<\alpha$, the term $v'(X\diamond\xi) \in \Binf{\sigma}$ when $\alpha+\sigma>0$ by Corollary~\ref{cor:besov_product}. For the remainder of the solution to lie in $\Binf{\alpha+\beta}$ after the Schauder estimate, which gains $d_w$, we therefore need $\sigma>\alpha+\beta-d_w$. Hence, from now on we fix $\sigma$ with
\begin{equation}\label{eq:pam_enhancement_window}
 \alpha+\beta-d_w<\sigma<\min\{d_w-d_h,\Theta-d_h/2 \}.
\end{equation}
This gives $\alpha+\sigma>2\alpha+\beta-d_w>0$, and such a $\sigma$ exists since the two upper bounds exceed $\alpha+\beta-d_w$ by $\alpha-\beta+2\kappa$ and $\Theta-\beta+\kappa$.

      In light of Proposition~\ref{prop:controlled_composition}, if $u \in \mathcal C_\alpha^\beta(X)$ and $\beta$ and $g$ are as in Theorem~\ref{thm:pam_main}, then $(g(u),g'(u)u')\in\mathcal C_\alpha^\beta(X)$ with the remainder $g(u)^\sharp$ of~\eqref{eq:composition_remainder}, and
\begin{align}\label{eq:gpam_product}
      g(u) \diamond \xi = \Pi_{g(u)}(\xi) + \Phi^\sharp_\Xi\bigl(g(u),g'(u)u',g(u)^\sharp\bigr).
\end{align}
For $g(z)=z$, we have $(g(u),g'(u)u')=(u,u')$ and $g(u)^\sharp=u^\sharp$. These identities do not require Proposition~\ref{prop:controlled_composition}.

Since $L$ is conservative and $M$ is compact, it is convenient to work with the massive operator $\mathcal L_1:=\partial_t+L+1$ and the massive integral $\mathcal I$ of~\eqref{eq:massive_duhamel} in Remark~\ref{rem:massive_duhamel}. Adding $u$ to both sides of~\eqref{eq:gpam_formal} gives $\mathcal L_1u = u+g(u) \diamond \xi,\, u(0) = u_0,$
whose mild formulation is given by
\begin{align}\label{eq:renormalized gPAM mild}
      u = e^{-t}P_t u_0 + \mathcal I u + \mathcal I\bigl(g(u)\diamond\xi\bigr).
\end{align}
 For paths $u$, $v$ and $w$ with values in $\Binf\alpha$, $\Binf\alpha$ and $\Binf{\alpha+\beta}$, we therefore define
\begin{equation}\label{eq:pam_Psi}
  \Psi(u,v,w):=\mathcal I\bigl[\Pi_u(\xi)+\Phi^\sharp_\Xi(u,v,w)\bigr],
\end{equation}
so that~\eqref{eq:renormalized gPAM mild} reads $u=e^{-t}P_tu_0+\mathcal Iu+\Psi\bigl(g(u),g'(u)u',g(u)^\sharp\bigr)$ by~\eqref{eq:gpam_product}.
To use Theorem~\ref{thm:pc-schauder}, let us note that for each $t \ge 0$,
      $(\mathcal I\xi)_t = \int_0^t e^{-(t-s)}P_{t-s}\xi\mathrm ds
      = X - e^{-t}P_t X.$
Hence, the path $\Psi^\sharp(u,v,w):=\Psi(u,v,w)-\Pi_u(X)$ is
\begin{equation}\label{eq:pam_Psi_sharp}
  \Psi^\sharp(u,v,w)_t=\bigl[\mathcal I\Pi_u(\xi)_t-\Pi_{u_t}(\mathcal I\xi)_t\bigr]+\mathcal I\bigl[\Phi^\sharp_\Xi(u,v,w)\bigr]_t-e^{-t}\Pi_{u_t}(P_tX),
\end{equation}
and our final working version of the renormalised equation is
\begin{align}\label{eq:gpam working}
      u = \Pi_{g(u)}(X) + e^{-t}P_tu_0+\mathcal Iu+\Psi^\sharp\bigl(g(u),g'(u)u',g(u)^\sharp\bigr).
\end{align}
For $t>0$, the last three terms on the right-hand side lie in $\Binf{\alpha+\beta}$ by Lemma~\ref{lem:pam_weighted_schauder}, Theorem~\ref{thm:pc-schauder} and Proposition~\ref{thm:product in para-controlled space} (see Section~\ref{subsec:pam_ansatz}), so this equation has the form of the ansatz above, with $u'=g(u)$.
Note that the right hand side is determined by the pair $(u,u')$ through $g(u), \, g'(u)u'$ and $g(u)^\sharp$. Hence, we define the \textbf{solution map} $\mathcal M^g_\Xi(u,u') = (v,v')$ via
\begin{equation}\label{eq:gpam_picard}
  \begin{aligned}
      v'&:=g(u),\qquad v:=\Pi_{g(u)}(X)+v^\sharp,\\
      v^\sharp &:={e^{-t}P_tu_0+\mathcal Iu+\Psi^\sharp\bigl(g(u),g'(u)u',g(u)^\sharp\bigr)}.
  \end{aligned}
\end{equation}
By the definition of $\Psi^\sharp$,
\begin{equation}\label{eq:gpam_reconstruction}
      v=e^{-t}P_tu_0+\mathcal Iu+\Psi\bigl(g(u),g'(u)u',g(u)^\sharp\bigr),
\end{equation}
which is the right side of the mild formulation~\eqref{eq:renormalized gPAM mild}. A fixed point of this map has $u'=g(u)$ and solves the working version of the equation displayed above.
\subsection{Analytic estimates of the remainder}\label{subsec:pam_ansatz}
  Throughout this section, we take $u_0 \in \Binf{\alpha}$, assume $d_w-2\alpha<\beta<\min\{\alpha,\Theta\}$ and fix
\begin{equation}\label{eq:pam_forcing_slack}
 0<\delta<\min\bigl\{\beta,\ \alpha-\beta,\ \Theta-\beta,
                   \ \sigma-(\alpha+\beta-d_w)\bigr\}.
\end{equation}
In particular, $0<\alpha+\beta+\delta<d_w$. In this subsection we bound the maps $\Psi$ and $\Psi^\sharp$ of~\eqref{eq:pam_Psi} and~\eqref{eq:pam_Psi_sharp}.
\begin{prop}\label{thm:product in para-controlled space}
  Suppose $d_w-2\alpha<\beta<\min\{\alpha,\Theta\}$. Let $\Xi = (\xi,X\diamond\xi) \in \Binf{\alpha - d_w}\times \Binf{\sigma}$ be the given enhanced noise, and let $\delta$ be as in~\eqref{eq:pam_forcing_slack}. Then it holds uniformly in $v,v' \in \Binf{\alpha}$ and $w \in \Binf{\alpha+\beta}$ that
  \begin{align}
    \norm{\Phi^\sharp_\Xi(v,v',w)}_{\Binf{\alpha+\beta+\delta - d_w}}&\lesssim
    \bigl(\norm{\xi}_{\Binf{\alpha - d_w}}+\norm{X}_{\Binf{\alpha} }\norm{\xi}_{\Binf{\alpha - d_w}} +\norm{X\diamond\xi}_{\Binf{\sigma}}\bigr) \\
    &\qquad \qquad \times
      \bigl(\norm{v}_{\Binf{\alpha}} + \norm{w}_{\Binf{\alpha+\beta}} +\norm{v'}_{\Binf{\alpha}}\bigr). \label{ineq:pcp independent remainder}
  \end{align}
  Moreover,  it holds uniformly in $v,v'\in\Binf\alpha$, $w\in\Binf{\alpha+\beta}$, $\bar\Xi=(\bar\xi,\bar X\diamond\bar\xi)\in\Binf{\alpha-d_w}\times\Binf\sigma$, where $\bar X:=(1+L)^{-1}\bar\xi$ that
  \begin{align}
    \norm{\Phi^\sharp_\Xi(v,v',w)-\Phi^\sharp_{\bar\Xi}(v,v',w)}_{\Binf{\alpha+\beta+\delta-d_w}}
    &\lesssim\bigl(1+\norm{\xi}_{\Binf{\alpha-d_w}}+\norm{\bar\xi}_{\Binf{\alpha-d_w}}\bigr)d_\diamond(\Xi,\bar\Xi)\\
    &\qquad \times \bigl(\norm{v}_{\Binf\alpha}+\norm{v'}_{\Binf\alpha}+\norm{w}_{\Binf{\alpha+\beta}}\bigr),\label{ineq:forcing_noise_difference}
  \end{align}
  where $d_\diamond(\Xi,\bar \Xi):=\|\xi-\bar\xi\|_{\Binf{\alpha-d_w}}+\|X\diamond\xi-\bar X\diamond\bar\xi\|_{\Binf\sigma}$. In particular, $v\diamond\xi\in\Binf{\alpha-d_w}$ for $(v,v')\in\mathcal C_\alpha^\beta(X)$.
\end{prop}
\begin{proof}
  Let us first show \eqref{ineq:pcp independent remainder}.
  Since $d_h\ge d_w$, we have $\alpha\in(0,d_w/2)$. Hence Proposition~\ref{prop:pe_para} gives
  \begin{align}
    \norm{\Pi_\xi(v)}_{\Binf{2\alpha - d_w}}&\lesssim \norm{\xi}_{\Binf{\alpha - d_w}}\norm{v}_{\Binf{\alpha}}.
  \end{align}
  On the other hand, since $\alpha - d_w<0$, $0<\alpha+\beta<2\alpha$ and $2\alpha+\beta - d_w >0$, by Proposition~\ref{prop:pe_re_weak},
  \begin{align}
    \norm{\Pi(w, \xi)}_{\Binf{\beta +\delta+\alpha - d_w}}\lesssim \norm{w}_{\Binf{\alpha+\beta}}\norm{\xi}_{\Binf{\alpha - d_w}},
  \end{align}
  where we used the fact that $0<\beta+\delta< (\alpha+\beta)\wedge\Theta$, by~\eqref{eq:pam_forcing_slack}. Now, since $\alpha +\beta - d_w < \sigma$, and $2\alpha +\beta - d_w>0$, we see $\alpha+\sigma >0$. Hence, by Corollary~\ref{cor:besov_product}, we have
  \begin{align}
    \norm{v' \pr{X\diamond \xi}}_{\Binf{\alpha+\beta+\delta - d_w}} &\lesssim \norm{v' \pr{X\diamond \xi}}_{\Binf{\sigma}}\lesssim \norm{v'}_{\Binf{\alpha}}\norm{X\diamond \xi}_{\Binf{\sigma}}.
  \end{align}
  By~\cite[Proposition 4.6]{chen2026wick}, we see
  $\inorm{\Delta_{-1}(v,\xi)}_{\Binf{\alpha+\beta +\delta - d_w}} \lesssim \inorm{v}_{\Binf{\alpha}}\inorm{\xi}_{\Binf{\alpha - d_w}}.$

  Lastly, since $2\alpha+\beta-d_w>0>2\alpha - d_w$ and  $\alpha+\beta>d_w-\alpha>d_w/2\ge1\ge\Theta$, we see by Theorem~\ref{thm:commutator estimates}, applied with $v'\in\Binf\alpha\subset\Binf\beta$, that
  \begin{align}
     \norm{\mathrm{com}(X,v',\xi)}_{\Binf{\alpha+\beta +\delta - d_w}} \le \norm{\mathrm{com}(X,v',\xi)}_{\Binf{\Theta\wedge(\alpha+\beta) + \alpha- d_w}}\lesssim \norm{X}_{\Binf{\alpha}} \norm{\xi}_{\Binf{\alpha - d_w}}\norm{v'}_{\Binf{\alpha}},
  \end{align}
  where we used the fact that $\beta+\delta<\Theta\wedge(\alpha+\beta)$ in the first inequality and $0< \beta < \Theta \wedge\alpha$ in the last inequality. Combining the above estimates gives \eqref{ineq:pcp independent remainder}.

  For~\eqref{ineq:forcing_noise_difference}, since each term of~\eqref{eq:post_cancellation} is linear in $\xi$,  $X$ and  $X\diamond\xi$, we have
  \begin{align*}
 &\Phi^\sharp_\Xi(v,v',w)-\Phi^\sharp_{\bar\Xi}(v,v',w)\\
 &\quad=\Pi_{\xi-\bar\xi}(v)+v'\bigl(X\diamond\xi-\bar X\diamond\bar\xi\bigr)+\mathrm{com}(X-\bar X,v',\xi)+\mathrm{com}(\bar X,v',\xi-\bar\xi)\\
 &\quad\qquad+\Pi(w,\xi-\bar\xi)+\Delta_{-1}(v,\xi-\bar\xi).
  \end{align*}
  Applying the same estimates and using the bounds $\|X-\bar X\|_{\Binf\alpha}\lesssim\|\xi-\bar\xi\|_{\Binf{\alpha-d_w}}$, $\|\bar X\|_{\Binf\alpha}\lesssim\|\bar\xi\|_{\Binf{\alpha-d_w}}$ from Lemma~\ref{lem:pcs-schauder}, we see that~\eqref{ineq:forcing_noise_difference} holds.

  Finally, let $(v,v')\in \mathcal C_\alpha^\beta(X)$ be as in Definition~\ref{def:diamond_product}. Since $v\in\Binf\alpha\subset L^\infty_M$, Proposition~\ref{prop:pe_para} gives $\Pi_v(\xi)\in\Binf{\alpha-d_w}$, and $\Phi^\sharp_\Xi(v,v',v^\sharp)\in\Binf{\alpha+\beta+\delta-d_w}\subset\Binf{\alpha-d_w}$ by~\eqref{ineq:pcp independent remainder}. Hence $v\diamond\xi\in\Binf{\alpha-d_w}$ by Definition~\ref{def:diamond_product}.
\end{proof}

  Note that since we assume $u_0 \in \mathcal B_\infty^\alpha$ and $X \in \mathcal B_\infty^\alpha$, and the remainder involves both $P_tu_0$ and $P_tX$, by Lemma~\ref{lem:pcs-smoothing}, their $\Binf{\alpha+\beta}$-norms need to be weighted by $t^{\beta/d_w}$. Hence, we bound $\Psi$ in $E_T^\alpha$, and $\Psi^\sharp$, which contains $e^{-t}\Pi_u(P_t X)$, in the weighted space $\mathcal V^{(\alpha,\beta)}_T$ of~\eqref{eq:pam_weighted_spaces}. In what follows, the estimates are uniform over $0<T\le1$.

\begin{prop}\label{prop:pam_analytic_estimates}
  Suppose $d_w-2\alpha<\beta<\min\{\alpha,\Theta\}$ and let $\delta$ be as in~\eqref{eq:pam_forcing_slack}. Let $T\in (0,1]$ and $(u,v,w) \in E^\alpha_T\times {\mathcal C_T\Binf{\alpha}}\times \mathcal{V}^{(\alpha,\beta)}_{T}$ and let $\Psi$ and $\Psi^\sharp$ be as in~\eqref{eq:pam_Psi} and~\eqref{eq:pam_Psi_sharp}.
  Then there exists $R_\Xi>0$ depending only on $\|\xi\|_{\Binf{\alpha-d_w}},\,\|X\diamond\xi\|_{\Binf\sigma}$ so that
  \begin{align}
    &\|{\Psi^\sharp(u,v,w)}\|_{\mathcal V^{(\alpha,\beta)}_T}+\|{\Psi(u,v,w)}\|_{E^\alpha_T}\\
    &\quad \le R_\Xi \bigl[\norm{u(0)}_{\Binf{\alpha}} + T^{\delta/d_w}\bigl(\norm{u - u(0)}_{E_T^{\alpha}} + \norm{v}_{\mathcal C_T\Binf{\alpha}} +\norm{w}_{\mathcal V^{(\alpha,\beta)}_T}\bigr)\bigr].\label{ineq:pam_solution_part}
  \end{align}
  Moreover, for every $\bar\Xi=(\bar\xi,\bar X\diamond\bar\xi)\in\Binf{\alpha-d_w}\times\Binf\sigma$ as in Proposition~\ref{thm:product in para-controlled space}, let $\bar\Psi$ and $\bar\Psi^\sharp$ be the maps above with $\bar \Xi$ in the place of $\Xi$. Then it holds uniformly in $T\in(0,1]$, $(u,v,w)$ and $\bar\Xi$ that
  \begin{align}
    &\norm{\Psi^\sharp(u,v,w)-\bar\Psi^\sharp(u,v,w)}_{\mathcal V^{(\alpha,\beta)}_T}+\norm{\Psi(u,v,w)-\bar\Psi(u,v,w)}_{E^\alpha_T}\notag\\
    &\quad\lesssim\bigl(1+\norm{\xi}_{\Binf{\alpha-d_w}}+\norm{\bar\xi}_{\Binf{\alpha-d_w}}\bigr)d_{\diamond}(\Xi,\bar\Xi)\bigl(\norm{u}_{E^\alpha_T}+\norm{v}_{\mathcal C_T\Binf{\alpha}}+\norm{w}_{\mathcal V^{(\alpha,\beta)}_T}\bigr).\label{ineq:pam_solution_part_noise}
  \end{align}
\end{prop}
\begin{proof}
  In this proof, we let $R_\Xi>0$ be some number depending only on $\Xi$ that can vary line by line. Since ${u(0)}$ does not depend on time, we see by \cite[Lemma~4.9]{chen2026wick} that
  \begin{align}\label{ineq:pam_constant_path}
    \norm{u}_{E^\alpha_T}\le \norm{u-u(0)}_{E^\alpha_T}+\norm{u(0)}_{\Binf{\alpha}}+\norm{u(0)}_{L^\infty_M}\lesssim \norm{u-u(0)}_{E^\alpha_T}+\norm{u(0)}_{\Binf{\alpha}}.
  \end{align}
  By Proposition~\ref{thm:product in para-controlled space} and Lemma~\ref{lem:pam_weighted_schauder}, we see it holds that
  \begin{align}
    \norm{\mathcal I\left[\Phi^\sharp_\Xi(u,v,w)\right]}_{E^\alpha_T\cap \mathcal V^{(\alpha,\beta)}_{T}} &{\overset{\mathrm{Lem~\ref{lem:pam_weighted_schauder}}}{\lesssim}} T^{\delta/d_w}\norm{\Phi^\sharp_\Xi(u,v,w)}_{\mathcal V^{(\alpha+\delta - d_w, \beta)}_T}\\
    &{\overset{\mathrm{Prop~\ref{thm:product in para-controlled space}}}{\le}}
    R_\Xi T^{\delta/d_w} \pr{\norm{u}_{E^\alpha_T} + \norm{v}_{\mathcal C_T\Binf{\alpha}} + \norm{w}_{\mathcal V^{(\alpha,\beta)}_T}}.\label{ineq:pam_remainder_nonlinear_term}
  \end{align}
  For the terms involving $\Pi_u$, since $0<\alpha<d_w$ and $0<\beta<\Theta$, we have
  \begin{equation}\label{eq:pam_picard_linear_terms}
    \begin{aligned}
      \norm{\mathcal I\Pi_u(\xi)}_{E^\alpha_T}
        &{\overset{\mathrm{Lem~\ref{lem:pcs-schauder}}}{\lesssim}}\norm{\Pi_u(\xi)}_{\mathcal C_T\Binf{\alpha-d_w}}
        {\overset{\mathrm{Prop~\ref{prop:pe_para}}}{\lesssim}}\norm{u}_{\mathcal C_TL^\infty_M}\norm{\xi}_{\Binf{\alpha-d_w}},\\
      \norm{\Pi_u(e^{-t}P_tX)}_{\mathcal V^{(\alpha,\beta)}_T}
        &{\overset{\mathrm{Prop~\ref{prop:pe_para}}}{\lesssim}}\sup_{0<t\le T}t^{\beta/d_w}\norm{u_t}_{L^\infty_M}\norm{P_tX}_{\Binf{\alpha+\beta}}
        {\overset{\mathrm{Lem~\ref{lem:pcs-smoothing}}}{\lesssim}}\norm{u}_{\mathcal C_TL^\infty_M}\norm{X}_{\Binf{\alpha}},\\
      \norm{\mathcal I\Pi_u(\xi)-\Pi_u(\mathcal I\xi)}_{\mathcal V^{(\alpha,\beta)}_T}
        &\le T^{\beta/d_w}\norm{\mathcal I\Pi_u(\xi)-\Pi_u(\mathcal I\xi)}_{\mathcal C_T\Binf{\alpha+\beta}}
        {\overset{\mathrm{Thm~\ref{thm:pc-schauder}}}{\lesssim}}T^{\beta/d_w}\norm{u}_{E^\beta_T}\norm{\xi}_{\Binf{\alpha-d_w}}.
    \end{aligned}
  \end{equation}
  Since $\inorm{u_t}_{L^\infty_M}\le\inorm{u(0)}_{L^\infty_M}+t^{\alpha/d_w}\inorm{u-u(0)}_{\mathcal C_T^{\alpha/d_w}L^\infty_M}$ for $t\in[0,T]$, we see by \cite[Lemma~4.9]{chen2026wick} that
  \begin{equation}\label{eq:gain_leading}
    \norm{u}_{\mathcal C_TL^\infty_M}\lesssim\norm{u(0)}_{\Binf\alpha}+T^{\alpha/d_w}\norm{u-u(0)}_{E^\alpha_T}.
  \end{equation}
  Since $0<\delta<\beta<\alpha$, $T\le1$ and $\inorm{u}_{E^\beta_T}\lesssim\inorm{u}_{E^\alpha_T}$, we see by inserting~\eqref{ineq:pam_constant_path} and~\eqref{eq:gain_leading} into~\eqref{ineq:pam_remainder_nonlinear_term} and~\eqref{eq:pam_picard_linear_terms} that~\eqref{ineq:pam_solution_part} holds.

  For~\eqref{ineq:pam_solution_part_noise}, since each term of $\Psi(u,v,w)$ and $\Psi^\sharp(u,v,w)$ is linear in $\xi$, $X$ and $\Phi^\sharp_\Xi(u,v,w)$, we have
  \begin{align*}
    \Psi(u,v,w)-\bar\Psi(u,v,w)&=\mathcal I\Pi_u(\xi-\bar\xi)+\mathcal I\bigl[\Phi^\sharp_\Xi(u,v,w)-\Phi^\sharp_{\bar\Xi}(u,v,w)\bigr],\\
    \Psi^\sharp(u,v,w)-\bar\Psi^\sharp(u,v,w)&=\bigl[\mathcal I\Pi_u(\xi-\bar\xi)-\Pi_u\bigl(\mathcal I(\xi-\bar\xi)\bigr)\bigr]+\mathcal I\bigl[\Phi^\sharp_\Xi(u,v,w)-\Phi^\sharp_{\bar\Xi}(u,v,w)\bigr]\\
    &\quad-\Pi_u\bigl(e^{-t}P_t(X-\bar X)\bigr).
  \end{align*}
  Apply \eqref{eq:pam_picard_linear_terms} with $\xi-\bar\xi$ and $X-\bar X$ in the place of $\xi$ and $X$, and Lemma~\ref{lem:pam_weighted_schauder} with \eqref{ineq:forcing_noise_difference} in the place of \eqref{ineq:pcp independent remainder}, and use the fact that $\inorm{X-\bar X}_{\Binf\alpha}\lesssim\inorm{\xi-\bar\xi}_{\Binf{\alpha-d_w}}$, $\inorm{u}_{\mathcal C_TL^\infty_M}+\inorm{u}_{E^\beta_T}\lesssim\inorm{u}_{E^\alpha_T}$ and $T\le1$ to see~\eqref{ineq:pam_solution_part_noise} holds.
\end{proof}

\subsection{Local well-posedness}
\label{subsec:pam_fixed_point}

  Throughout this subsection, $\Xi=(\xi,X\diamond\xi)$ is the enhanced noise of Proposition~\ref{prop:enhanced_noise}, $\mathcal M^g_\Xi$ is the solution map of~\eqref{eq:gpam_picard}, and $E_T^\alpha$ and $\mathcal V^{(\alpha,\beta)}_T$ are the spaces of Section~\ref{sec:pc_schauder}.

\begin{definition}\label{def:gpam_solution}
  Let $u_0\in\Binf\alpha$ and $T>0$. A \emph{controlled pair} of $X$ on $[0,T]$ is a pair $(u,u')$ in $E_T^\alpha\times E^\alpha_T$, with $u(0)=u_0$ and $u'(0)=g(u_0)$, so that
  \begin{equation}\label{eq:controlled_relation}
    u^\sharp:=u-\Pi_{u'}(X)\in\mathcal V^{(\alpha,\beta)}_T .
  \end{equation}
  Denote by $\mathcal C^{\alpha}_{\beta,[0,T]}(X)$ the collection of controlled pairs of $X$ on $[0,T].$
  A \emph{solution} of~\eqref{eq:gpam_formal} on $[0,T]$ is a function $u$ such that $(u,g(u))$ is a controlled pair on $[0,T]$ and a fixed point of $\mathcal M^g_\Xi$.
\end{definition}

  By~\eqref{eq:gpam_reconstruction} and~\eqref{eq:gpam_product}, a controlled pair $(u,g(u))$ is a fixed point of $\mathcal M^g_\Xi$ if and only if $u$ satisfies the mild formulation~\eqref{eq:renormalized gPAM mild}. For the coefficient $g$, Lemma~\ref{lem:besov_composition} and Proposition~\ref{prop:controlled_composition} give different restrictions, and we assume the following.
\begin{namedassumption}{(G)}\label{A:g}
One of the following holds:
\begin{enumerate}[leftmargin=4em]
  \tagitem{$\mathrm G_{\mathrm{lin}}$}{case:g_linear} $g(z)=z$ for all $z\in\R$;
  \tagitem{$\mathrm G_{\mathrm{nl}}$}{case:g_nonlinear} $\alpha+\beta<2\Theta$ and $g\in\mathcal C^3_\R$, with $g\in\mathcal C^4_\R$ in the case $\alpha\ge\Theta$.
\end{enumerate}
\end{namedassumption}
  \noindent In case~\ref{case:g_nonlinear} one has also $\alpha<2\Theta$, since $\beta>0$.

\begin{theorem}[Local well-posedness of (g)PAM] \label{thm:pam_main}
  Suppose $d_w - 2\alpha < \beta <\min\{\alpha, \Theta\}$ and Assumption~\ref{A:g} holds. Let $u_0\in\Binf\alpha$. There is a maximal existence time $T_*\in(0,\infty]$, depending only on $u_0,\, \Xi$ and $g$, such that, for every $T<T_*$, equation~\eqref{eq:gpam_formal} has a unique solution on $[0,T]$ in the sense of Definition~\ref{def:gpam_solution}.
\end{theorem}

The proof follows \cite[Section~5]{GIP15} and \cite[Section~5]{bailleul2016heat}: we show that $\mathcal M^g_\Xi$ is a contraction on a set of controlled pairs in $\mathcal C_{\beta,[0,T]}^\alpha(X)$ for sufficiently small $T$.

Let $(u,u')$ and $(\bar u,\bar u')$ be two controlled pairs of $X$  with remainders $u^\sharp$ and $\bar u^\sharp$ respectively. Define for $0<\lambda\le1$ the metric
\begin{equation}\label{eq:weak_metric}
  \rho_\lambda\bigl((u,u'),(\bar u,\bar u')\bigr)
  :=\norm{u-\bar u}_{E_T^\alpha}
   +\lambda\norm{u'-\bar u'}_{E_T^\alpha}
   +\norm{u^\sharp-\bar u^\sharp}_{\mathcal V^{(\alpha,\beta)}_T}.
\end{equation}
The derivative is the only component of the image without a small time factor, so it carries the weight $\lambda$, which is chosen before $T$. The set of controlled pairs on $[0,T]$ is complete for $\rho_\lambda$.

\begin{prop}[Contraction]
\label{prop:pam_shared_fixed_point}
Suppose $d_w - 2\alpha < \beta <\min\{\alpha, \Theta\}$ and Assumption~\ref{A:g} holds.
\begin{enumerate}
  \item In the linear case of~\ref{case:g_linear}, there exists $T_0>0$ depending only on $\Xi$, so that for every $T\le T_0$, the solution map $\mathcal M_\Xi$, that is, $\mathcal M^g_\Xi$ with $g(z)=z$, is a contraction on $\bigl(\mathcal C^\alpha_{\beta,[0,T]}(X), \rho_{1/4}\bigr)$. More precisely, for $\lambda =1/4$ and $(u,u'),\, (\bar u , \bar u') \in \mathcal C^\alpha_{\beta,[0,T]}(X)$,
        \begin{equation}\label{eq:pam_pair_contraction}
          \rho_\lambda\bigl(\mathcal M_\Xi(u,u'),\mathcal M_\Xi(\bar u,\bar u')\bigr)
          \le\tfrac12\,\rho_\lambda\bigl((u,u'),(\bar u,\bar u')\bigr).
        \end{equation}
  \item Otherwise, for $R>0$, $\lambda\in(0,1]$ and $T\in(0,1]$, let us denote
        \begin{equation}\label{eq:strong_ball}
          \mathsf{B}^\lambda_{R,[0,T]}:=\bigl\{(u,u')\in \mathcal C^\alpha_{\beta,[0,T]}(X):\,\norm{u}_{E_T^\alpha}+\lambda\inorm{u'}_{E_T^\alpha}+\inorm{u^\sharp}_{\mathcal V^{(\alpha,\beta)}_T}\le R\bigr\}.
        \end{equation}
        Then there exists $R_0>0$, depending only on $g$, $\inorm{u_0}_{\Binf{\alpha}}$ and $\Xi$, so that for every $R>R_0$, there are $\lambda,T_0 \in (0,1]$ such that for every $T\le T_0$, $\mathcal M^g_\Xi$ maps $\mathsf{B}^\lambda_{R,[0,T]}$ into itself and \eqref{eq:pam_pair_contraction} holds on it with $\mathcal M_\Xi$ replaced by $\mathcal M_\Xi^g$.
\end{enumerate}
\end{prop}
\begin{proof}
  Suppose $T\in(0,1]$, $(u,u'),(\bar u, \bar u') \in \mathcal C_{\beta,[0,T]}^\alpha(X)$ and denote $(v,v') := \mathcal M^g_\Xi(u,u')$ and $(\bar v,\bar v'):= \mathcal M_\Xi^g(\bar u,\bar u')$ with $v^\sharp,\, \bar v^\sharp$ as in~\eqref{eq:gpam_picard}. Denote $f:= g(u) - g(\bar u) = v' - \bar v'$, $f':= g'(u)u' - g'(\bar u)\bar u'$ and $f^\sharp := g(u)^\sharp - g(\bar u)^\sharp$. Then by~\eqref{eq:gpam_picard}-\eqref{eq:gpam_reconstruction} and the linearity of $\Psi$ and $\Psi^\sharp$, we see
  \begin{equation}\label{eq:image explicit gPAM}
    \begin{aligned}
      v-\bar v
      = \Psi\bigl(f,f',f^\sharp\bigr) + \mathcal I (u - \bar u),\quad\text{and}\quad
      v^\sharp-\bar v^\sharp
      = \Psi^\sharp\bigl(f,f',f^\sharp\bigr) + \mathcal I(u - \bar u),
    \end{aligned}
  \end{equation}
  where $\inorm{\mathcal I (u - \bar u)}_{\mathcal V^{(\alpha,\beta)}_T\cap E^\alpha_T}\lesssim T^{\delta/d_w}\inorm{u - \bar u }_{E_T^\alpha}$ by Lemma~\ref{lem:pam_weighted_schauder}. Note that $f(0) = g(u_0) - g(u_0) = 0$. Hence by \eqref{eq:image explicit gPAM} and Proposition~\ref{prop:pam_analytic_estimates}, there exists $R_\Xi >0$ depending only on $\Xi$, such that
  \begin{align}\label{ineq:local_solution_general}
    \|v^\sharp - \bar v^\sharp\|_{\mathcal V^{(\alpha,\beta)}_T} + \norm{v - \bar v}_{E^\alpha_T} \le  R_\Xi T^{\delta/d_w}\bigl(\norm{f}_{E_T^{\alpha}}\,\vee\,\norm{u-\bar u}_{E^\alpha_T} + \inorm{f'}_{\mathcal C_T\Binf{\alpha}} +\inorm{f^\sharp}_{\mathcal V^{(\alpha,\beta)}_T}\bigr).
  \end{align}
  Consider first case~\ref{case:g_linear}. Then $f = u - \bar u$, $f' = u' - \bar u'$, $f^\sharp = u^\sharp - \bar u^\sharp$ and $v' - \bar v' = u - \bar u$. We have
  \begin{align}
    &\rho_\lambda(\mathcal M_\Xi(u,u'), \mathcal M_\Xi(\bar u, \bar u'))\\
     &\quad\le R_\Xi T^{\delta/d_w}\bigl(\norm{u - \bar u }_{E_T^{\alpha}} + \norm{u' - \bar u'}_{\mathcal C_T\Binf{\alpha}} +\|u^\sharp - \bar u ^\sharp\|_{\mathcal V^{(\alpha,\beta)}_T}\bigr) + \lambda\norm{u - \bar{u}}_{E^\alpha_T}\\
    &\quad= \bigl(\lambda + R_\Xi T^{\delta/d_w}\bigr)\norm{u - \bar u }_{E_T^{\alpha}} + R_\Xi\lambda^{-1}T^{\delta/d_w}\,\lambda\norm{u' - \bar u'}_{\mathcal C_T\Binf{\alpha}} + R_\Xi T^{\delta/d_w}\|u^\sharp - \bar u ^\sharp\|_{\mathcal V^{(\alpha,\beta)}_T}\\
    &\quad\le \bigl(\lambda + R_\Xi\lambda^{-1}T^{\delta/d_w}\bigr)\rho_\lambda\bigl((u,u'),(\bar u,\bar u')\bigr),\label{ineq:linear contraction}
  \end{align}
  where we used the fact that $0<\lambda\le 1$ and $\inorm{u' - \bar u'}_{\mathcal C_T\Binf{\alpha}}\le \inorm{u' - \bar u'}_{E^\alpha_T}$ in the last inequality. Hence, we may take $\lambda = \frac14$ and select $T_0\in(0,1]$ so that $4R_\Xi T_0^{\delta/d_w}\le \frac14$ to see \eqref{eq:pam_pair_contraction} holds for all $T\le T_0$. Note that here $T_0>0$ depends only on $\Xi$. This proves the desired result for the linear case of \ref{case:g_linear}.

  For the rest of the proof, let  $R> \|\xi\|_{\Binf{\alpha - d_w}} + \|X\diamond \xi\|_{\Binf{\sigma}}$ and suppose $(u,u'),\,(\bar u,\bar u')\in {\mathsf{B}^\lambda_{R,[0,T]}}$. Throughout the proof, $C_R>0$ is a constant depending only on $R$ and $g$, whose value may change from line to line. We prove only \eqref{eq:pam_pair_contraction}. The proof that $\mathcal M_\Xi^g$ maps $\mathsf{B}^\lambda_{R,[0,T]}$ into itself for $R>R_0$ is similar. Here, in light of \eqref{ineq:local_solution_general}, it suffices to bound $f$, $f'$ and $f^\sharp$.

  \noindent\emph{Coefficient bound.} Since $0< \alpha<2\Theta$, Lemma~\ref{lem:besov_composition} gives, uniformly in $t\in[0,T]$,
  \begin{align*}
    \norm{g(u_t)}_{\Binf{\alpha}} \le C_R,\quad \text{and}\quad \norm{g(u_t) - g(\bar u_t)}_{\Binf \alpha} \le C_R \norm{u_t - \bar u_t}_{\Binf{\alpha}}.
  \end{align*}
  Similarly, replacing $\bar u_t$ with $u_{t'}$ or $u_t$ with $\bar u_{t'}$, we obtain
  \begin{align*}
    \norm{g(u)}_{\mathcal C_T \Binf{\alpha}}  \le C_R,\quad \text{and} \quad \norm{g(u) - g(\bar u)}_{\mathcal C_T \Binf{\alpha}} \le C_R \norm{u - \bar{u}}_{\mathcal C_T\Binf{\alpha}}.
  \end{align*}
  On the other hand, since $g$ is locally Lipschitz, we see $\|g(u)\|_{{\mathcal C^{\alpha/d_w}_TL^\infty_M}}\le C_R$.  For the difference, we apply the first order Taylor expansion as in the proof of Lemma~\ref{lem:besov_composition}\ref{lem:besov_composition_b}, with the times $t,t'$ in place of the points $x,y$. Since $g'$ and $g''$ are bounded on bounded sets, we see
  \begin{align*}
    &\norm{\bigl[g(u_t)-g(\bar u_t)\bigr]-\bigl[g(u_{t'})-g(\bar u_{t'})\bigr]}_{L^\infty_M}\\
    \quad&\le C_R\bigl(\norm{(u_t-\bar u_t)-(u_{t'}-\bar u_{t'})}_{L^\infty_M}+\norm{\bar u_t-\bar u_{t'}}_{L^\infty_M}\norm{u-\bar u}_{\mathcal C_TL^\infty_M}\bigr)\\
    &\quad\le C_R \abs{t - t'}^\frac{\alpha}{d_w} \norm{u - \bar u}_{\mathcal C^{\alpha/d_w}_TL^\infty_M}.
  \end{align*}
  Therefore, we see
  \begin{equation}\label{eq:pam_picard_forcing_bound}
    \norm{g(u)}_{E_T^\alpha}\le C_R,\qquad
    \norm{g(u)-g(\bar u)}_{E_T^\alpha}\le C_R\norm{u-\bar u}_{E_T^\alpha}.
  \end{equation}

  \noindent \emph{The non-linear parts. } Note that $\inorm{u'}_{E^\alpha_T}\vee\inorm{\bar u'}_{E^\alpha_T} \le R/\lambda$ and $\inorm{X}_{\Binf{\alpha}}\lesssim\inorm{\xi}_{\Binf{\alpha-d_w}}\le R$ by Lemma~\ref{lem:pcs-schauder}. By~\eqref{eq:composition_derivative_lipschitz} of Proposition~\ref{prop:controlled_composition} with $\rho=\alpha$, it holds uniformly in $t \in [0,T]$ that
  \begin{align}
    \norm{f'_t}_{\Binf{\alpha}}
    =\norm{g'(u_t)u'_t-g'(\bar u_t)\bar u'_t}_{\Binf{\alpha}}
    {\le} C_{R/\lambda}\pr{\norm{u_t - \bar u_t}_{\Binf{\alpha}} + \norm{u'_t - \bar u'_t}_{\Binf{\alpha}}}.\label{ineq:gpam_derivative_difference}
  \end{align}
  On the other hand, since $\beta< \alpha$ and $\beta+\alpha < 2\Theta$, we see by Proposition~\ref{prop:controlled_composition} that,  uniformly in $t \in (0,T]$
  \begin{align}
    \|f^\sharp_t\|_{\Binf{\alpha+\beta}}
    &\le C_{R/\lambda} \left[(1+\|u^\sharp_t\|_{\Binf{\alpha+\beta}})\pr{\norm{u_t - \bar u_t}_{\Binf{\alpha}} + \norm{u'_t - \bar u'_t}_{\Binf{\alpha}}}+ \|u_t ^\sharp - \bar u_t^\sharp\|_{\Binf{\alpha+\beta}}\right]\notag\\
    &\le C_{R/\lambda}\, t^{-\beta/d_w} \left[\norm{u - \bar u}_{E_T^{\alpha}} + \norm{u' - \bar u'}_{E_T^{\alpha}} + \|u^\sharp - \bar u^\sharp\|_{\mathcal V_T^{(\alpha,\beta)}}\right],\label{ineq:gpam_remainder_difference}
  \end{align}
  where we used the fact that $\|u^\sharp_t\|_{\Binf{\alpha+\beta}}\le Rt^{-\beta/d_w}$ and $t\le1$ in the last inequality. Taking the supremum over $t$ in \eqref{ineq:gpam_derivative_difference} and the weighted supremum in \eqref{ineq:gpam_remainder_difference}, we obtain
  \begin{align}\label{ineq:gpam_nonlinear_contraction}
    \norm{f'}_{\mathcal C_T\Binf{\alpha}} + \|f^\sharp\|_{\mathcal V^{(\alpha,\beta)}_T}
    \le C_{R/\lambda}
    \left[
      \norm{u - \bar u}_{E_T^{\alpha}} + \norm{u' - \bar u'}_{E_T^{\alpha}} + \|u^\sharp - \bar u^\sharp\|_{\mathcal V_T^{(\alpha,\beta)}}
      \right].
  \end{align}

  \noindent\emph{Contraction.}  Since $v' - \bar v' = f$, we insert~\eqref{eq:pam_picard_forcing_bound} and~\eqref{ineq:gpam_nonlinear_contraction} into \eqref{ineq:local_solution_general} and argue as in \eqref{ineq:linear contraction} to obtain
  \begin{align}\label{eq:pam_pair_lipschitz}
    &\rho_\lambda\bigl(\mathcal M_\Xi^g(u,u'),\mathcal M_\Xi^g(\bar u,\bar u')\bigr)\le\bigl(C_R\lambda+C_{R/\lambda}\lambda^{-1}T^{\delta/d_w}\bigr)\rho_\lambda\bigl((u,u'),(\bar u,\bar u')\bigr).
  \end{align}
   Hence, we may first choose $\lambda>0$ to be sufficiently small so that $C_R \lambda < \frac{1}{4}$ and select $T_0>0$ sufficiently small so that $C_{R/\lambda} \lambda^{-1} T_0^{\delta/d_w}< \frac{1}{4}$ to see \eqref{eq:pam_pair_contraction} holds on $\mathsf{B}^\lambda_{R,[0,T]}$ for all $T\le T_0$. This proves the statement for the non-linear case.
\end{proof}

\begin{proof}[Proof of Theorem~\ref{thm:pam_main}]
In the linear case~\ref{case:g_linear}, let $T_0$ be as in Proposition~\ref{prop:pam_shared_fixed_point}. By Banach's fixed point theorem, $\mathcal M_\Xi$ has a unique fixed point $(u,u')$ in $\mathcal C^\alpha_{\beta,[0,T]}(X)$ for every $T\le T_0$. Otherwise, let $R> R_0$ be sufficiently large that $\mathsf{B}^\lambda_{R,[0,T]}$ is not empty for all $\lambda,T\in(0,1]$, and let $\lambda$ and $T_0$ be as in Proposition~\ref{prop:pam_shared_fixed_point}. By Banach's fixed point theorem, $\mathcal M^g_\Xi$ has a unique fixed point $(u,u')$ in $\mathsf{B}^\lambda_{R,[0,T]}$ for every $T\le T_0$. In both cases, $u$ is a solution on $[0,T]$ since $u'=g(u)$ by~\eqref{eq:gpam_picard}. The uniqueness and the maximal time $T_*$, which is obtained by restarting the equation, are standard and we omit the details; see \cite[Section~5]{GIP15} and \cite[Theorem~5.1]{bailleul2016heat}.
\end{proof}

 Note that the results of Sections~\ref{subsec:renormalised_product}--\ref{subsec:pam_fixed_point} use only that $\xi\in\Binf{\alpha-d_w}$, $X=(1+L)^{-1}\xi$ and $X\diamond\xi\in\Binf\sigma$. Hence, they apply to all inputs $(\bar u_0,\bar\Xi)\in\Binf\alpha\times\Binf{\alpha-d_w}\times\Binf\sigma$, where $\bar\Xi=(\bar\xi,\bar X\diamond\bar\xi)$, $\bar X:=(1+L)^{-1}\bar\xi$, and $\bar X\diamond\bar\xi$ denotes an arbitrary element of $\Binf\sigma$. For two sets of inputs, let us denote
\begin{equation}\label{eq:pam_data_distance}
 d_{\rm in}\pr{(u_0,\Xi),(\bar u_0,\bar \Xi)}:=\norm{u_0-\bar u_0}_{\Binf\alpha}
   +\norm{\xi-\bar\xi}_{\Binf{\alpha-d_w}}
   +\norm{X\diamond\xi-\bar X\diamond\bar\xi}_{\Binf\sigma}.
\end{equation}
Here, we will show the solution is continuous with respect to input data.
\begin{prop}\label{prop:pam_data_dependence}
  Suppose $d_w -2\alpha <\beta<\min\{\alpha,\Theta\}$ and \ref{A:g} holds. Let $u$ be the solution to \eqref{eq:renormalized gPAM mild} with input data $(u_0,\Xi)$ and maximal time $T_*$, and let $0<T<T_*$. Then there exist $\varepsilon_0,C>0$ depending only on $T,g,\Xi$ and $\|u\|_{\mathcal C_T \Binf{\alpha}}$, such that for all $(\bar u_0, \bar \Xi)$ with $d_{\rm in}((u_0,\Xi),(\bar u_0,\bar \Xi))<\varepsilon_0$, there exists a solution $\bar u$ for $(\bar u_0, \bar \Xi)$ on $[0,T]$ and
  \begin{align*}
    \norm{u - \bar u }_{E^\alpha_T} + \| u^\sharp - \bar u^\sharp\|_{\mathcal V^{(\alpha,\beta)}_T} \le C d_{\rm in}\pr{(u_0,\Xi),(\bar u_0,\bar \Xi)},
  \end{align*}
  where $u^\sharp=u-\Pi_{g(u)}(X)$ and $\bar u^\sharp=\bar u-\Pi_{g(\bar u)}(\bar X)$.
\end{prop}
\begin{proof}
  Let $u,\bar u$ be the solutions with input data $(u_0, \Xi)$ and $(\bar u_0,\bar\Xi)$ respectively and suppose
  \begin{align*}
    \max\{\norm{u}_{E^\alpha_T},\norm{\bar u}_{E^\alpha_T},\|u^\sharp\|_{\mathcal V^{(\alpha,\beta)}_T},\|\bar u^\sharp\|_{\mathcal V^{(\alpha,\beta)}_T},\norm{\xi}_{\Binf{\alpha - d_w}},\norm{\bar \xi}_{\Binf{\alpha - d_w}}, \norm{X\diamond \xi}_{\Binf{\sigma}}, \norm{\bar X\diamond \bar \xi}_{\Binf{\sigma}}\} \le  R.
  \end{align*}
  We claim that there exist $T_0\in(0,1]$ and $C_R>0$, depending only on $g$ and $R$ so that for all $T\le T_0$,
  \begin{equation}\label{eq:pam_data_local}
    \norm{u-\bar u}_{E_T^\alpha}+\|u^\sharp-\bar u^\sharp\|_{\mathcal V^{(\alpha,\beta)}_T}\le C_R\,d_{\rm in},
  \end{equation}
  where $d_{\rm in}$ is the distance~\eqref{eq:pam_data_distance} of these two sets of data.

  Let us denote $f:=g(u)-g(\bar u)$, $f':=g'(u)g(u)-g'(\bar u)g(\bar u)$ and $f^\sharp:=g(u)^\sharp-g(\bar u)^\sharp$, where $g(u)^\sharp$ and $g(\bar u)^\sharp$ are the remainders~\eqref{eq:composition_remainder} relative to $X$ and $\bar X$ respectively. Let $\Psi,\Psi^\sharp$ and $\bar\Psi,\bar\Psi^\sharp$ be the maps \eqref{eq:pam_Psi} and~\eqref{eq:pam_Psi_sharp} for $\Xi$ and $\bar\Xi$ respectively. Since $u'=g(u)$ and $\bar u'=g(\bar u)$, we see by~\eqref{eq:gpam_reconstruction},~\eqref{eq:gpam_picard} and linearity that
  \begin{align}
    u-\bar u&=e^{-t}P_t(u_0-\bar u_0)+\mathcal I(u-\bar u)+\Psi\bigl(f,f',f^\sharp\bigr)+\bigl[\Psi-\bar\Psi\bigr]\bigl(g(\bar u),g'(\bar u)g(\bar u),g(\bar u)^\sharp\bigr),\label{eq:pam_data_identity}\\
    u^\sharp-\bar u^\sharp&=e^{-t}P_t(u_0-\bar u_0)+\mathcal I(u-\bar u)+\Psi^\sharp\bigl(f,f',f^\sharp\bigr)+\bigl[\Psi^\sharp-\bar\Psi^\sharp\bigr]\bigl(g(\bar u),g'(\bar u)g(\bar u),g(\bar u)^\sharp\bigr).\label{eq:pam_data_identity_sharp}
  \end{align}
  Note, by Lemma~\ref{lem:pam_weighted_schauder} and Proposition~\ref{prop:pam_analytic_estimates}, it holds that
  \begin{align}\label{eq:pam_data_terms}
    &\norm{u-\bar u}_{E_T^\alpha}+\|u^\sharp-\bar u^\sharp\|_{\mathcal V^{(\alpha,\beta)}_T}\notag\\
    &\quad\le C_R\bigl[\norm{u_0-\bar u_0}_{\Binf\alpha}+\norm{f(0)}_{\Binf\alpha}+T^{\delta/d_w}\bigl(\norm{u-\bar u}_{E^\alpha_T}+\norm{f}_{E^\alpha_T}+\norm{f'}_{\mathcal C_T\Binf{\alpha}}+\|f^\sharp\|_{\mathcal V^{(\alpha,\beta)}_T}\bigr)\bigr]\notag\\
    &\qquad+C_R\,d_{\rm in}\bigl(\norm{g(\bar u)}_{E^\alpha_T}+\norm{g'(\bar u)g(\bar u)}_{\mathcal C_T\Binf{\alpha}}+\|g(\bar u)^\sharp\|_{\mathcal V^{(\alpha,\beta)}_T}\bigr),
  \end{align}
  where we used \eqref{ineq:pam_solution_part} and the fact that $\inorm{f-f(0)}_{E^\alpha_T}\le2\inorm{f}_{E^\alpha_T}$ for $\Psi(f,f',f^\sharp)$ and $\Psi^\sharp(f,f',f^\sharp)$, and \eqref{ineq:pam_solution_part_noise} of Proposition \ref{prop:pam_analytic_estimates} for the $\Psi - \bar\Psi$ and $\Psi^\sharp - \bar \Psi^\sharp$ terms.

  Arguing as in~\eqref{eq:pam_picard_forcing_bound}, \eqref{ineq:gpam_derivative_difference} and~\eqref{ineq:gpam_remainder_difference} of the proof of Proposition~\ref{prop:pam_shared_fixed_point}, with $g(u)$ and $g(\bar u)$ in place of $u'$ and $\bar u'$, and using the bound $\inorm{X-\bar X}_{\Binf{\alpha}}\lesssim\inorm{\xi-\bar\xi}_{\Binf{\alpha-d_w}}$ in~\eqref{eq:composition_lipschitz} for the two reference fields, we obtain
  \begin{align}\label{eq:pam_data_nonlinear}
    \norm{f}_{E^\alpha_T}+\norm{f'}_{\mathcal C_T\Binf{\alpha}}+\|f^\sharp\|_{\mathcal V^{(\alpha,\beta)}_T}
    \le C_R\Bigl[\norm{u-\bar u}_{E_T^\alpha}+\|u^\sharp-\bar u^\sharp\|_{\mathcal V^{(\alpha,\beta)}_T}+d_{\rm in}\Bigr].
  \end{align}
  Similarly, we see by Lemma~\ref{lem:besov_composition}, Lemma~\ref{lem:besov_product} and~\eqref{eq:composition_remainder_bound} of Proposition~\ref{prop:controlled_composition} that
  \begin{align}\label{eq:pam_data_linear}
    \norm{f(0)}_{\Binf\alpha}\le C_R\norm{u_0-\bar u_0}_{\Binf\alpha},\qquad
    \norm{g(\bar u)}_{E^\alpha_T}+\norm{g'(\bar u)g(\bar u)}_{\mathcal C_T\Binf{\alpha}}+\|g(\bar u)^\sharp\|_{\mathcal V^{(\alpha,\beta)}_T}\le C_R.
  \end{align}
  Insert~\eqref{eq:pam_data_nonlinear} and~\eqref{eq:pam_data_linear} into~\eqref{eq:pam_data_terms} to see
  \begin{align*}
    \norm{u-\bar u}_{E_T^\alpha}+\|u^\sharp-\bar u^\sharp\|_{\mathcal V^{(\alpha,\beta)}_T}
    \le C_R\,d_{\rm in}+C_RT^{\delta/d_w}\Bigl[\norm{u-\bar u}_{E_T^\alpha}+\|u^\sharp-\bar u^\sharp\|_{\mathcal V^{(\alpha,\beta)}_T}+d_{\rm in}\Bigr].
  \end{align*}
  Hence, we may select $T_0\in(0,1]$ sufficiently small so that $C_RT_0^{\delta/d_w}\le\frac12$ to see~\eqref{eq:pam_data_local} holds for every $T\le T_0$. As in the proof of Proposition~\ref{prop:pam_shared_fixed_point}, in the linear case~\ref{case:g_linear} the conditions $\alpha<2\Theta$ and $\alpha+\beta<2\Theta$ are not needed, since then $g(u)=u$, $g'(u)g(u)=u$ and $g(u)^\sharp=u^\sharp$.

  Now let $T<T_*$. Since $X$ and $\xi$ are independent of time, the equation can be restarted at every time $s\in[0,T]$ with the initial value $u_s$, since $\inorm{u_s}_{\Binf\alpha}<\infty$. Hence, for $d_{\rm in}$ sufficiently small, the existence of $\bar u$ on $[0,T]$ and the estimate in the statement follow from Proposition~\ref{prop:pam_shared_fixed_point} and~\eqref{eq:pam_data_local} by iterating over finitely many overlapping time intervals of the same length. This is standard and we omit the details; see e.g.\ \cite[Corollary~7.12]{Hai14}.
\end{proof}

The solution of Theorem~\ref{thm:pam_main} can be obtained from the limit of the solutions of regularised equations with a counterterm. Let $\xi_\varepsilon=P_\varepsilon\xi$, $X_\varepsilon=(1+L)^{-1}\xi_\varepsilon$ and $C_\varepsilon$ and $\xi^{(2)}_\varepsilon=\Pi(X_\varepsilon,\xi_\varepsilon)-C_\varepsilon$ be as in~\eqref{eq:counterterm}. Set $\Xi_\varepsilon:=(\xi_\varepsilon,\xi^{(2)}_\varepsilon)$. For a solution $u_\varepsilon$ driven by $\Xi_\varepsilon$, formula~\eqref{eq:gpam_product} gives
\begin{align*}
 g(u_\varepsilon)\diamond\xi_\varepsilon=g(u_\varepsilon)\,\xi_\varepsilon-C_\varepsilon\,g'(u_\varepsilon)g(u_\varepsilon).
\end{align*}
Hence, the solution $u_\varepsilon$ with input data $(u_{0,\varepsilon},\Xi_\varepsilon)$, $u_{0,\varepsilon}\in\Binf\alpha$, is a mild solution of
\begin{equation}\label{eq:gpam_smooth}
 \partial_tu_\varepsilon=-Lu_\varepsilon+g(u_\varepsilon)\xi_\varepsilon
   -C_\varepsilon\,g'(u_\varepsilon)g(u_\varepsilon),
 \qquad u_\varepsilon(0)=u_{0,\varepsilon},
\end{equation}
which is unique up to some maximal time. Therefore, Proposition~\ref{prop:pam_data_dependence} gives the following.

\begin{corollary}[Regularised equations]\label{thm:gpam_approximation}
  Suppose $d_w - 2\alpha < \beta <\min\{\alpha, \Theta\}$ and Assumption~\ref{A:g} holds. Let $u$ be the solution of Theorem~\ref{thm:pam_main} with maximal time $T_*$, and suppose $\Xi_\varepsilon\to\Xi$ in $\Binf{\alpha-d_w}\times\Binf\sigma$ and $u_{0,\varepsilon}\to u_0$ in $\Binf\alpha$. Then for every $T<T_*$ and all sufficiently small $\varepsilon$, the mild solution $u_\varepsilon$ of~\eqref{eq:gpam_smooth} exists on $[0,T]$, and
  \begin{align*}
    \lim_{\varepsilon \downarrow 0 }\bigl(\inorm{u_\varepsilon-u}_{E_T^\alpha}+\inorm{u^\sharp_\varepsilon-u^\sharp}_{\mathcal V^{(\alpha,\beta)}_T}\bigr)=0,
  \end{align*}
  where $u_\varepsilon^\sharp:=u_\varepsilon-\Pi_{g(u_\varepsilon)}(X_\varepsilon)$.
\end{corollary}

\subsection{Global well-posedness of the linear equation}
\label{subsec:pam_global}

In this section, we focus on the linear PAM equation below and prove a global in time well-posedness result in this setting.
\begin{equation}\label{eq:pam_linear}
  \partial_tu=-Lu+u\diamond\xi,\qquad u(0)=u_0 .
\end{equation}
\begin{theorem}[Global well-posedness of linear PAM]\label{thm:pam_global}
    Suppose $d_w-2\alpha < \beta < \min\{\alpha, \Theta\}$. Then the maximal time of Theorem~\ref{thm:pam_main} for the linear PAM~\eqref{eq:pam_linear} is $T_* = \infty$ for every $u_0 \in \Binf{\alpha}$. Furthermore, there exists $C>0$ depending only on $\Xi$, so that
    \begin{equation}\label{eq:pam_global_bound}
      \norm{u_t}_{\Binf{\alpha}} + \min\{1,\, t^{\beta/d_w}\}\| u_t^\sharp\|_{\Binf{\alpha+\beta}} \le C e^{Ct} \norm{u_0}_{\Binf{\alpha}}.
    \end{equation}
\end{theorem}

\begin{proof}
  Let $T_0\in(0,1]$ be as in the first part of Proposition~\ref{prop:pam_shared_fixed_point}, which depends only on $\Xi$. By the proof of Theorem~\ref{thm:pam_main}, for every $u_0\in\Binf\alpha$ and $T\le T_0$ the solution $u$ with initial value $u_0$ exists on $[0,T]$. We first bound it by its initial value. Recall  $\Psi$ and $\Psi^\sharp$  from~\eqref{eq:pam_Psi} and~\eqref{eq:pam_Psi_sharp}. By~\eqref{eq:gpam_reconstruction} and~\eqref{eq:gpam_picard}, we have
  \begin{align*}
    u=e^{-t}P_tu_0+\mathcal I u+\Psi\bigl(u,u,u^\sharp\bigr),\quad\text{and}\quad
    u^\sharp=e^{-t}P_tu_0+\mathcal I u+\Psi^\sharp\bigl(u,u,u^\sharp\bigr).
  \end{align*}
  Hence, there exists $C_\Xi\ge1$ depending only on $\Xi$ such that for all $T\le T_0$,
  \begin{align*}
    \norm{u}_{E^\alpha_T} + \|u^\sharp\|_{\mathcal V^{(\alpha,\beta)}_T}
    &{\overset{\mathrm{Lem~\ref{lem:pam_weighted_schauder}}}{\le}}
    C_\Xi\norm{u_0}_{\Binf{\alpha}} + C_\Xi T^{\delta/d_w}\norm{u}_{E^\alpha_T} + \norm{\Psi(u,u,u^\sharp)}_{E^\alpha_T} + \|\Psi^\sharp(u,u,u^\sharp)\|_{\mathcal V^{(\alpha,\beta)}_T}\\
    &{\overset{\mathrm{Prop~\ref{prop:pam_analytic_estimates}}}{\le}}
    C_\Xi\norm{u_0}_{\Binf{\alpha}} + C_\Xi T^{\delta/d_w}\bigl(\norm{u}_{E^\alpha_T} + \|u^\sharp\|_{\mathcal V^{(\alpha,\beta)}_T}\bigr),
  \end{align*}
  where we used the fact that $\inorm{u-u_0}_{E^\alpha_T}\le 2\inorm{u}_{E^\alpha_T}$ and $T\le 1$ in the last inequality. Let $\tau\in(0,T_0]$ be such that $C_\Xi\tau^{\delta/d_w}\le\frac12$. Since the left hand side is finite, we see for $C_0:=2C_\Xi$,
  \begin{equation}\label{eq:pam_linear_step}
        \norm{u}_{E^\alpha_{\tau}} + \| u^\sharp \|_{\mathcal{V}_{\tau}^{(\alpha,\beta)}} \le C_0 \norm{u_0}_{\Binf{\alpha}}.
  \end{equation}
  Note that $\tau$ and $C_0$ depend only on $\Xi$ and not on $u_0$.

  Since $X$ and $\xi$ do not depend on time, the solution on $[0,\tau]$ with the initial value $u_{\tau/2}$ agrees with $t\mapsto u_{\tau/2+t}$ on $[0,\tfrac\tau2]$ by the uniqueness in Theorem~\ref{thm:pam_main}, and hence it extends $u$ to $[0,\tfrac32\tau]$. Iterating this process, we see the solution exists on $[0,T]$ for every $T>0$, that is, $T_*=\infty$.

  We now prove \eqref{eq:pam_global_bound}. Let $t>0$, and let $k\ge0$ be an integer with $k\tau\le t\le(k+1)\tau$. Restart the equation at the times $\tau,2\tau,\dots,k\tau$ and apply~\eqref{eq:pam_linear_step} on each step to see
\begin{equation}\label{eq:pam_global_beta}
 \norm{u_t}_{\Binf\alpha}
 {\overset{\eqref{eq:pam_linear_step}}{\le}}C_0\norm{u_{k\tau}}_{\Binf\alpha}
 \le C_0^{k+1}\norm{u_0}_{\Binf\alpha}
 \le C_0^{1+t/\tau}\norm{u_0}_{\Binf\alpha},
\end{equation}
where we used the fact that $k\le t/\tau$ and $C_0\ge1$ in the last inequality. For the remainder, if $0<t\le\tau$, then~\eqref{eq:pam_linear_step} gives $t^{\beta/d_w}\|u^\sharp_t\|_{\Binf{\alpha+\beta}}\le C_0\inorm{u_0}_{\Binf\alpha}$. If $t>\tau$, restart the equation at time $t-\tau$ and apply~\eqref{eq:pam_linear_step} at time $t$ to see
\begin{align}
 \tau^{\beta/d_w}\|u^\sharp_t\|_{\Binf{\alpha+\beta}}
 {\overset{\eqref{eq:pam_linear_step}}{\le}}C_0\norm{u_{t-\tau}}_{\Binf\alpha}
 {\overset{\eqref{eq:pam_global_beta}}{\le}}C_0^{1+t/\tau}\norm{u_0}_{\Binf\alpha}.
\end{align}
Since $\tau\le1$ and $C_0\ge1$, in both cases we see
\begin{align}
 \norm{u_t}_{\Binf\alpha}
 +(1\wedge t)^{\beta/d_w}\|u^\sharp_t\|_{\Binf{\alpha+\beta}}
 \le2\tau^{-\beta/d_w}C_0^{1+t/\tau}\norm{u_0}_{\Binf\alpha}
 =2\tau^{-\beta/d_w}C_0\,e^{t\,\tau^{-1}\log C_0}\norm{u_0}_{\Binf\alpha},
\end{align}
which is~\eqref{eq:pam_global_bound} with $C:=\max\{2\tau^{-\beta/d_w}C_0,\,\tau^{-1}\log C_0\}$, depending only on $\Xi$.
\end{proof}

\section{Appendix}\label{sec:appendix}

\subsection{Proofs for \texorpdfstring{Section~\ref{sec:prelim}}{the preliminaries}}\label{subsec:proofs prelim}
\begin{proof}[Proof of Lemma \ref{lem:mollified holder}]
  Set $\int_0^0\cdots \mathrm ds =0$. For $b\ge1$, \eqref{eq:partial_t of P equals Q} and~\eqref{eq:pcs-besov-norm} give
\[
 P_r^{(b)}g-g=-\gamma_b^{-1}\int_0^r Q_\ell^{(b)}g\,\frac{\mathrm d\ell}{\ell},
 \qquad
 \inorm{Q_\ell^{(b)}g}_\infty
 \lesssim\ell^{\beta/d_w}\inorm{g}_{\Binf\beta}.
\]
Here $b>\beta/d_w$; the integral identity holds first for test functions and then by density in $\Binf\beta$. Thus
  \begin{align*}
    \abs{P_s^{(b_1)} g(x) - P^{(b_2)}_t g(y)} &\le \abs{P_s^{(b_1)} g(x) -g(x)} +|g(x) - g(y)| + \abs{g(y) - P^{(b_2)}_t g(y)}\\
    &\lesssim \int_0^{s\vee t} \left(\inorm{Q^{(b_1)}_\ell g}_{L^\infty_M} + \inorm{Q^{(b_2)}_\ell g}_{L^\infty_M}\right) \frac{\mathrm d\ell}{\ell} + d(x,y)^\beta \inorm{g}_{\mathcal C_M^\beta}\\
    &\lesssim \int_0^{s\vee t} \ell^{\beta/d_w} \frac{\mathrm d \ell}{\ell} \inorm{g}_{\Binf{\beta}} + d(x,y)^\beta \inorm{g}_{\mathcal C_M^\beta}\\
    &\lesssim (t\vee s)^{\beta/d_w} \inorm{g}_{\Binf{\beta}}+ d(x,y)^\beta \inorm{g}_{\mathcal C_M^\beta},
  \end{align*}
  where we used the fact that $\beta >0$ in the last inequality.
\end{proof}

\begin{proof}[Proof of Lemma~\ref{lem:pcs-direct-blocks}]
  Write $\mathcal Q^{(i)}_t=(tL)^{a_i}p_i(tL)P_t$ and $p_i(z)=\sum_{j=0}^{d_i}c_{i,j}z^j$ for fixed real coefficients $c_{i,j}$. The semigroup property gives the exact identity
  \begin{align*}
    \mathcal Q^{(1)}_{t_1}\cdots\mathcal Q^{(N)}_{t_N}
    =\sum_{j_1=0}^{d_1}\cdots\sum_{j_N=0}^{d_N}
    \left[\prod_{i=1}^N c_{i,j_i}
    \pr{\frac{t_i}{t_{\sum}}}^{a_i+j_i}\right]
    Q_{t_{\sum}}^{(\sum_{i=1}^N(a_i+j_i))}.
\end{align*}
  Since $\sum_{i=1}^N(a_i+j_i)=a+(j_1+\dots+j_N)$, collecting the terms with the same value $j=j_1+\dots+j_N$ gives \eqref{eq:pcs-composite-identity} with $m=\sum_{i=1}^Nd_i$ and
  \begin{align*}
    b_j:=\sum_{j_1+\dots+j_N=j}\ \prod_{i=1}^N c_{i,j_i}\pr{\frac{t_i}{t_{\sum}}}^{a_i+j_i},
    \qquad
    |b_j|\le\Bigl[\sum_{j_1+\dots+j_N=j}\ \prod_{i=1}^N|c_{i,j_i}|\Bigr]\prod_{i=1}^N\pr{\frac{t_i}{t_{\sum}}}^{a_i},
  \end{align*}
  where we used the fact that $(t_i/t_{\sum})^{j_i}\le1$.

  By \eqref{eq:pcs-composite-identity}, \cite[Proposition 2.3]{chen2026wick} and $t_{\sum}LQ_{ t_{\sum}}^{(k)}=Q_{ t_{\sum}}^{(k+1)}$, it holds uniformly in $0< t_1,\dots, t_N \le T$ and $x,y \in M$ that
  \begin{align*}
  \abs{K_{t_1,\dots,t_N}(x,y)}+t_{\sum}|{L_yK_{t_1,\dots,t_N}(x,y)}|
      &\le \sum_{j=0}^{m}|b_j|\bigl(\bigl|Q_{t_{\sum}}^{(a+j)}(x,y)\bigr|+\bigl|Q_{t_{\sum}}^{(a+j+1)}(x,y)\bigr|\bigr)\\
      &\lesssim \Bigl[\prod_{i = 1}^N \Bigl({\frac{t_i}{t_{\sum}}}\Bigr)^{a_i}\Bigr] \mathcal G_{t_{\sum}}(x,y),
  \end{align*}
  which is \eqref{eq:pcs-composite-kernel}.

  To see \eqref{eq:pcs-direct-input}, write $\mathcal Q_s=(sL)p(sL)P_s$ and $p(z)=\sum_{j=0}^dc_jz^j$. Since $\sigma<d_w$, it holds uniformly in $0<s\le1$, $0\le t\le T$ and $v\in\Binf{\sigma}$ that
  \begin{align*}
    \inorm{\mathcal Q_s P_t v}_{L^\infty_M}
    &{\overset{\eqref{eq:pcs-composite-identity}}{\le}}
      \sum_{j=0}^d |c_j|\pr{\frac{s}{s+t}}^{j+1}
                            \inorm{Q_{s+t}^{(j+1)}v}_{L^\infty_M}\lesssim \frac{s}{t+s}(t+s)^\frac{\sigma}{d_w}\inorm{v}_{\Binf{\sigma}}
     =s\pr{t+s}^{\frac{\sigma}{d_w}-1}\inorm{v}_{\Binf{\sigma}},
  \end{align*}
  which is \eqref{eq:pcs-direct-input}.
\end{proof}

\begin{proof}[Proof of Lemma~\ref{lem:kernel facts}]
  \ref{item:kf-absorb} The first bound is proved as in \cite[Lemma 2.3]{alonso2021besov}. The second bound holds with equality if we replace $c$ by $c/2$ in the exponent on the right-hand side. \ref{item:kf-convolution} By \eqref{eq:G heat comparison} and the semigroup property, the left side is $\lesssim p_{c'(s+t)}(x,y)$, which is $\lesssim\mathcal G_{s+t}(x,y)$ by the upper bound in \eqref{ineq:sgu}.
\end{proof}

\begin{proof}[Proof of Lemma~\ref{lem:besov-completion}]
  Let $a \in \N$ be sufficiently large, and since $\inorm{u}_{\Binf{\alpha+\varepsilon}}$ is non-decreasing in $\varepsilon$, we may assume that $\varepsilon<d_w$ is small. Note that uniformly in $0<t,\ell\le1$
  \begin{align}
    \inorm{Q^{(a)}_\ell (P_t u - u)}_{L^\infty_M}
    &\le \int_0^t\inorm{Q^{(1)}_s Q^{(a)}_\ell u}_{L^\infty_M}\frac{\mathrm ds}{s}\nonumber\\
    &\lesssim \int_0^t \frac{s \ell^a}{(s\vee \ell)^{a+1}} (s\vee \ell)^{(\alpha+\varepsilon)/d_w} \frac{\mathrm{d}s}{s} \inorm{u}_{\Binf{\alpha+\varepsilon}}\nonumber\\
    &\le \int_0^t \Bigl(\frac ts\Bigr)^{\varepsilon/d_w}\frac{s \ell^a}{(s\vee \ell)^{a+1}} (s\vee \ell)^{(\alpha+\varepsilon)/d_w} \frac{\mathrm{d}s}{s} \inorm{u}_{\Binf{\alpha+\varepsilon}}\nonumber\\
    &\le t^{\varepsilon/d_w}\int_0^1 \frac{s \ell^a}{(s\vee \ell)^{a+1}} (s\vee \ell)^{(\alpha+\varepsilon)/d_w}\,s^{-\varepsilon/d_w} \frac{\mathrm{d}s}{s} \inorm{u}_{\Binf{\alpha+\varepsilon}}\nonumber\\
    &{\overset{\mathrm{Lem~\ref{lem:integral-split}}}{\lesssim}} t^{\varepsilon/d_w}\,\ell^{\alpha/d_w} \inorm{u}_{\Binf{\alpha+\varepsilon}},
  \end{align}
  where  we inserted the factor $(t/s)^{\varepsilon/d_w}\ge1$ in the third line for $0<s\le t$, and in the last line we used $\varepsilon<d_w$. Similarly, $\inorm{P_1(P_tu-u)}_{L^\infty_M}\le\int_0^t\inorm{Q^{(1)}_sP_1u}_{L^\infty_M}\frac{\mathrm ds}{s}\le t\inorm{LP_1u}_{L^\infty_M}<\infty$. Therefore $\lim_{t\downarrow 0}\inorm{P_tu-u}_{\Binf\alpha}=0$. Since $P_tu\in\mathcal S$ for $t>0$, we see $u\in\Binf\alpha$.
\end{proof}

\subsection{Proofs for \texorpdfstring{Section~\ref{sec:products}}{the product estimates}}\label{subsec:proofs products}
\begin{proof}[Proof of Lemma~\ref{lem:centered energy}]
  For $\varphi\in\mathcal D_2(L)\cap\mathcal C_M$, $u\in\mathcal D_2(L)\cap L^\infty_M$ and every constant $c_0\in\R$, \eqref{eq:energy measure def} applied to $u-c_0$ gives the centred energy identity
  \begin{align}\label{eq:centered energy identity}
    \int_M\varphi\,\mathrm d\Gamma(u)=\int_M\varphi\,(u-c_0)\,Lu\,\mathrm d\mu-\frac12\int_M(L\varphi)(u-c_0)^2\,\mathrm d\mu.
  \end{align}
  Take $c_0=u(x)$ and $\varphi=p_t(x,\cdot)$, and use Young's inequality to see
  \begin{align*}
    tP_{t}\Gamma(u)(x)
    ={}&\int_M p_{t}(x,y)(u(y)-u(x))\,tLu(y)\,\mu(\mathrm dy) -\frac12\int_M t L_y p_{t}(x,y)(u(y)-u(x))^2\,\mu(\mathrm dy)\\
    \le{}&\tfrac12P_{t}(|tLu|^2)(x)+\tfrac12\int_M\bigl(p_{t}(x,y)+t|L_yp_{t}(x,y)|\bigr)
                  |u(y)-u(x)|^2\,\mu(\mathrm dy).
  \end{align*}
  Lemma~\ref{lem:pcs-direct-blocks} and \eqref{eq:G heat comparison} give $p_{t}(x,y)+t|L_y p_{t}(x,y)|\lesssim p_{ct}(x,y)$ for a fixed $c>0$. This proves \eqref{ineq:CE centered energy}.
\end{proof}

\begin{proof}[Proof of Lemma \ref{lem:resonance localized energy pairing}]
  In this proof the constant in $\mathcal G_s$ may change from line to line, and Lemma~\ref{lem:kernel facts} is used for these kernels. Write $h:=\mathcal P_s(x,\cdot)\in\mathcal D_\mathcal C(L)$. By Lemma~\ref{lem:pcs-direct-blocks}, $|h(z)|+s|Lh(z)|\lesssim\mathcal G_s(x,z)$ and $p_s(y,z)+s|L_zp_s(y,z)|\lesssim\mathcal G_s(y,z)$.

  For \eqref{ineq:reson_loc_energy_main}, consider
  \begin{align*}
    P_s\Gamma(h)(y)
    &{\overset{\eqref{eq:centered energy identity}}{=}}\int_M p_s(y,z)h(z)Lh(z)\,\mu(\mathrm dz)-\frac12\int_M L_zp_s(y,z)h(z)^2\,\mu(\mathrm dz)\\
    &\lesssim
    s^{-1}\int_M\mathcal G_s(y,z)\mathcal G_s(x,z)^2\,\mu(\mathrm dz)\\
    &\le s^{-1-d_h/d_w}\int_M\mathcal G_s(y,z)\mathcal G_s(x,z)\,\mu(\mathrm dz)\\
    &{\overset{\mathrm{Lem~\ref{lem:kernel facts}}}{\lesssim}}
    s^{-1-d_h/d_w}\mathcal G_s(x,y)\lesssim s^{-1}\mathcal G_s(x,y)^2,
  \end{align*}
  where the last step is Lemma~\ref{lem:kernel facts}\ref{item:kf-absorb}. Taking square roots gives~\eqref{ineq:reson_loc_energy_main}.

  For \eqref{ineq:reson_loc_weighted}, we smear the energy measure with $p_s$ and apply the Cauchy--Schwarz inequality for energy measures:
  \begin{align*}
    &\int_M\varphi(y)\,|\Gamma(u,h)|(\mathrm dy)\\
    &\quad{\overset{\eqref{eq:s_complete}}{=}}
    \int_M\int_M p_s(v,y)\varphi(y)\,|\Gamma(u,h)|(\mathrm dy)\,\mu(\mathrm dv)\\
    &\quad{\overset{\eqref{ineq:cs for energy measure}}{\le}}
    \int_M\Bigl[\int_M p_s(v,y)\varphi(y)^2\,\Gamma(u)(\mathrm dy)\Bigr]^{1/2}
          \bigl[P_s\Gamma(h)(v)\bigr]^{1/2}\mu(\mathrm dv)\\
    &\quad{\overset{\eqref{ineq:reson_loc_energy_main}}{\lesssim}}
    s^{-1/2}\int_M\mathcal G_s(x,v)
          \Bigl[\int_M p_s(v,y)\varphi(y)^2\,\Gamma(u)(\mathrm dy)\Bigr]^{1/2}\mu(\mathrm dv)\\
    &\quad\le s^{-1/2}\Bigl[\int_M\mathcal G_s(x,v)\,\mu(\mathrm dv)\Bigr]^{1/2}
          \Bigl[\int_M\Bigl(\int_M\mathcal G_s(x,v)p_s(v,y)\,\mu(\mathrm dv)\Bigr)\varphi(y)^2\,\Gamma(u)(\mathrm dy)\Bigr]^{1/2}\\
    &\quad\overset{\mathrm{Lem~\ref{lem:kernel facts}}}{\lesssim}
    s^{-1/2}\Bigl[\int_M\mathcal G_s(x,y)\varphi(y)^2\,\Gamma(u)(\mathrm dy)\Bigr]^{1/2},
  \end{align*}
  where the fourth line is the Cauchy--Schwarz inequality in $v$ followed by Tonelli's theorem.
\end{proof}

\noindent The following H\"older bound is used in the proof of Lemma~\ref{lem:gamma besov ts}.
\begin{lemma}\label{lem:heat block holder}
    Let $\alpha < \Theta$ and $\mathcal P \in \mathcal{HC}$. Then it holds uniformly in $f \in \mathcal B_\infty^\alpha$, $t \in (0,1]$ and $x,y\in M$ that
    \begin{align*}
        \bigl|\mathcal P_tf(x)-\mathcal P_tf(y)\bigr|\lesssim d(x,y)^\Theta\,t^{(\alpha-\Theta)/d_w}\inorm{f}_{\mathcal B^\alpha_\infty}.
    \end{align*}
\end{lemma}
\begin{proof}
    Since every element of $\mathcal{HC}$ is a linear combination of $Q^{(k)}$, $k\ge0$, it is enough to prove the result for $\mathcal P_t=Q^{(k)}_t$. By \eqref{ineq:holder_kernel}, \cite[Proposition~2.3]{chen2026wick} and \eqref{eq:G heat comparison} when $d(x,y)\le t^{1/d_w}$, and by Corollary~\ref{cor:heat-block-bounds}(a) otherwise, we see uniformly in $t\in(0,1]$, $x,y\in M$ and $w\in L^\infty_M$ that
    \begin{align}\label{ineq:heat block holder bounded}
        \bigl|Q^{(k)}_tw(x)-Q^{(k)}_tw(y)\bigr|\lesssim\bigl(d(x,y)/t^{1/d_w}\bigr)^\Theta\inorm{w}_{L^\infty_M}.
    \end{align}
    Let $k\ge1$. Since $Q^{(k)}_t=2^kQ^{(k-1)}_{t/2}Q^{(1)}_{t/2}$, we see uniformly in $t\in(0,2]$ that
    \begin{align*}
        \bigl|Q^{(k)}_tf(x)-Q^{(k)}_tf(y)\bigr|
        \overset{\eqref{ineq:heat block holder bounded}}{\lesssim}\bigl(d(x,y)/t^{1/d_w}\bigr)^\Theta\inorm{Q^{(1)}_{t/2}f}_{L^\infty_M}
        \overset{\eqref{eq:pcs-besov-norm}}{\lesssim}d(x,y)^\Theta\,t^{(\alpha-\Theta)/d_w}\inorm{f}_{\Binf{\alpha}}.
    \end{align*}
    Let $k=0$. By \eqref{eq:partial_t of P equals Q} with $b=1$, $P_tf=P_1P_1f+\int_t^2Q^{(1)}_sf\,\frac{\mathrm ds}{s}$. Apply \eqref{ineq:heat block holder bounded} to the first term and the case $k=1$ to the second to see
    \begin{align*}
        |P_tf(x)-P_tf(y)|
        \lesssim d(x,y)^\Theta\Bigl(\inorm{P_1f}_{L^\infty_M}+\int_t^2s^{(\alpha-\Theta)/d_w}\frac{\mathrm ds}{s}\inorm{f}_{\Binf{\alpha}}\Bigr)
        \lesssim d(x,y)^\Theta\,t^{(\alpha-\Theta)/d_w}\inorm{f}_{\Binf{\alpha}},
    \end{align*}
    where we used $\alpha<\Theta$ in the last inequality.
\end{proof}
\begin{proof}[Proof of Lemma \ref{lem:gamma besov ts}]
  We will first prove~\eqref{ineq:gamma-positive-block}. Since $\kappa<d_w$, Corollary~\ref{cor:heat-block-bounds} gives, for each $\mathcal Q^1\in\mathcal{HC}^1$ and uniformly in $s\in(0,1]$ and $f\in\mathcal S$,
  \begin{align*}
    \inorm{\mathcal Q^1_s f}_{L^\infty_M} +\inorm{(sL)\mathcal Q^1_s f}_{L^\infty_M} \lesssim s^\frac{\kappa}{d_w}\inorm{f}_{\Binf{\kappa}}.
  \end{align*}
  Taking $u=\mathcal Q^1_sf$, $\varphi=\mathcal P_t(x,\cdot)$ and $c_0=0$ in \eqref{eq:centered energy identity}, and using the kernel bounds for
  $\mathcal P_t$ and $tL\mathcal P_t$, we obtain, for the fixed
  $\mathcal P\in\mathcal{HC}$,
  \begin{align*}
    \inorm{s\mathcal P_t\Gamma(\mathcal Q^1_sf)}_{L^\infty_M}
    &\lesssim
      \inorm{\mathcal Q^1_sf}_{L^\infty_M}
      \inorm{sL\mathcal Q^1_sf}_{L^\infty_M}
      +\frac{s}{t}\inorm{\mathcal Q^1_sf}_{L^\infty_M}^2\lesssim \bigl({1+\frac{s}{t}}\bigr)s^{2\kappa/d_w}
      \inorm{f}_{\Binf{\kappa}}^2,
  \end{align*}
which is \eqref{ineq:gamma-positive-block}.

  We now prove the first assertion. Let $f\in\mathcal S$ and $u_s:=\mathcal P_sf$. Since $\Gamma(u_s)\ge0$, by~\eqref{eq:G heat comparison}, it is enough to prove the assertion with $P_t$ in place of $\mathcal G_t$. By Lemma~\ref{lem:centered energy},
  \begin{align*}
    s\,P_t\Gamma(u_s)(x)
    \lesssim\frac st\Bigl[P_{ct}\bigl(|tLu_s|^2\bigr)(x)+P_{ct}\bigl(|u_s-u_s(x)|^2\bigr)(x)\Bigr].
  \end{align*}
  Since $(sL)\mathcal P_s\in\mathcal{HC}^1$ and $\alpha<d_w$, we see
  \begin{align*}
      P_{ct}( |tLu_s|^2) {\overset{\eqref{eq:s_complete}}{\le}} \inorm{tLu_s}_{L^\infty_M}^2 = \Bigl(\frac{t}{s}\Bigr)^2\inorm{sL \mathcal P_s f}_{L^\infty_M}^2\lesssim  \Bigl(\frac{t}{s}\Bigr)^2 s^{2\alpha/d_w}\inorm{f}_{\Binf{\alpha}}^2.
  \end{align*}
  On the other hand, by Lemma~\ref{lem:heat block holder} and Lemma~\ref{lem:kernel facts},
  \begin{align*}
    P_{ct}\bigl(|u_s-u_s(x)|^2\bigr)(x)
    \lesssim s^{2(\alpha-\Theta)/d_w}\int_Mp_{ct}(x,y)\,d(x,y)^{2\Theta}\,\mu(\mathrm dy)\,\inorm{f}_{\Binf\alpha}^2
    \lesssim t^{2\Theta/d_w}s^{2(\alpha-\Theta)/d_w}\inorm{f}_{\Binf\alpha}^2.
  \end{align*}
  Combine the two bounds above to see the first assertion holds. Finally, by a density argument the bounds pass from $\mathcal S$ to $\Binf{\alpha}$.
\end{proof}

\begin{proof}[Proof of Lemma \ref{lem:integral-split}]
  Suppose $a+\alpha>0$. Splitting the integral at $t=\ell$ gives
  \begin{align}
    \int_0^1 \frac{t^a \ell^b}{(t\vee \ell)^{a+b}}(t\vee\ell)^c\,t^\alpha \frac{\mathrm dt}{t}= \ell^{c-a}\int_0^\ell t^{a+\alpha} \frac{\mathrm dt}{t} + \ell^b\int_\ell^1 t^{\alpha+c-b} \frac{\mathrm dt}{t}\le\frac{\ell^{\alpha+c}}{a+\alpha}+\ell^b\int_\ell^1 t^{\alpha+c-b} \frac{\mathrm dt}{t}.
  \end{align}
  If $b - \alpha - c>0$, then the second term is bounded by $\ell^{\alpha+c}/(b-\alpha-c)$.  If $b-\alpha-c<0$, the second term is at most $\ell^b/(\alpha+c-b)$, which gives the desired result since $\ell \in (0,1]$.
\end{proof}

\subsection{Proofs of Lemmas~\ref{lem:pcs-schauder} and~\ref{lem:pam_weighted_schauder}}
\begin{proof}[Proof of Lemma~\ref{lem:pcs-schauder}]
We fix $T>0$  and break the proof of the first assertion into three steps.

\noindent \emph{Convergence.} For $0<\sigma<d_w$, \cite[Lemma~3.5]{chen2026wick} gives, uniformly in $0\le s<t\le T$,
\begin{align}\label{ineq: usual shcuader old prep}
 \inorm{P_{t-s}f_s}_{L^\infty_M} \lesssim (t-s)^{\sigma/d_w-1}\inorm{f}_{\mathcal C_T\Binf{\sigma-d_w}}.
\end{align}
Since $\sigma>0$ and $P_{t-s}f_s\in\mathcal C_M$ for $s<t$, the integral \eqref{eq:pcs-Z} converges absolutely in $\mathcal C_M$ and
\begin{align}\label{ineq:pcs-schauder-sup}
 \inorm{\mathcal Z(f)_t}_{L^\infty_M}\le\int_0^t\inorm{P_{t-s}f_s}_{L^\infty_M}\,\mathrm ds\lesssim\inorm{f}_{\mathcal C_T\Binf{\sigma-d_w}},\qquad t\in[0,T].
\end{align}
For $d_w\le\sigma<2d_w$, \cite[Lemma~4.9]{chen2026wick} gives $\inorm{f_s}_{\Binf{-d_w/2}}\lesssim\inorm{f_s}_{\Binf{\sigma-d_w}}$, and the same argument with $d_w/2$ in place of $\sigma$ applies.

\noindent \emph{Spatial regularity.} For $0<\sigma<2d_w$, we see by \cite[Proposition~4.10]{chen2026wick} that  $\mathcal Z(f)\in\mathcal C_T\Binf\sigma$ and
\begin{align}\label{ineq:pcs-schauder-space}
 \inorm{\mathcal Z(f)_t}_{\Binf\sigma}\lesssim(1+t)\sup_{s\in[0,t]}\inorm{f_s}_{\Binf{\sigma-d_w}}\lesssim\inorm{f}_{\mathcal C_T\Binf{\sigma-d_w}},\qquad t\in[0,T].
\end{align}

\noindent \emph{Time regularity.} Let $0<\sigma<d_w$ and $0\le r<t\le T$. Split the heat integral at $r$ to see
\[
 \mathcal Z(f)_t-\mathcal Z(f)_r=(P_{t-r}-I)\mathcal Z(f)_r+\int_r^tP_{t-s}f_s\,\mathrm ds.
\]
If $t-r\le1$,  \cite[Lemma~3.6]{chen2026wick}  implies
\begin{align*}
 \inorm{\mathcal Z(f)_t-\mathcal Z(f)_r}_{L^\infty_M}
 &\lesssim(t-r)^{\sigma/d_w}\inorm{\mathcal Z(f)_r}_{\Binf\sigma}+\int_r^t\inorm{P_{t-s}f_s}_{L^\infty_M}\,\mathrm ds\\
 &\lesssim(t-r)^{\sigma/d_w}\inorm{f}_{\mathcal C_T\Binf{\sigma-d_w}}+\int_r^t(t-s)^{\sigma/d_w-1}\,\mathrm ds\,\inorm{f}_{\mathcal C_T\Binf{\sigma-d_w}}\\
 &\lesssim(t-r)^{\sigma/d_w}\inorm{f}_{\mathcal C_T\Binf{\sigma-d_w}},
\end{align*}
where we used \eqref{ineq:pcs-schauder-space} and \eqref{ineq: usual shcuader old prep} in the second line. If $t-r>1$, the same bound follows from \eqref{ineq:pcs-schauder-sup}. Together with \eqref{ineq:pcs-schauder-sup} and \eqref{ineq:pcs-schauder-space}, this proves the bound in $E_T^\sigma$.

For the last assertion, write $(1+L)^{-1}\zeta=\int_0^\infty e^{-s}P_s\zeta\,\mathrm ds$ and use the semigroup property to see
\begin{align*}
 {\bigl\|(1+L)^{-1}\zeta\bigr\|_{\Binf{\sigma}}}&{{}=\bigl\|\int_0^\infty e^{-s}P_s\zeta\, \mathrm ds \bigr\|_{\Binf{\sigma}} \le \sum_{n \ge 0} e^{-n} \bigl\|P_n\int_0^1 e^{-s}P_s\zeta\, \mathrm ds \bigr\|_{\Binf{\sigma}}}\\
 &{{\overset{\mathrm{Lem~\ref{lem:pcs-smoothing}}}{\lesssim}}\sum_{n \ge 0} e^{-n} \bigl\|\int_0^1 e^{-s}P_s\zeta\, \mathrm ds \bigr\|_{\Binf{\sigma}} \lesssim\bigl\|\zeta\bigr\|_{\Binf{\sigma - d_w}},}
\end{align*}
where the last step is the first assertion with $T=1$ and $f_s:=e^{s-1}\zeta$, since $\int_0^1 e^{-s}P_s\zeta\,\mathrm ds=\mathcal Z(f)_1$.
\end{proof}

\begin{proof}[Proof of Lemma~\ref{lem:pam_weighted_schauder}]
  The first part follows from Lemma~\ref{lem:pcs-smoothing} and \cite[Lemmas~3.6 and~4.9]{chen2026wick}. For the second part, let $q\in\{\alpha,\alpha+\beta\}$. Since $\alpha+\beta+\delta-d_w<q$, we have, uniformly in $t\in(0,T]$,
  \begin{align}
    \inorm{\mathcal Z(f)_t}_{\Binf{q}}
    &\le \int_0^t \inorm{P_{t-s}f_s}_{\Binf{q}} \mathrm ds
    {\overset{\mathrm{Lem~\ref{lem:pcs-smoothing}}}{\lesssim}}
    \int_0^t (t-s)^\frac{\alpha+\beta +\delta - d_w-q}{d_w} \inorm{f_s}_{\Binf{\alpha+\beta+\delta - d_w}}\mathrm ds\\
    &\le \int_0^t (t-s)^\frac{\alpha+\beta +\delta - d_w-q}{d_w} s^{-\frac{\beta}{d_w}}\mathrm ds \inorm{f}_{\mathcal V^{(\alpha+\delta - d_w,\beta)}_T} \lesssim t^\frac{\alpha+\delta - q}{d_w} \inorm{f}_{\mathcal V^{(\alpha+\delta-d_w,\beta)}_T}, \label{eq:pam_beta_integral}
  \end{align}
  where we used the fact that $0<\alpha+\beta+\delta - q<d_w$ and $0<\beta< d_w$ in the last inequality. Taking $q=\alpha$ and $q=\alpha+\beta$ in turn, we obtain
  \begin{align*}
    \inorm{\mathcal Z(f)}_{\mathcal C_T \Binf{\alpha}}+\inorm{\mathcal Z(f)}_{\mathcal V^{(\alpha,\beta)}_T} &\lesssim T^{\delta/d_w} \inorm{f}_{\mathcal V^{(\alpha+\delta - d_w, \beta)}_T}.
  \end{align*}
  The continuity in time follows from the strong continuity of $(P_t)_t$ in $\Binf{q}$ (\cite[Lemma 3.6]{chen2026wick}).

    It remains to bound $\mathcal Z(f)$ in $\mathcal C_T^{\alpha/d_w}L^\infty_M$. Let $0\le s<t\le T$ and consider
  \begin{align*}
    \mathcal Z(f)_t-\mathcal Z(f)_s
    =\bigl(P_{t-s}-I\bigr)\mathcal Z(f)_s+\int_s^tP_{t-r}f_r\,\mathrm dr.
  \end{align*}
  Since $\alpha+\beta+\delta-d_w<0$ and $r^{-\beta/d_w}\le(r-s)^{-\beta/d_w}$ for $r\in(s,t]$, we see by~\eqref{eq:pam_initial_alpha}, the second part of \cite[Lemma~3.5]{chen2026wick} and the same calculation as in~\eqref{eq:pam_beta_integral} that
  \begin{align*}
    \inorm{\mathcal Z(f)_t-\mathcal Z(f)_s}_{L^\infty_M}
    &\lesssim (t-s)^{\frac{\alpha}{d_w}}\inorm{\mathcal Z(f)_s}_{\Binf{\alpha}}
      +\int_s^t(t-r)^{\frac{\alpha+\beta+\delta-d_w}{d_w}}(r-s)^{-\frac{\beta}{d_w}}\,\mathrm dr\,\inorm{f}_{\mathcal V^{(\alpha+\delta-d_w,\beta)}_T}\\
    &\lesssim \bigl((t-s)^{\frac{\alpha}{d_w}}s^{\frac{\delta}{d_w}}+(t-s)^{\frac{\alpha+\delta}{d_w}}\bigr)\inorm{f}_{\mathcal V^{(\alpha+\delta-d_w,\beta)}_T}
    \le 2(t-s)^{\frac{\alpha}{d_w}}T^{\frac{\delta}{d_w}}\inorm{f}_{\mathcal V^{(\alpha+\delta-d_w,\beta)}_T}.
  \end{align*}
  Since $\mathcal Z(f)_0=0$, the case $s=0$ also bounds $\inorm{\mathcal Z(f)_t}_{L^\infty_M}$, which proves~\eqref{eq:pam_weighted_duhamel}. Finally, since $\alpha+\beta+\delta - d_w < \alpha$, we see by \cite[Lemma~4.9]{chen2026wick} that $\inorm{f}_{\mathcal V^{(\alpha+\delta-d_w,\beta)}_T}\lesssim\inorm{f}_{\mathcal C_T\Binf\alpha}$ for $f\in\mathcal C_T\Binf\alpha$.
\end{proof}

\subsection{Proof of \texorpdfstring{Lemma~\ref{lem:pcs-averaged-errors}}{the averaged error bounds}}\label{subsec:proof_pcs_averaged_errors}
Throughout this subsection, $\alpha$ and $\beta$ satisfy~\eqref{eq:pcs-range}, and $\varphi_s^\star f$ and $\widetilde\Pi_f$ are as in Section~\ref{sec:pc_schauder}. We first bound the time average of $f$.
\begin{lemma}[Time averaging]\label{lem:pcs-time-averaging}
Let $0<\beta<\Theta$ and $f\in E_T^\beta$. Uniformly in $0<s\le1$ and $t\in[0,T]$, we have
\begin{align}\label{eq:pcs-average-bounds}
 \inorm{f_t-(\varphi_s^\star f)_t}_{L^\infty_M}+s\inorm{\partial_t(\varphi_s^\star f)_t}_{L^\infty_M}\lesssim s^{\beta/d_w}\inorm{f}_{\mathcal C_T^{\beta/d_w}L^\infty_M}.
\end{align}
In addition, it holds uniformly in $x,y \in M$ that
\begin{align}\label{eq:pcs-average-spatial}
 |(\varphi_s^\star f)_t(y)-(\varphi_s^\star f)_t(x)|\lesssim d(x,y)^\beta\inorm{f}_{\mathcal C_T\Binf{\beta}}.
\end{align}
\end{lemma}

\begin{proof}[Proof of Lemma~\ref{lem:pcs-time-averaging}]
Since $\int_\R\varphi=1$ and it has compact support, we have
\begin{align*}
 \inorm{f_t-(\varphi_s^\star f)_t}_{L^\infty_M}
 &=\Bigl\|{\int_\R\varphi(u)(f_t-f_{t-su})\,\mathrm du}\Bigr\|_{L^\infty_M}
 \le
      \int_\R\varphi(u)\inorm{f_t-f_{t-su}}_{L^\infty_M}\,\mathrm du\\
 &\le
      s^{\beta/d_w}\inorm{f}_{\mathcal C_T^{\beta/d_w}L^\infty_M}
            \int_\R |u|^{\beta/d_w}\varphi(u)\,\mathrm du\\
 &\lesssim
      s^{\beta/d_w} \inorm{f}_{\mathcal C_T^{\beta/d_w}L^\infty_M}.
\end{align*}

For fixed $s>0$, the difference quotients of $\varphi_s$ converge to $\varphi_s'$ in $L^1(\R)$. Since the extended coefficient is a bounded continuous path in $\Binf{\beta}$, differentiation under the integral is justified in that space. Changing variables $r=t-su$ and using $\int_\R\varphi'=0$, we obtain
\[
 \partial_t(\varphi_s^\star f)_t=\int_\R\varphi_s'(t-r)f_r\,\mathrm dr=s^{-1}\int_\R\varphi'(u)(f_{t-su}-f_t)\,\mathrm du.
\]
It follows that
\begin{align*}
 \inorm{\partial_t(\varphi_s^\star f)_t}_{L^\infty_M}
 &\le s^{-1}\int_\R |\varphi'(u)|\inorm{f_{t-su}-f_t}_{L^\infty_M}\,\mathrm du\\
 &\le s^{\beta/d_w-1}\inorm{f}_{\mathcal C_T^{\beta/d_w}L^\infty_M}\int_\R |u|^{\beta/d_w}|\varphi'(u)|\,\mathrm du \lesssim s^{\beta/d_w-1}\inorm{f}_{\mathcal C_T^{\beta/d_w}L^\infty_M}.
\end{align*}
Combining these estimates gives \eqref{eq:pcs-average-bounds}.

Non-negativity and unit mass also give
\[
 \inorm{(\varphi_s^\star f)_t}_{\Binf{\beta}}\le\int_\R\varphi(u)\inorm{f_{t-su}}_{\Binf{\beta}}\,\mathrm du\le\inorm{f}_{\mathcal C_T\Binf{\beta}}.
\]
Since $\beta<\Theta$, the spatial embedding in \cite[Proposition~3.7]{chen2026wick} yields
\[
 |(\varphi_s^\star f)_t(y)-(\varphi_s^\star f)_t(x)|\lesssim d(x,y)^\beta\inorm{(\varphi_s^\star f)_t}_{\Binf{\beta}}\le d(x,y)^\beta\inorm{f}_{\mathcal C_T\Binf{\beta}},
\]
which proves \eqref{eq:pcs-average-spatial}.
\end{proof}

\begin{proof}[Proof of Lemma~\ref{lem:pcs-averaged-errors}]
Let us first consider the two para-product differences. Let $(v, \gamma) = (\zeta, \alpha - d_w)$ or $(Z, \alpha)$. By Lemma \ref{lem:pcs-schauder},
\begin{align}\label{ineq:pcs-v-gamma-prep}
      \inorm{v}_{\mathcal C_T \mathcal B^\gamma_\infty} \lesssim \inorm{\zeta}_{\mathcal C_T \mathcal B^{\alpha - d_w}_\infty},\quad \text{and}\quad -d_w< \beta+\gamma< 2d_w.
\end{align}
By \eqref{eq:CE repaired full paraproduct} and \eqref{eq:pcs-averaged}, we have
\begin{align}\label{eq:pcs-paraproduct-differences}
 \big((\Pi_f-\widetilde\Pi_f)v\big)_t
 &=c_\Pi\sum_{j=1}^2\int_0^1\mathcal Q_s^{j,1}
 \Big(\mathsf P_s\big(f_t-(\varphi_s^\star f)_t\big)\cdot
                       \mathcal Q_s^{j,2}v_t\Big)\,\frac{\mathrm ds}{s}.
\end{align}
For $\ell\in(0,1]$ and $t\in[0,T]$, we obtain
\begin{align*}
      \inorm{Q_\ell^{(2)}\big((\Pi_f-\widetilde\Pi_f)v\big)_t}_{L^\infty_M}
      &\overset{\mathrm{Lem~\ref{lem:pcs-direct-blocks}}}{\lesssim} \sum_j\int_0^1 \frac{\ell^2s}{(s\vee \ell)^3} \inorm{f_t-(\varphi_s^\star f)_t}_{L^\infty_M}\inorm{\mathcal Q^{j,2}_s v_t}_{L^\infty_M} \frac{\mathrm ds}{s}\\
      &{\overset{\mathrm{Lem~\ref{lem:pcs-time-averaging}}}{\lesssim}}
      \int_0^1 \frac{\ell^2 s }{(\ell \vee s)^3} s^{(\beta+\gamma)/d_w} \frac{\mathrm ds}{s} \inorm{f}_{E_T^\beta} \inorm{v}_{\mathcal C_T\mathcal B^\gamma_\infty}\\
      &{\overset{\mathrm{Lem~\ref{lem:integral-split}}}{\lesssim}} \ell^{(\beta+\gamma)/d_w}\inorm{f}_{E_T^\beta} \inorm{v}_{\mathcal C_T\mathcal B^\gamma_\infty}\\
      &{\overset{\eqref{ineq:pcs-v-gamma-prep}}{\lesssim}}
      \ell^{(\beta+\gamma)/d_w}\inorm{f}_{E_T^\beta} \inorm{\zeta}_{\mathcal C_T\mathcal B^{\alpha - d_w}_\infty},
\end{align*}
where we also used the fact that $-d_w<\beta+\gamma<2d_w$ from~\eqref{ineq:pcs-v-gamma-prep} in the third line.
Use a similar calculation for $P_1$ in the place of $Q^{(2)}$ to see
\begin{align}\label{eq:pcs-difference-spatial-bounds}
\inorm{(\Pi_f-\widetilde\Pi_f)v}
                           _{\mathcal C_T\Binf{\beta+\gamma}}
 &\lesssim\inorm{f}_{E_T^\beta}
                    \inorm{\zeta}_{\mathcal C_T\Binf{\alpha-d_w}}.
\end{align}

Now we deal with the commutator term. Denote for $t,s >0$ and $x \in M$ that
\begin{align*}
      A_{t,s}(x):= \mathsf{P}_s (\varphi^\star_s f)_t.
\end{align*}
Using~\eqref{eq:pcs-average-bounds}, \eqref{ineq:pcs-v-gamma-prep} and the bound $\inorm{\mathcal Q^{j,1}_s \varphi}_{L^\infty_M} \lesssim s\inorm{L\varphi}_{L^\infty_M}$ for $\varphi \in \mathcal S$, we can apply the dominated convergence theorem to differentiate under the integral $\int_0^1$ in $\mathcal S'$ to obtain
\begin{align}\label{eq:pcs-time-product-rule}
 \partial_t(\widetilde\Pi_fZ)_t
 &=c_\Pi\sum_{j=1}^2\int_0^1\mathcal Q_s^{j,1}
 \Big(\partial_t A_{t,s}\cdot
                           \mathcal Q_s^{j,2}Z_t\Big)\,\frac{\mathrm ds}{s}+c_\Pi\sum_{j=1}^2\int_0^1\mathcal Q_s^{j,1}
 \Big(A_{t,s}\cdot
                           \mathcal Q_s^{j,2}\partial_tZ_t\Big)\,\frac{\mathrm ds}{s}.
\end{align}
The second integral is exactly $(\widetilde\Pi_f\partial_tZ)_t$. Use the fact that $\partial_t Z = \zeta - LZ$ to see
\begin{align}\label{eq:pcs-generator-expansion}
 [\mathcal L,\widetilde\Pi_f]Z
 =c_\Pi\sum_{j=1}^2\int_0^1\big\{&
 \mathcal Q_s^{j,1}\big(\partial_t A_{t,s}\mathcal Q_s^{j,2}Z\big)
 +L\mathcal Q_s^{j,1}\big(A_{t,s}\cdot\mathcal Q_s^{j,2}Z\big)
-\mathcal Q_s^{j,1}\big( A_{t,s}\cdot L\mathcal Q_s^{j,2}Z\big)\big\}\,\frac{\mathrm ds}{s}.
\end{align}
For the first term on the right-hand side, it holds uniformly in $t\in[0,T]$, $0<\ell,s\le1$ that
\begin{align}\label{ineq:pcs-generator-norm-bound}
 \big\|Q_\ell^{(2)}\mathcal Q_s^{j,1}
 \big((\mathsf P_s\partial_t(\varphi_s^\star f)_t)
                  \mathcal Q_s^{j,2}Z_t\big)\big\|_{L^\infty_M}
 &\overset{\mathrm{Lem~\ref{lem:pcs-direct-blocks}}}{\lesssim}
 \frac{\ell^2s}{(\ell\vee s)^3}
 \|\mathsf P_s\partial_t(\varphi_s^\star f)_t\|_{L^\infty_M}
 \|\mathcal Q_s^{j,2}Z_t\|_{L^\infty_M}\nonumber\\*
 &\overset{\mathrm{Lem~\ref{lem:pcs-time-averaging}}}{\lesssim}
 \frac{\ell^2s^{(\alpha+\beta)/d_w}}{(\ell\vee s)^{3}}
 \inorm{f}_{E_T^\beta}\inorm{Z_t}_{\Binf{\alpha}}\nonumber\\*
 &\overset{\mathrm{Lem~\ref{lem:pcs-schauder}}}{\lesssim}
  \frac{\ell^2s^{(\alpha+\beta)/d_w}}{(\ell\vee s)^{3}}
 \inorm{f}_{E_T^\beta}\inorm{\zeta}_{\mathcal C_T\Binf{\alpha-d_w}}.
\end{align}
Next we observe that, since $L$ commutes with $\mathcal Q^{j,1}$, the last two terms on the right hand side of \eqref{eq:pcs-generator-expansion} cancel if $A_{t,s}$ is replaced by a constant, $A_{t,s}(x)$. Apply $Q^{(2)}_\ell$ and subtract the constant $A_{t,s}(x)$ to see for $x\in M$ that
\begin{align*}
      &Q^{(2)}_\ell L\mathcal Q_s^{j,1}\big(A_{t,s}\cdot\mathcal Q_s^{j,2}Z\big)(x) - Q^{(2)}_\ell\mathcal Q_s^{j,1}\big( A_{t,s}\cdot L\mathcal Q_s^{j,2}Z\big)(x)\\
      &\quad = Q^{(2)}_\ell L\mathcal Q_s^{j,1}\big[\big(A_{t,s}  - A_{t,s}(x)\big)\cdot\big(\mathcal Q_s^{j,2}Z\big)\big](x)
      + Q^{(2)}_\ell\mathcal Q_s^{j,1}\big[\big( A_{t,s}(x) - A_{t,s}\big)\cdot \big(L\mathcal Q_s^{j,2}Z\big)\big](x).
\end{align*}
By Lemma~\ref{lem:pcs-direct-blocks}, the kernels of $Q^{(2)}_\ell L\mathcal Q_s^{j,1}$ and $Q^{(2)}_\ell\mathcal Q_s^{j,1}$ are bounded by $\frac{\ell^2s}{(s+\ell)^4}\mathcal G_{\ell+s}$ and $\frac{\ell^2s}{(s+\ell)^3}\mathcal G_{\ell+s}$ respectively, and Corollary~\ref{cor:heat-block-bounds} gives $\inorm{\mathcal Q_s^{j,2}Z_t}_{L^\infty_M}+s\inorm{L\mathcal Q_s^{j,2}Z_t}_{L^\infty_M}\lesssim s^{\alpha/d_w}\inorm{Z_t}_{\Binf\alpha}$. Hence
\begin{align*}
      &\big| Q^{(2)}_\ell L\mathcal Q_s^{j,1}\big(A_{t,s}\cdot\mathcal Q_s^{j,2}Z\big)(x)
       -  Q^{(2)}_\ell \mathcal Q_s^{j,1}\big( A_{t,s}\cdot L\mathcal Q_s^{j,2}Z\big)(x) \big|\\
       &\quad \lesssim \frac{ \ell^2}{(s+\ell)^3} s^{\alpha/d_w} \int_M \mathcal G_{\ell+s}(x,y) \abs{A_{t,s}(y) - A_{t,s}(x)} \mu(\mathrm dy) \inorm{Z}_{\mathcal C_T\mathcal B^\alpha_\infty}\\
       &\quad \lesssim \frac{\ell^2}{(s+\ell)^3} s^{\alpha/d_w} \int_M \mathcal G_{\ell+s}(x,y) d(x,y)^\beta \mu(\mathrm dy) \inorm{\zeta}_{\mathcal C_T \mathcal B^{\alpha - d_w}_\infty}\inorm{f}_{E_T^\beta}\\
       &\quad {\overset{\mathrm{Lem~\ref{lem:kernel facts}}}{\lesssim}}
            \frac{\ell^2}{(s\vee \ell)^3} (s\vee \ell)^{\beta/d_w} s^{\alpha/d_w}
            \inorm{\zeta}_{\mathcal C_T \mathcal B^{\alpha - d_w}_\infty}\inorm{f}_{E_T^\beta}.
\end{align*}
Applying $Q^{(2)}_\ell$ to \eqref{eq:pcs-generator-expansion} and using the preceding estimate and \eqref{ineq:pcs-generator-norm-bound}, we obtain
\begin{align*}
      \inorm{Q^{(2)}_\ell [\mathcal L, \widetilde{\Pi}_f]Z}_{L^\infty_M}
      &\lesssim
      \int_0^1 \frac{\ell^2 }{(\ell\vee s)^3}
            \big(
                  s^\frac{\alpha+\beta}{d_w}  + (\ell \vee s)^{\frac{\beta}{d_w}}s^\frac{\alpha}{d_w}
            \big)
       \frac{\mathrm ds}{s} \inorm{\zeta}_{\mathcal C_T \mathcal B^{\alpha - d_w}_\infty}\inorm{f}_{E_T^\beta}\\
       &{\overset{\mathrm{Lem~\ref{lem:integral-split}}}{\lesssim}} \ell^{(\alpha+\beta)/d_w - 1}\inorm{\zeta}_{\mathcal C_T \mathcal B^{\alpha - d_w}_\infty}\inorm{f}_{E_T^\beta},
\end{align*}
where we used $s^{(\alpha+\beta)/d_w}\le(\ell\vee s)^{\beta/d_w}s^{\alpha/d_w}$ and $\alpha>0$ and $\alpha+\beta<3d_w$. A similar calculation with $P_1$ in place of $Q^{(2)}_\ell$ gives
\begin{align}\label{eq:pcs-commutator-spatial-bound}
 &\inorm{([\mathcal L,\widetilde\Pi_f]Z)_t}
                              _{\mathcal C_T\Binf{\alpha+\beta-d_w}}
                              \lesssim
                              \inorm{f}_{E_T^\beta}
                    \inorm{\zeta}_{\mathcal C_T\Binf{\alpha-d_w}}.
\end{align}
Together with~\eqref{eq:pcs-difference-spatial-bounds}, this proves the spatial size bounds in~\ref{item:pcs-averaged-errors-i} and~\ref{item:pcs-averaged-errors-ii}.
The membership in the stated Besov spaces and the continuity in time follow by a density argument similar to that in the proof of~\cite[Lemma~3.6]{chen2026wick}.

It remains to prove the time H\"older bound in~\ref{item:pcs-averaged-errors-ii}. Note that for all $t,r >0$,
\begin{align}\label{eq:pcs-difference-time-decomposition}
 &\big((\widetilde\Pi_f-\Pi_f)Z\big)_t
       -\big((\widetilde\Pi_f-\Pi_f)Z\big)_r
 \nonumber\\*
 &\quad{\overset{\eqref{eq:pcs-paraproduct-differences}}{=}}
      c_\Pi\sum_{j=1}^2\int_0^1\mathcal Q_s^{j,1}
            \Big(\mathsf P_s\big((\varphi_s^\star f)_t-f_t\big)
                    \mathcal Q_s^{j,2}(Z_t-Z_r)\Big)\,\frac{\mathrm ds}{s}
 \nonumber\\*
 &\qquad+c_\Pi\sum_{j=1}^2\int_0^1\mathcal Q_s^{j,1}
      \Big(\mathsf P_s\big((\varphi_s^\star f)_t-f_t
                    -(\varphi_s^\star f)_r+f_r\big)
                    \mathcal Q_s^{j,2}Z_r\Big)\,\frac{\mathrm ds}{s}.
\end{align}
 For $\iabs{t-r}\le1$, it holds that
\begin{align*}
 \inorm{\mathcal Q_s^{j,2}(Z_t-Z_r)}_{L^\infty_M}
 &=\left\|\int_r^t\big(\mathcal Q_s^{j,2}\zeta_u
                     -L\mathcal Q_s^{j,2}Z_u\big)\,\mathrm du\right\|_{L^\infty_M}\\*
 &\le\int_r^t
      \inorm{\mathcal Q_s^{j,2}\zeta_u}_{L^\infty_M}
             +\inorm{L\mathcal Q_s^{j,2}Z_u}_{L^\infty_M}\,\mathrm du\\*
 &\overset{\mathrm{Lem~\ref{lem:pcs-schauder}}}{\lesssim}
 \abs{t-r} s^{\alpha/d_w-1}\inorm{\zeta}_{\mathcal C_T\Binf{\alpha-d_w}}.
\end{align*}
On the other hand,
\[
 \inorm{\mathcal Q_s^{j,2}(Z_t-Z_r)}_{L^\infty_M}
 \le\inorm{\mathcal Q_s^{j,2}Z_t}_{L^\infty_M}
    +\inorm{\mathcal Q_s^{j,2}Z_r}_{L^\infty_M}
 \lesssim s^{\alpha/d_w}\inorm{\zeta}_{\mathcal C_T\Binf{\alpha-d_w}}.
\]
Combining the two bounds gives
\begin{align}\label{eq:pcs-block-time-increment}
 \inorm{\mathcal Q_s^{j,2}(Z_t-Z_r)}_{L^\infty_M}
 \lesssim \min\{s^{\alpha/d_w},|t-r| s^{\alpha/d_w-1}\}
             \inorm{\zeta}_{\mathcal C_T\Binf{\alpha-d_w}}.
\end{align}
For the second term on the right-hand side of \eqref{eq:pcs-difference-time-decomposition}, we have
\begin{align*}
 \inorm{(\varphi_s^\star f)_t-f_t
                    -(\varphi_s^\star f)_r+f_r}_{L^\infty_M}
                    &=\left\|\int_\R\varphi(u)
 \big(f_{t-su}-f_{r-su}-(f_t-f_r)\big)\,\mathrm du\right\|_{L^\infty_M}\\*
 &\lesssim
 \int_\R\varphi(u)\Big(\inorm{f_{t-su}-f_{r-su}}_{L^\infty_M}
             +\inorm{f_t-f_r}_{L^\infty_M}\Big)\,\mathrm du\\*
 &\lesssim
 |t-r|^{\beta/d_w}\inorm{f}_{E_T^\beta}.
\end{align*}
Insert this and \eqref{eq:pcs-block-time-increment} into \eqref{eq:pcs-difference-time-decomposition} to see
\begin{align*}
 &\bigl\|\big((\widetilde\Pi_f-\Pi_f)Z\big)_t
       -\big((\widetilde\Pi_f-\Pi_f)Z\big)_r\bigr\|_{L^\infty_M}\\
       &\quad{\overset{\eqref{eq:pcs-difference-time-decomposition}}{\lesssim}}
        \int_0^1
        \min\{s^{\alpha/d_w},|t-r| s^{\alpha/d_w-1}\}
            \inorm{(\varphi_s^\star f)_t - f_t}_{L^\infty_M}
             + s^{\alpha/d_w}|t-r|^{\beta/d_w}\inorm{f}_{E_T^\beta} \frac{\mathrm{d}s}{s} \inorm{\zeta}_{\mathcal C_T\Binf{\alpha-d_w}}
       \\*
       &\quad \lesssim \Big[\int_0^1s^{\beta/d_w}
       \min\{s^{\alpha/d_w},|t-r| s^{\alpha/d_w-1}\}\,\frac{\mathrm ds}{s}
 +|t-r|^{\beta/d_w}\int_0^1s^{\alpha/d_w}\,\frac{\mathrm ds}{s}\Big]
 \inorm{f}_{E_T^\beta}\inorm{\zeta}_{\mathcal C_T\Binf{\alpha-d_w}}\\*
 &\quad{\lesssim}|t-r|^{\beta/d_w}
 \inorm{f}_{E_T^\beta}\inorm{\zeta}_{\mathcal C_T\Binf{\alpha-d_w}},
\end{align*}
where we used $s^{\beta/d_w}\min\{s^{\alpha/d_w},|t-r| s^{\alpha/d_w-1}\} \le|t-r|^{\beta/d_w}s^{\alpha/d_w}$ and $\alpha>0$ in the last line. Now the proof is complete.
\end{proof}

\subsection{Proofs for \texorpdfstring{Section~\ref{sec:paralinearization}}{the paralinearization}}\label{subsec:proofs paralinearization}
\begin{proof}[Proof of Lemma~\ref{lem:paralinearization}]
  Insert the identity~\eqref{eq:CE repaired normalization} into the definition \eqref{eq:CE repaired full paraproduct} of the para-product to see
  \begin{align}\label{eq:para-linearization-decomposition}
    F(u)-\Pi_{F'(u)}(u)
    &=c_\Pi\sum_{j = 1}^2\int_0^1\mathcal Q^{j,1}_t\pr{\mathcal Q^{j,2}_tF(u) - \mathsf{P}_tF'(u) \cdot \mathcal Q^{j,2}_t u}\,\frac{\mathrm dt}{t} + \mathsf{P}_1^2 F(u)\nonumber\\
    &=:c_\Pi\sum_{j = 1}^2\int_0^1\mathcal Q^{j,1}_tH_t(u)\,\frac{\mathrm dt}{t} + \mathsf{P}_1^2 F(u).
  \end{align}
  Therefore, by Taylor's theorem, there exists $R_u(x,y)$ so that for all $x,y \in M$,
  \begin{align}\label{eq:para-linearization-taylor-expansion}
    F(u(y))
    &=F(u(x))+F'(u(x))\bigl(u(y)-u(x)\bigr)+R_u(x,y),
  \end{align}
  where
  \begin{align}\label{eq:para-linearization-remainder}
    R_u(x,y) &= (u(x) - u(y))^2 \int_0^1 (1-s)F''\pr{u(x)+s\bigl(u(y)-u(x)\bigr)}\,\mathrm ds.
  \end{align}
  Recall that $\mathcal Q^{j,i} \in \mathcal{HC}^1$, and hence $\mathcal Q^{j,i}_t \mathbf{1} \equiv \mathbf{0}$, and  $\mathsf{P}_t\mathbf{1}\equiv\mathbf{1}$ on $M$ by  the stochastic completeness \eqref{eq:s_complete}. For each fixed $x\in M$, treating $F(u(x))$ as a constant gives
  \begin{align*}
    H_t(u)(x)
    &=\int_M \mathcal{Q}^{j,2}_t(x,y) F'(u(x))(u(y) - u(x))\,\mu(\mathrm dy)\\
    &\qquad +\int_M \mathcal Q^{j,2}_t(x,y)R_u(x,y)\,\mu(\mathrm dy)
      -\mathsf{P}_tF'(u)(x) \mathcal Q^{j,2}_tu(x)\\
    &=\int_M \mathcal{Q}_{t}^{j,2}(x,y)R_u(x,y)\,\mu(\mathrm dy)
     + F'(u(x))\mathcal Q^{j,2}_tu(x)  - \mathsf{P}_tF'(u)(x) \mathcal Q^{j,2}_tu(x)\\
    &=\int_M \mathcal{Q}_{t}^{j,2}(x,y)R_u(x,y)\,\mu(\mathrm dy)
    + \int_M \mathsf{P}_t(x,y)\pr{F'(u(x))-F'(u(y))}\,\mu(\mathrm dy)\,\mathcal Q^{j,2}_tu(x).
  \end{align*}
  Since $s < \Theta$, Lemma~\ref{lem:kernel facts} and Proposition~\ref{prop:holder=besov} give, uniformly in $t \in (0,1]$ and $x\in M$,
  \begin{align}\label{ineq:para-linearization-H-norm}
    |H_t(u)(x)|
    &{\overset{\eqref{eq:para-linearization-remainder}}{\lesssim}}
    \inorm{F''(u)}_{L^\infty_M}\int_M \mathcal G_{t}(x,y) \abs{u(x) - u(y)}^2\mu(\mathrm dy) \nonumber\\
    &\qquad +  \inorm{F''(u)}_{L^\infty_M} \int_{M}\mathcal G_{t}(x,y)\abs{u(x) - u(y)}\mu(\mathrm dy) \bigl\|{\mathcal Q^{j,2}_tu}\bigr\|_{L^\infty_M }\nonumber\\
    &\lesssim  \inorm{F''(u)}_{L^\infty_M} t^\frac{2s}{d_w}\inorm{u}_{\Binf{s}}^2.
  \end{align}
  Taking the supremum over $x\in M$, we obtain, uniformly in $\ell \in (0,1]$,
  \begin{align}\label{ineq:par-linearization-time-integral-besov-bound}
    \sum_j \int_0^1 \inorm{Q^{(1)}_\ell\mathcal Q^{j,1}_t H_t(u)}_{L^\infty_M} \frac{\mathrm dt}{t}
    &{\overset{\mathrm{Lem~\ref{lem:pcs-direct-blocks}}}{\lesssim}}
    \int_0^1
      \frac{t\ell}{(t\vee \ell)^2} t^\frac{2s}{d_w}
    \frac{\mathrm{d}t}{t}
    \inorm{F''(u)}_{L^\infty_M}
    \inorm{u}_{\Binf{s}}^2\nonumber\\
    &{\overset{\mathrm{Lem~\ref{lem:integral-split}}}{\lesssim}} \ell^\frac{2s}{d_w}\inorm{F''(u)}_{L^\infty_M}\inorm{u}_{\Binf s}^2,
  \end{align}
  where we used the fact that $0<2s < 2 \le d_w$ in the last inequality. Also, by Lemma~\ref{lem:pcs-direct-blocks}, it holds uniformly in $\ell \in (0,1]$ that $\|Q^{(1)}_\ell (\mathsf P_1)^2\|_{L^\infty_M\to L^\infty_M}\lesssim \ell$. Insert these into \eqref{eq:para-linearization-decomposition} to see
  \begin{align*}
    \bigl\|{Q^{(1)}_\ell\left(F(u)-\Pi_{F'(u)}(u)\right)}\bigr\|_{L^\infty_M}
    &\lesssim \ell^\frac{2s}{d_w}\inorm{F''(u)}_{L^\infty_M} \inorm{u}_{\Binf{s}}^2
    +\ell^\frac{2s}{d_w}\inorm{F(u)}_{L^\infty_M}.
  \end{align*} A similar estimate with $Q^{(1)}_\ell$ replaced by $P_1$ shows that \eqref{ineq:para-linearization-besov-bounds} holds.

  Now suppose $F\in \mathcal C^3_\R$, and set $A_t(u)(x):=\int_M\mathsf P_t(x,y)\pr{F'(u(x))-F'(u(y))}\,\mu(\mathrm dy)$. For $u,v\in\Binf{s}$ with $\inorm{u}_{L^\infty_M},\,\inorm{v}_{L^\infty_M}\le K$, we have
  \begin{align}\label{eq:para-linearization-H-difference}
    H_t(u)(x) - H_t(v)(x)
    &= \int_M \mathcal Q^{j,2}_t(x,y) \pr{R_u(x,y)-R_v(x,y)} \,\mu(\mathrm dy)\nonumber\\
    &\qquad+ (A_t(u)(x) - A_t(v)(x))\mathcal{Q}^{j,2}_t u(x)
    + A_t(v)(x)\mathcal{Q}^{j,2}_t (u - v)(x).
  \end{align}
  Set $w=u-v$. Taylor's theorem applied to $F''$ and the triangle inequality give
  \begin{align}\label{ineq:para-linearization-R-difference}
    &\abs{R_u(x,y)-R_v(x,y)}\nonumber\\
    &\quad{\overset{\eqref{eq:para-linearization-remainder}}{\lesssim}}
    \sup_{I}\abs{F''}\,\pr{\abs{u(x) - u(y)}+\abs{v(x) - v(y)}}\abs{w(x) - w(y)}
     +\sup_{I}\abs{F'''}\,\inorm{w}_{L^\infty_M}\abs{v(x) - v(y)}^2\nonumber\\
     &\quad\lesssim \sup_{I}\abs{F''}\,d(x,y)^{2s} \pr{\inorm{u}_{\Binf{s}}+\inorm{v}_{\Binf{s}}} \inorm{w}_{\Binf{s}}
     +\sup_{I}\abs{F'''}\,\inorm{w}_{L^\infty_M}d(x,y)^{2s}\inorm{v}_{\Binf{s}}^2,
  \end{align}
  where we used the fact that $0<s< \Theta$ in the second inequality. Next, by a first order Taylor expansion of $F'(u(y))$ and $F'(v(y))$ around $u(x)$ and $v(x)$, respectively, and using a similar calculation as in \eqref{ineq:para-linearization-R-difference}, we see
  \begin{align}\label{ineq:para-linearization-slope-difference}
    &\abs{\bigl[F'(u(y))-F'(u(x))\bigr]-\bigl[F'(v(y))-F'(v(x))\bigr]}\nonumber\\
    &\quad\lesssim
    \sup_{I}\abs{F''}\,\abs{w(x)-w(y)}
     +\sup_{I}\abs{F'''}\,\inorm{w}_{L^\infty_M}\abs{v(x)-v(y)}\nonumber\\
     &\quad \lesssim
     \sup_{I}\abs{F''}\,d(x,y)^s\inorm{w}_{\Binf{s}}
     +\sup_{I}\abs{F'''}\,\inorm{w}_{L^\infty_M}d(x,y)^s\inorm{v}_{\Binf{s}}.
  \end{align}
  Finally, by the calculations in \eqref{ineq:para-linearization-H-norm}, we see $\|A_t(u)\|_{L^\infty_M}\lesssim \inorm{F''(u)}_{L^\infty_M}t^{s/d_w}\inorm{u}_{\Binf{s}}$. Now insert the above estimates into \eqref{eq:para-linearization-H-difference}, and use Lemma~\ref{lem:kernel facts} and Proposition \ref{prop:holder=besov} to see it holds uniformly in $t \in (0,1]$ and $x \in M$ that
  \begin{align}
    |H_t(u)(x) - H_t(v)(x)|
    &\lesssim  t^{\frac{2s}{d_w}}\Bigl[\sup_{I}\abs{F''}\,\pr{\inorm{u}_{\Binf{s}}+\inorm{v}_{\Binf{s}}}\inorm{u-v}_{\Binf{s}}\\
    &\qquad\qquad+\sup_{I}\abs{F'''}\,\pr{\inorm{u}_{\Binf{s}}+\inorm{v}_{\Binf{s}}}^2\inorm{u-v}_{L^\infty_M}\Bigr].
  \end{align}
  Therefore, by the same calculation as in \eqref{ineq:par-linearization-time-integral-besov-bound}, we see it holds uniformly in $\ell \in (0,1]$ that
  \begin{align}
    \sum_{j}\int_0^1 \| Q^{(1)}_\ell \mathcal Q^{j,1}_t (H_t(u) -  H_t(v))\|_{L^\infty_M} \frac{\mathrm dt}{t} &\quad\lesssim
    \ell ^{\frac{2s}{d_w}}\Bigl[\sup_{I}\abs{F''}\,\pr{\inorm{u}_{\Binf{s}}+\inorm{v}_{\Binf{s}}}\inorm{u-v}_{\Binf{s}}\\
    &\qquad\qquad+\sup_{I}\abs{F'''}\,\pr{\inorm{u}_{\Binf{s}}+\inorm{v}_{\Binf{s}}}^2\inorm{u-v}_{L^\infty_M}\Bigr].
  \end{align}
Combining this with the fact that $\|Q^{(1)}_\ell (\mathsf P_1)^2\|_{L^\infty_M\to L^\infty_M}\lesssim \ell$ uniformly in $\ell \in (0,1]$, we see \eqref{eq:pl-lipschitz} holds.

  Finally, suppose only $F\in\mathcal C^2_\R$. In the argument above, $F'''$ entered only through the bound on $F''(p) - F''(q)$. Hence, the continuity of the map $u\mapsto F(u)-\Pi_{F'(u)}(u)$ follows from the uniform continuity of $F''$ on compact intervals.
  Since~\eqref{ineq:para-linearization-besov-bounds} holds for test functions at any $s'\in(s,\Theta)$, the preceding difference estimates and Corollary~\ref{cor:besov-extension} yield the continuous extension.
\end{proof}

\begin{proof}[Proof of Lemma~\ref{lem:associator}]
  We first let $b,Z \in \mathcal S$ and $a \in \mathcal C_M$ and write the paraproducts as in \eqref{eq:CE repaired full paraproduct}. By adding and subtracting $(P_sb)(\mathsf P_sa)\,\mathcal Q^{j,2}_sZ$ in the difference of the integrands, we obtain
  \[
   \Pi_a\pr{\Pi_b(Z)}-\Pi_{ab}(Z)
   =c_\Pi\sum_{j=1}^2\int_0^1\mathcal Q^{j,1}_s
   \bigl[\bigl(\mathcal Q^{j,2}_s\Pi_b(Z)-(P_sb)\,\mathcal Q^{j,2}_sZ\bigr)\,\mathsf P_sa
    +(\mathcal Q^{j,2}_sZ)\,(P_sb\mathsf P_sa-\mathsf P_s(ab))\bigr]
   \frac{\mathrm ds}{s}.
  \]
  Note that $\mathcal Q^{j,2} \in \mathcal{HC}^1$ for $j=1,2$. Hence, by Lemma~\ref{lem:CE centered generator}, it holds uniformly in $b,Z \in \mathcal S$ and $s \in (0,1]$ that
  \begin{align}
    \inorm{\mathcal Q^{j,2}_s\Pi_b(Z)-(P_sb)\,\mathcal Q^{j,2}_sZ}_{L^\infty_M} \lesssim s^{(\alpha+\beta)/d_w}\inorm{b}_{\mathcal{B}_\infty^\beta}\inorm{Z}_{\Binf\alpha},
  \end{align}
  where we used the fact that $0< \alpha < d_w$, $0< \beta < \Theta$ and $\alpha+\beta < d_w$.

  Moreover, the following estimate holds uniformly in $x \in M$ and $s \in (0,1]$
  \begin{align}
    \abs{P_sb(x) \mathsf{P}_s a(x) - \mathsf{P}_s(ab)(x)} &\lesssim
    \int_M\mathcal G_s(x,y) \abs{P_sb(x) - b(y)} \abs{a(y)} \mu(\mathrm dy)\\
    &{\overset{\mathrm{Lem~\ref{lem:mollified holder}}}{\lesssim}} \inorm{a}_{L^\infty_M} \inorm{b}_{\Binf{\beta}} \int_M \mathcal G_s(x,y)\bigl(s^{\beta/d_w}+d(x,y)^\beta\bigr)\mu(\mathrm dy)\\
    &{\overset{\mathrm{Lem~\ref{lem:kernel facts}}}{\lesssim}} \inorm{a}_{L^\infty_M} \inorm{b}_{\Binf{\beta}} s^{\beta/d_w}.
  \end{align}
  Inserting these estimates into the identity at the beginning of the proof, we obtain
  \begin{align}
    \inorm{Q^{(1)}_\ell \pr{\Pi_a\pr{\Pi_b(Z)}-\Pi_{ab}(Z)}}_{L^\infty_M}
     &\lesssim
      \int_0^1 \frac{s \ell}{(s\vee \ell)^2}s^{(\alpha+\beta)/d_w}\frac{\mathrm ds}{s} \inorm{a}_{L^\infty_M}\inorm{b}_{\Binf{\beta}}\inorm{Z}_{\Binf{\alpha}}\\
    &{\overset{\mathrm{Lem~\ref{lem:integral-split}}}{\lesssim}}
      \ell^{(\alpha+\beta)/d_w}\inorm{a}_{L^\infty_M}\inorm{b}_{\Binf{\beta}}\inorm{Z}_{\Binf{\alpha}},
  \end{align}
  where we used the fact that $\alpha+\beta < d_w$ in the last inequality. Use a similar calculation for $P_1$ in the place of $Q^{(1)}_\ell$ to see the desired result holds.
  For fixed $a$, the bilinear bound holds with $\alpha$ slightly increased, so the continuous extension in $(b,Z)$ follows from Corollary~\ref{cor:besov-extension}.
\end{proof}

\subsection{Proof of \texorpdfstring{Lemma~\ref{lem:pam_chaos_kernel}}{the bilinear kernel bound}}\label{subsec:proof_pam_chaos_kernel}
For the proof of Lemma \ref{lem:pam_chaos_kernel}, we first observe again that the five terms in~\eqref{eq:resonant term} are of the following types
\begin{gather*}
 \mathcal R^1(f,g)
 =\int_0^1\mathcal P_s^1
       \bigl((sL)\mathcal P_s^2f\cdot\mathcal Q_sg\bigr)
       \,\frac{\mathrm ds}{s},
       \qquad
 \mathcal R^2(f,g)
 =\int_0^1\mathcal P_s^1
       \bigl(\mathcal Q_sf\cdot(sL)\mathcal P_s^2g\bigr)
       \,\frac{\mathrm ds}{s},\\
 \mathcal R^3(f,g)
 =\int_0^1\mathcal P_s^1
       \Gamma\bigl(\sqrt{s}\mathcal P_s^2f,
                  \sqrt{s}\mathcal P_s^3g\bigr)
       \,\frac{\mathrm ds}{s}.
\end{gather*}
Here $\mathcal P^1,\mathcal P^2,\mathcal P^3\in\mathcal{HC}$ and $\mathcal Q\in\mathcal{HC}^{b-1}$.

Fix $0<t,\ell,s\le1$ and $x\in M$. With the dependence on the fixed point $x$ suppressed, define
\begin{equation}\label{eq:little k pam_chaos_kernel}
      \begin{aligned}
      k_{s,t,\ell}^1(y,z)
      &=\int_M(\mathcal P_s^1Q_\ell^{(N)})(x,w)
            \bigl((sL)\mathcal P_s^2P_t\bigr)(w,y)
            \mathcal Q_s(w,z)\,\mu(\mathrm dw),\\
      k_{s,t,\ell}^2(y,z)
      &=\int_M(\mathcal P_s^1Q_\ell^{(N)})(x,w)
            (\mathcal Q_sP_t)(w,y)
            \bigl((sL)\mathcal P_s^2\bigr)(w,z)\,\mu(\mathrm dw),\\
      k_{s,t,\ell}^3(y,z)
      &=s\int_M(\mathcal P_s^1Q_\ell^{(N)})(x,w)\,
            \mathrm d\Gamma\bigl((\mathcal P_s^2P_t)(\cdot,y),
                              \mathcal P_s^3(\cdot,z)\bigr)(w).
      \end{aligned}
\end{equation}
These kernels correspond to the time integrands of $\mathcal R^1$, $\mathcal R^2$ and $\mathcal R^3$, respectively.
\begin{lemma}\label{lem:pam_chaos_kernel_k12}
      For each integer $N \ge 0$, it holds uniformly in $0<t,\ell,s\le1$ and $x\in M$ that
      \begin{align*}
            \bigl\|k^1_{s,t,\ell}\bigr\|_{L^2(M^2)}\lesssim s \ell^N (s+\ell)^{-\frac{d_h}{2d_w} - N}(s+t)^{-\frac{d_h}{2d_w} - 1}.
      \end{align*}
      The same estimate holds for $k^2$.
\end{lemma}
\begin{proof}[Proof of Lemma~\ref{lem:pam_chaos_kernel_k12}]
      By Lemma \ref{lem:pcs-direct-blocks}, we see for each integer $N \ge 0$,  it holds uniformly in $1\ge s,\ell,t >0$ and $x,w \in M$ that
      \begin{align}\label{ineq:composition_kernel_pam_chaos_kernel_k12}
           \abs{(\mathcal P^1_s Q^{(N)}_\ell)(x,w)}
                  \lesssim \bigl(\ell/(s+\ell)\bigr)^N
                  \mathcal G_{\ell+s}(x,w),
                  \quad
            \abs{((sL)\mathcal P^2_s P_t)(w,y)}
            \lesssim  \frac{s}{t+s}
            \mathcal G_{s+t}(w,y).
      \end{align}
      Therefore, by Jensen's inequality,
      \begin{align*}
            \bigl\|k^1_{s,t,\ell}\bigr\|_{L^2(M^2)}^2
            &{\overset{\eqref{ineq:composition_kernel_pam_chaos_kernel_k12}}{\lesssim}}
            \bigl(\ell/(s+\ell)\bigr)^{2N} \bigl(s/(t+s)\bigr)^2 \iiint_{M^3}  \mathcal G_{\ell+s}(x,w)^2\mathcal G_{t+s}(w,y)^2 \mathcal G_{s}(w,z)\,\mu(\mathrm dw)\,\mu(\mathrm dy)\,\mu(\mathrm dz)\\
            &\lesssim
            \bigl(\ell/(s+\ell)\bigr)^{2N} \bigl(s/(t+s)\bigr)^2 (s+\ell)^{-d_h/d_w}(s+t)^{-d_h/d_w}\\
            &\qquad\qquad\qquad \times  \iiint_{M^3} \mathcal G_{\ell+s}(x,w) \mathcal G_{t+s}(w,y)\mathcal G_{s}(w,z)\,\mu(\mathrm dw)\,\mu(\mathrm dy)\,\mu(\mathrm dz)\\
            &{\overset{\mathrm{Lem~\ref{lem:kernel facts}}}{\lesssim}}
            \bigl(\ell/(s+\ell)\bigr)^{2N} \bigl(s/(t+s)\bigr)^2 (s+\ell)^{-d_h/d_w}(s+t)^{-d_h/d_w},
      \end{align*}
      which is the desired result. For $k^2$, since $\mathcal Q\in\mathcal{HC}^1$, Lemma \ref{lem:pcs-direct-blocks} gives $\iabs{(\mathcal Q_sP_t)(w,y)}\lesssim\frac{s}{t+s}\mathcal G_{s+t}(w,y)$ and $\iabs{((sL)\mathcal P^2_s)(w,z)}\lesssim\mathcal G_s(w,z)$, and the same calculation applies.
\end{proof}
\noindent To deal with $k^3$ in \eqref{eq:little k pam_chaos_kernel}, we will need the following estimate.
\begin{lemma}\label{lem:pam_energy_trace_bound}
      For each  $T>0$ and $\mathcal P\in\mathcal{HC}$, it holds uniformly in $0<s,t\le T$ and $x \in M$ that
      \begin{align}\label{eq:pam_energy_trace_bound}
            \int_M \int_M p_s(x,y) \Gamma(\mathcal P_t(\cdot, u))(\mathrm dy) \mu(\mathrm du)
            \lesssim t^{-\frac{d_h}{d_w}-1} \max \{1 ,(t/s)^{1 - \frac{2\Theta}{d_w}}\}.
      \end{align}
\end{lemma}
\begin{proof}
By Lemma \ref{lem:pcs-direct-blocks} and \cite[(1.3), Lemma~2.2 and Proposition~2.3]{chen2026wick}, uniformly in $0<t\le T$ and $x,y\in M$,
\begin{equation}\label{ineq:kernel L2 norms temp}
\begin{gathered}
      t^2\|L_y\mathcal P_t(y,\cdot)\|_{L^2_M}^2
 \lesssim t^{-\frac{d_h}{d_w}},\quad \text{ and }\quad
  \|\mathcal P_t(y,\cdot)-\mathcal P_t(x,\cdot)\|_{L^2_M}^2
 \lesssim t^{-\frac{d_h}{d_w}}
       \bigl(d(x,y)/t^{1/d_w}\bigr)^{2\Theta}.
\end{gathered}
\end{equation}
For $s\le t\wedge1$, Lemma~\ref{lem:centered energy} and Tonelli's theorem give, for a fixed $c'>0$,
\begin{align}\label{ineq:p_energy_integral}
      s\int_M\int_Mp_s(x,y)\,
            \mathrm d\Gamma\bigl(\mathcal P_t(\cdot,u)\bigr)(y)\,\mu(\mathrm du)
      &{\overset{\mathrm{Lem~\ref{lem:centered energy}}}{\lesssim}} s^2\int_Mp_{c's}(x,y)
            \|L_y\mathcal P_t(y,\cdot)\|_{L^2_M}^2\,\mu(\mathrm dy)\nonumber\\
      &\qquad+\int_Mp_{c's}(x,y)
            \|\mathcal P_t(y,\cdot)-\mathcal P_t(x,\cdot)\|_{L^2_M}^2
            \,\mu(\mathrm dy)\nonumber\\
      &{\overset{\eqref{ineq:kernel L2 norms temp}}{\lesssim}} s^2t^{-\frac{d_h}{d_w}-2}
            +t^{-\frac{d_h+2\Theta}{d_w}}
            \int_Mp_{c's}(x,y)d(x,y)^{2\Theta}\,\mu(\mathrm dy)\nonumber \\
      &\lesssim t^{-\frac{d_h}{d_w}}
            \bigl[(s/t)^2+(s/t)^{\frac{2\Theta}{d_w}}\bigr]
      \lesssim t^{-\frac{d_h}{d_w}}(s/t)^{\frac{2\Theta}{d_w}}.
\end{align}
Here we use \cite[Lemma~2.4]{chen2026wick} and $2\Theta\le d_w$ for the last line.

For $s\ge t\wedge1$, the semigroup property and $L^\infty_M$ contractivity give
\begin{align*}
 \int_M P_s\Gamma\bigl(\mathcal P_t(\cdot,u)\bigr)(x)\,\mu(\mathrm du)
 &\le\sup_{z\in M}\int_M
       P_{t\wedge1}\Gamma\bigl(\mathcal P_t(\cdot,u)\bigr)(z)\,\mu(\mathrm du)\\
 &{\overset{\eqref{ineq:p_energy_integral}}{\lesssim}}
       \frac{t^{-\frac{d_h}{d_w}}}{t\wedge1}
       \biggl(\frac{t\wedge 1}{t}\biggr)^{\frac{2\Theta}{d_w}}
       \lesssim t^{-\frac{d_h}{d_w}-1}.
\end{align*}
Combining this with \eqref{ineq:p_energy_integral} for $s\le t\wedge1$ gives the desired result.
\end{proof}
\noindent Now we are ready to estimate the $k^3$ term in \eqref{eq:little k pam_chaos_kernel}.
\begin{lemma}\label{lem:pam_chaos_kernel_k3}
      For each integer $N \ge 0$, it holds uniformly in $0< s,t,\ell \le 1$ and $x \in M$ that
      \begin{align*}
            \|k^3_{s,t,\ell}\|_{L^2(M^2)}\lesssim  &s \ell^N (s+\ell)^{-\frac{d_h}{2d_w} - N}(s+t)^{-\frac{d_h}{2d_w} - 1}\\
            &\qquad +s \ell^N(s+\ell)^{-\frac{d_h}{2d_w}- \frac{1}{2}-N}(t+s)^{-\frac{d_h}{2d_w} - \frac{1}{2}}\max\{1, (s/(t+s))^{ \frac{\Theta}{d_w}-\frac{1}{2}}\}.
      \end{align*}
\end{lemma}
\begin{proof}[Proof of Lemma \ref{lem:pam_chaos_kernel_k3}]
      First note that for all $x,y,z\in M$ and $s,\ell, t>0$,
      \begin{equation}\label{eq:k3 integration by parts pam_chaos_kernel_k3}
            \begin{aligned}
                  k^3_{s,t,\ell}(y,z)
                  &{\overset{\eqref{eq:weak ibp}}{=}}
                  \int_M
                        (\mathcal P^1_sQ^{(N)}_\ell)(x,w)\,\bigl((sL)\mathcal P^2_sP_t\bigr)(w,y)\,\mathcal P^3_s(w,z)\,
                  \mu(\mathrm dw)\\
                  &\qquad\qquad\qquad-s\int_M\mathcal P^3_s(z,w)\,\mathrm d\Gamma\bigl((\mathcal P^1_sQ^{(N)}_\ell)(x,\cdot),\,(\mathcal P^2_sP_t)(\cdot,y)\bigr)(w)\\
                  &=: k^{3,1}_{s,t,\ell}(y,z)-k^{3,2}_{s,t,\ell}(y,z).
            \end{aligned}
      \end{equation}
      Note that $k^{3,1}$ is the $k^1$ term of \eqref{eq:little k pam_chaos_kernel} with $\mathcal Q_s$ replaced by $\mathcal P^3_s$. Since the proof of Lemma \ref{lem:pam_chaos_kernel_k12} only uses $|\mathcal Q_s(w,z)|\lesssim\mathcal G_s(w,z)$, which also holds for $\mathcal P^3_s$, $k^{3,1}$ satisfies the estimates stated in Lemma \ref{lem:pam_chaos_kernel_k12}. It therefore suffices to consider $k^{3,2}$. Let us first observe that for finite (signed) measures $\nu$ on $M$, we have by the semigroup property and symmetry that
      \begin{align}\label{ineq:L2 norm of P measure}
            \bigl\|P_t\nu\bigr\|_{L^2_M}^2 = \iiint_{M^3} p_t(x,y) p_t(x,z) \,\nu(\mathrm dy)\,\nu(\mathrm dz)\,\mu(\mathrm dx) = \iint_{M^2} p_{2t}(y,z)\,\nu(\mathrm dy)\,\nu(\mathrm dz).
      \end{align}
      By Lemma \ref{lem:pcs-direct-blocks} and \eqref{eq:G heat comparison}, $|\mathcal P^3_s(z,w)|\lesssim p_{cs}(z,w)$ for some $c>0$. Hence
      \begin{align*}
            \|k^{3,2}_{s,t,\ell}\|_{L^2(M^2)}^2 &\lesssim s^2\iint_{M^2} \bigg(
                  \int_M p_{cs}(z,w)\bigl|\Gamma((\mathcal P^1_sQ^{(N)}_\ell)(x,\cdot),\,(\mathcal P^2_sP_t)(\cdot,y))\bigr|(\mathrm dw)
                  \bigg)^2 \mu(\mathrm dz)\mu(\mathrm dy)\\
                  &\lesssim s^2 \int_M \iint_{M^2} p_{2cs}(w,w')\Gamma((\mathcal P^1_sQ^{(N)}_\ell)(x,\cdot))(\mathrm dw)\Gamma((\mathcal P^2_sP_t)(\cdot,y))(\mathrm dw') \mu(\mathrm dy)\\
                  &\le s^2\mathcal{E}\bigl((\mathcal P^1_sQ^{(N)}_\ell)(x,\cdot)\bigr) \sup_{w\in M}\iint_{M^2} p_{2cs}(w,w')\Gamma((\mathcal P^2_sP_t)(\cdot,y))(\mathrm dw') \mu(\mathrm dy).
      \end{align*}
      In the second inequality we used \eqref{ineq:L2 norm of P measure} with $\nu=\bigl|\Gamma((\mathcal P^1_sQ^{(N)}_\ell)(x,\cdot),(\mathcal P^2_sP_t)(\cdot,y))\bigr|$, and \eqref{ineq:cs for energy measure} twice: first in $w$,
      \begin{align*}
            &\int_M p_{2cs}(w,w')\nu(\mathrm dw)\le\bigl(\int_M p_{2cs}(w,w')\,\Gamma((\mathcal P^1_sQ^{(N)}_\ell)(x,\cdot))(\mathrm dw)\bigr)^{\frac12}\bigl(\int_M p_{2cs}(w,w')\,\Gamma((\mathcal P^2_sP_t)(\cdot,y))(\mathrm dw)\bigr)^{\frac12},
      \end{align*}
      and then in $w'$ with $f^2=\int_M p_{2cs}(w,\cdot)\,\Gamma((\mathcal P^2_sP_t)(\cdot,y))(\mathrm dw)$ and $g^2=\int_M p_{2cs}(w,\cdot)\,\Gamma((\mathcal P^1_sQ^{(N)}_\ell)(x,\cdot))(\mathrm dw)$.

      Note that by \eqref{ineq:composition_kernel_pam_chaos_kernel_k12} and Lemma \ref{lem:pcs-direct-blocks}, it holds uniformly in $x \in M$ and $0<s,\ell\le1$ that
      \begin{align}
            \mathcal{E}\bigl((\mathcal P^1_sQ^{(N)}_\ell)(x,\cdot)\bigr) &\lesssim \bigl(\ell/(s+\ell)\bigr)^{2N} (s+\ell)^{-\frac{d_h}{d_w} - 1}.
      \end{align}
      On the other hand, by \eqref{eq:pcs-composite-identity}, $\mathcal P^2_sP_t=\sum_{j=0}^{d}a_j\,Q^{(j)}_{s+t}$ for some $d \in \N$, with $|a_j|\lesssim1$ uniformly in $s,t>0$. Since $\Gamma(\sum_{j=0}^d f_j)\le(d+1)\sum_{j=0}^d\Gamma(f_j)$ by \eqref{ineq:cs for energy measure}, we apply Lemma \ref{lem:pam_energy_trace_bound} to each $Q^{(j)}\in\mathcal{HC}$, with $s+t$ in place of $t$ and $2cs$ in place of $s$. Therefore,  it holds uniformly in $0<t,s \le 1$ that
      \begin{align*}
            \sup_{w\in M}\iint_{M^2} p_{2cs}(w,w')\Gamma((\mathcal P^2_sP_t)(\cdot,y))(\mathrm dw') \mu(\mathrm dy) &\lesssim (t+s)^{-\frac{d_h}{d_w} - 1}\max\bigl\{1, \bigl((t+s)/s\bigr)^{1- \frac{2\Theta}{d_w}} \bigr\}.
      \end{align*}
      Combining these estimates, we obtain
      \begin{align*}
            \bigl\|k^3_{s,t,\ell}\bigr\|_{L^2(M^2)}^2 &\lesssim    \bigl(\ell/(s+\ell)\bigr)^{2N} \bigl(s/(t+s)\bigr)^2 (s+\ell)^{-d_h/d_w}(s+t)^{-d_h/d_w}
                  \\
                  &\qquad\qquad+s^2\bigl(\ell/(s+\ell)\bigr)^{2N} (s+\ell)^{-\frac{d_h}{d_w} - 1}(t+s)^{-\frac{d_h}{d_w} - 1}\max\bigl\{1, \bigl((t+s)/s\bigr)^{1- \frac{2\Theta}{d_w}} \bigr\},
      \end{align*}
      which implies the desired result.
\end{proof}
\begin{proof}[Proof of Lemma~\ref{lem:pam_chaos_kernel}]
      Let us denote $a:=d_h/(2d_w)$ in this proof. If $N\ge1$, or $N=0$ and $\ell=1$, then
      \[
            \bigl(\ell/(s+\ell)\bigr)^N\le 2\frac{\ell}{s+\ell},\qquad 0<s\le1.
      \]
      By Lemmas \ref{lem:pam_chaos_kernel_k12} and \ref{lem:pam_chaos_kernel_k3}, for $i=1,2,3$, it holds uniformly in $0<t,\ell,s\le1$ and $x\in M$ that
      \begin{align*}
            \frac1s\bigl\|k^i_{s,t,\ell}\bigr\|_{L^2(M^2)}
            &\lesssim I_1(s)+I_2(s),\quad\text{where}\quad\begin{cases}
            I_1(s)&:=\ell^N(s+\ell)^{-N-a}(s+t)^{-1-a},\\
            I_2(s)&:=\ell^Ns^{\Theta/d_w-\frac12}(s+\ell)^{-N-a-\frac12}(s+t)^{-a-\Theta/d_w}.
            \end{cases}
      \end{align*}
      Since $(s+\ell)(s+t)\ge\ell t+(\ell+t)s$, \cite[Lemma~5.10]{chen2026wick} with exponents $(0,1+a)$ gives
      \begin{align*}
            \int_0^1 I_1(s)\,\mathrm ds
            &\lesssim\frac{\ell}{(\ell+t)^{1+a}}\int_0^1\bigl(s+\ell t/(\ell+t)\bigr)^{-1-a}\,\mathrm ds\lesssim(\ell t)^{-a}\frac{\ell}{\ell+t}
            \lesssim(\ell t)^{-a}\min\bigl\{1,\ell/t\bigr\}.
      \end{align*}
      For $I_2$, using $(s+\ell)^{-a-1/2}\le\ell^{-a}s^{-1/2}$ and then $s+t\ge t$, we obtain from \cite[Lemma~5.10]{chen2026wick}, uniformly in $0<t,\ell\le1$,
      \begin{align*}
            \int_0^1 I_2(s)\,\mathrm ds
            &\le\ell^{-a}\int_0^1s^{\frac{\Theta}{d_w}-1}(s+t)^{-a-\frac{\Theta}{d_w}}\,\mathrm ds
            \lesssim(\ell t)^{-a},\\
            \int_0^1 I_2(s)\,\mathrm ds
            &\lesssim\ell t^{-a-\frac{\Theta}{d_w}}\int_0^1s^{\frac{\Theta}{d_w}-\frac12}(s+\ell)^{-a-\frac32}\,\mathrm ds
            \lesssim(\ell t)^{-a}\bigl(\ell/t\bigr)^{\frac{\Theta}{d_w}}.
      \end{align*}
      Collecting the estimates above, we see that for $0<t,\ell\le1$ and $x\in M$,
      \begin{align*}
            \bigl\|\mathcal K^{(N)}_{\ell,t,x}\bigr\|_{L^2(M^2)}\lesssim \sum_{i = 1}^3 \int_0^1\bigl\|k^i_{s,t,\ell}\bigr\|_{L^2(M^2)}\frac{\mathrm ds}{s}
            \lesssim(\ell t)^{-a}\min\bigl\{1,\bigl(\ell/t\bigr)^{\frac{\Theta}{d_w}}\bigr\}.
      \end{align*}

      \noindent For $t\ge1$, the identity $P_t=P_1P_{t-1}$ gives the kernel $\mathcal K^{(N)}_{\ell,t,x}:=(P_{t-1}\otimes I)\mathcal K^{(N)}_{\ell,1,x}$. By $L^2$ contractivity,
      \begin{align*}
            \bigl\|\mathcal K^{(N)}_{\ell,t,x}\bigr\|_{L^2(M^2)}
            \le\bigl\|\mathcal K^{(N)}_{\ell,1,x}\bigr\|_{L^2(M^2)}
            \lesssim\ell^{(\Theta-d_h/2)/d_w}.
      \end{align*}

      \noindent Suppose now that $d_h<2d_w$, equivalently $a<1$. Minkowski's inequality and the preceding estimates give
      \begin{align*}
            \bigl\|\mathcal A^{(N)}_{\ell,x}\bigr\|_{L^2(M^2)}
            &\le\int_0^\infty e^{-t}\bigl\|\mathcal K^{(N)}_{\ell,t,x}\bigr\|_{L^2(M^2)}\,\mathrm dt\\
            &\lesssim\ell^{-a}\int_0^\ell t^{-a}\,\mathrm dt
            +\ell^{\frac{\Theta}{d_w}-a}\int_\ell^1t^{-a-\frac{\Theta}{d_w}}\,\mathrm dt
            +\ell^{\frac{\Theta}{d_w}-a}\int_1^\infty e^{-t}\,\mathrm dt\\
            &\lesssim\ell^{\rho_*/d_w}(1+\abs{\log\ell}).
      \end{align*}
      Here, the logarithm occurs only when $a+\Theta/d_w=1$. This proves \eqref{ineq:pam_A_bound} and the existence of $\mathcal A^{(N)}_{\ell,x}$ in $L^2(M^2)$.
\end{proof}


\end{document}